\documentclass[11pt]{article}
\usepackage[T1]{fontenc}
\usepackage{lmodern,amsmath,amssymb,amsthm,mathtools}
\usepackage[margin=1in]{geometry}
\usepackage{microtype,booktabs,array,longtable}
\usepackage[hidelinks]{hyperref}
\hypersetup{pdftitle={Universal Sign Change of Finite-Energy Solutions for the Fractional Logarithmic Laplacian},pdfauthor={Hichem Hajaiej}}
\usepackage{enumitem,xcolor}
\setlist{itemsep=3pt,topsep=5pt}
\numberwithin{equation}{section}
\newtheorem{theorem}{Theorem}[section]
\newtheorem{proposition}[theorem]{Proposition}
\newtheorem{lemma}[theorem]{Lemma}
\newtheorem{corollary}[theorem]{Corollary}
\theoremstyle{definition}\newtheorem{definition}[theorem]{Definition}
\newtheoremstyle{boldremark}{3pt}{3pt}{\normalfont}{}{\bfseries\boldmath}{.}{.5em}{\thmname{#1}\thmnumber{ #2}\thmnote{ \textbf{(#3)}}}
\theoremstyle{boldremark}\newtheorem{remark}[theorem]{Remark}
\newcommand{\R}{\mathbb R}

\newcommand{\Sc}{\mathcal S_c}

\DeclareMathOperator{\dist}{dist}
\DeclareMathOperator{\supp}{supp}

\title{Universal Sign Change of Finite-Energy Solutions for the Fractional Logarithmic Laplacian}
\author{Hichem Hajaiej\\\small Department of Mathematics, California State University, Los Angeles}
\date{}
\begin{document}
\maketitle
\begin{abstract}
For a class of nonlinear Schr\"odinger equations involving the fractional logarithmic Laplacian, we prove that every nonzero real-valued stationary solution of finite energy necessarily changes sign. The result covers the full Sobolev range, including the finite critical endpoint, without symmetry, minimizing, or additional decay assumptions. Every such solution has a strictly positive multiplier. The obstruction to positivity persists even when the shifted linear operator is coercive. Above the spectral edge, least-action solutions exist throughout the same range and have unconstrained Morse index one, despite changing sign.

For the zero-exterior problem, we identify the sign-change radius of the interaction kernel as the sharp universal diameter guaranteeing positivity up to sign of constrained minimizers in the mass-subcritical and mass-critical regimes. Sharpness holds even among connected domains in dimensions at least two. Under the stated additional hypotheses, we derive signed far-field asymptotics, sharp weighted integrability thresholds and directional moment divergence. We exclude exponential localization and establish necessary resonance cancellation conditions at and below the spectral edge. Positive nonconstant periodic solutions demonstrate the necessity of the finite-energy restriction. Complementary results for the logarithmic Laplacian and the nonlinear fractional logarithmic $p$-Laplacian clarify the scope of the underlying low-frequency obstruction.
\end{abstract}
\medskip

\section{Introduction}

For the classical focusing fractional Schr\"odinger equation, the positive interaction kernel makes passage to the modulus energetically favorable. This property is central to the construction of positive least-action solutions \cite{FL,FLS}. Differentiating the fractional Laplacian with respect to its order changes this picture. For $0<s<1$, the resulting operator $L=(-\Delta)^{s+\log}$ has Fourier symbol
\[
 \ell(\xi)=|\xi|^{2s}\log|\xi|^2,
\]
and a signed interaction kernel. We study the stationary equation
\[
 2Lu+\lambda u=|u|^{p-2}u\qquad\text{in }\R^N.
\]
Our principal result is that every nonzero real finite-energy solution changes sign for $2<p\le 2_s^*$ (with every finite $p>2$ allowed when $N\le2s$). Here $2_s^*$ is the fractional Sobolev exponent defined below. Neither symmetry nor a minimizing property is assumed.

\subsection{Operator and variational framework}
Let $N\ge1$, $0<s<1$, and $p>2$. The mass-subcritical range is
\begin{equation}\label{range}
 2<p<2+\frac{4s}{N}.
\end{equation}
The Fourier transform is unitary:
\[
 \widehat u(\xi)=(2\pi)^{-N/2}\int_{\R^N}e^{-ix\cdot\xi}u(x)\,dx.
\]
Put
\begin{equation}\label{symbol}
 L=L_s=(-\Delta)^{s+\log},\qquad
 \ell(\xi)=|\xi|^{2s}\log|\xi|^2,\qquad \ell(0)=0.
\end{equation}
Since $s$ is fixed we suppress the subscript and write $L$ for $L_s$. At $s=0$ the symbol becomes $\log|\xi|^2$, so $L_0=\log(-\Delta)$ is the logarithmic Laplacian, the endpoint of the family $\{L_s\}_{0\le s<1}$.

For a Schwartz function $u$ (smooth with all derivatives rapidly decreasing), the operator is defined by
\begin{equation}\label{operatorderivativeintro}
 \widehat{Lu}(\xi)=\ell(\xi)\widehat u(\xi),\qquad
 Lu=\left.\frac{d}{dt}(-\Delta)^tu\right|_{t=s},
 \quad \widehat{(-\Delta)^tu}(\xi)=|\xi|^{2t}\widehat u(\xi).
\end{equation}
All logarithms are natural. For $u\in C_c^\infty(\R^N)$, the equivalent singular-integral representation is
\begin{equation}\label{operatorintegralintro}
 Lu(x)=\operatorname{PV}\int_{\R^N}(u(x)-u(y))K_{N,s}(x-y)\,dy,
\end{equation}
where
\begin{equation}\label{kernelconstantsintro}
 \begin{gathered}
 K_{N,s}(z)=C_{N,s}(b_{N,s}-2\log|z|)|z|^{-N-2s},\qquad z\ne0,\\
 C_{N,s}=\frac{4^s s\,\Gamma(N/2+s)}{\pi^{N/2}\Gamma(1-s)}>0,\\
 b_{N,s}=\frac{d}{ds}\log C_{N,s}
 =\log4+\frac1s+\psi(N/2+s)+\psi(1-s).
 \end{gathered}
\end{equation}
Here $\Gamma(a)=\int_0^\infty t^{a-1}e^{-t}\,dt$ for $a>0$, $\psi=\Gamma'/\Gamma$ is the digamma function, and $\operatorname{PV}$ denotes the limit obtained by restricting the integral to $|x-y|>\varepsilon$ and sending $\varepsilon\downarrow0$. Formula \eqref{operatorintegralintro} and the normalization \eqref{kernelconstantsintro} are the representation in \cite[Proposition 1.1 and Theorem 1.1]{CCH}. Define the sign-change radius of the interaction kernel by
\begin{equation}\label{kernelsignradiusintro}
 \rho_{N,s}=\exp(b_{N,s}/2).
\end{equation}
Then $K_{N,s}(z)>0$ for $0<|z|<\rho_{N,s}$, $K_{N,s}(z)=0$ at $|z|=\rho_{N,s}$, and $K_{N,s}(z)<0$ for $|z|>\rho_{N,s}$.

We use the real form domain
\[
 X=\left\{u\in L^2(\R^N;\R):\int_{\R^N}\ell_+(\xi)|\widehat u(\xi)|^2\,d\xi<\infty\right\},
 \quad
 \|u\|_X^2=\int(1+\ell_+)|\widehat u|^2.
\]
Here $\ell_+=\max\{\ell,0\}$. This is the natural Fourier form realization of $H^{s+\log}(\R^N)$. In particular, $X\hookrightarrow H^s$, and the strictly subcritical local compactness and Sobolev interpolation estimates apply; see \cite{DPV} for the fractional embedding framework. Define
\begin{equation}\label{energy}
 \begin{gathered}
 A(u)=\int\ell|\widehat u|^2,\qquad P(u)=\|u\|_p^p,\qquad E(u)=A(u)-\frac1pP(u),\\
 \Sc=\{u\in X:\|u\|_2=c\},\qquad M(c)=\inf_{\Sc}E.
 \end{gathered}
\end{equation}

For real smooth compactly supported functions, the quadratic and bilinear forms are
\begin{align}
 A(u)&=\frac12\iint_{\R^{2N}}(u(x)-u(y))^2K_{N,s}(x-y)\,dx\,dy,\label{quadraticformintro}\\
 \langle Lu,v\rangle
 &=\int\ell(\xi)\widehat u(\xi)\overline{\widehat v(\xi)}\,d\xi\notag\\
 &=\frac12\iint_{\R^{2N}}(u(x)-u(y))(v(x)-v(y))K_{N,s}(x-y)\,dx\,dy.
 \label{bilinearformintro}
\end{align}
The Fourier form extends $L$ continuously from $X$ to its dual $X^*$ and defines the weak operator used below. Thus a weak stationary solution satisfies $2\langle Lu,v\rangle+\lambda\int uv=\int |u|^{p-2}uv$ for every $v\in X$ whenever the nonlinearity defines an element of $X^*$.

All unmarked integrals are over the appropriate Euclidean space. A \emph{normalized solution} is a stationary solution with prescribed norm; a \emph{normalized minimizer} is a global constrained minimizer of $E$ on $\mathcal S_c$. For the stationary regularity and sign results, put
\[
 2_s^*=\begin{cases}2N/(N-2s),&N>2s,\\+\infty,&N\le2s.\end{cases}
\]
The admissible stationary exponents include the finite critical endpoint:
\begin{equation}\label{stationaryrange}
 2<p<\infty,\qquad p\le2_s^*\quad\text{if }N>2s.
\end{equation}

\paragraph{Why taking the modulus can increase the energy.}
The signed interaction kernel prevents the usual reduction to nonnegative competitors. This can be seen directly on two separated smooth bumps. Choose a nonzero nonnegative $\eta\in C_c^\infty(B_1(0))$, let $e_1=(1,0,\ldots,0)$, and fix $D>2+\rho_{N,s}$. Put
\[
 f(x)=\eta(x),\qquad g(x)=\eta(x-De_1),\qquad u=f-g.
\]
The supports are disjoint and every interacting pair satisfies $|x-y|>\rho_{N,s}$. Hence $|u|=f+g$, and \eqref{bilinearformintro} gives
\begin{align}
 A(|u|)-A(u)
 &=4\langle Lg,f\rangle\notag\\
 &=-4\iint f(x)g(y)K_{N,s}(x-y)\,dx\,dy\notag\\
 &=4C_{N,s}\iint
 \frac{f(x)g(y)(2\log|x-y|-b_{N,s})}{|x-y|^{N+2s}}\,dx\,dy>0.
 \label{moduluscounterexampleintro}
\end{align}
There is no singularity in these interaction integrals because the supports are separated. Both $u$ and $|u|$ are smooth and compactly supported, and
\[
 \||u|\|_2=\|u\|_2,\qquad P(|u|)=P(u),\qquad E(|u|)>E(u).
\]
For any prescribed norm $c>0$, the function $cu/\|u\|_2$ gives the
same strict reversal on $\mathcal S_c$. Thus the usual modulus inequality
$E(|u|)\le E(u)$ fails at every mass for admissible competitors.
The stationary sign theorem shows that every normalized minimizer changes sign.
Appendix~\ref{app:modulus} proves the exact comparison identity and
identifies the sharp support-diameter condition under which
$E(|u|)\le E(u)$ holds for all competitors.

\begin{definition}[Orbits under translations and sign]\label{def:orbit}
For a nonzero real-valued function $Q\in X$, its \emph{orbit under translations and sign} is the set
\begin{equation}\label{orbitdefinition}
 \mathcal O(Q)=\{\sigma Q(\cdot-y):\sigma\in\{-1,1\},\ y\in\R^N\}.
\end{equation}
Thus two functions $Q_1,Q_2$ belong to the same orbit if and only if there exist $y\in\R^N$ and a single constant $\sigma\in\{-1,1\}$ such that
\[
 Q_2(x)=\sigma Q_1(x-y)\qquad\text{for almost every }x\in\R^N.
\]
Write $\mathcal G_c=\{Q\in\Sc:E(Q)=M(c)\}$ for the set of minimizers at norm $c$. \emph{Uniqueness modulo translations and sign} means that $\mathcal G_c=\mathcal O(Q)$ for some minimizer $Q$. \emph{Infinitely many minimizing orbits} means that there exist minimizers $Q_j$ such that no two are related by a translation and a global sign change.
\end{definition}
Translations and multiplication by $-1$ preserve the norm, energy, and stationary equation. The sign in Definition~\ref{def:orbit} is constant throughout space: it does not permit independent sign changes in different regions or replacement by $|Q|$. A representative may itself change sign. Rotations are not identified in this definition; a rotated minimizer belongs to the same orbit only if it is already a translate of $Q$ or $-Q$.

The Euler--Lagrange equation in this normalization is
\begin{equation}\label{EL}
 2Lu+\lambda u=|u|^{p-2}u.
\end{equation}
For the physical convention $Lu+\mu u=|u|^{p-2}u$, use
\begin{equation}\label{conversion}
 v=2^{-1/(p-2)}u,\qquad \mu=\lambda/2,\qquad
 \|v\|_2=2^{-1/(p-2)}c.
\end{equation}
In particular, the qualitative conclusions below transfer to that convention with the corresponding change of mass.

We write
\begin{equation}\label{spectraledgeintro}
 \lambda_*=-\min_{\xi\in\R^N}2\ell(\xi)=\frac{2}{e\,s},
\end{equation}
so that the spectral bottom of $2L$ is $-\lambda_*$. Here $e$ is
Euler's number. We use $D=N+2s$ in the spatial tail estimates.
\subsection{Main contributions and relation to previous work}
Earlier work on P\'olya--Szeg\H{o} thresholds and spectral inequalities shows where the signed kernel makes classical variational comparisons fail \cite{HajaiejThresholds,CCHFK}. Theorem~\ref{intro:nonexistence} gives a stronger conclusion for stationary solutions. Every nonzero real finite-energy profile changes sign and has $\lambda>0$ through the finite Sobolev-critical endpoint. A localized Pohozaev identity forces the multiplier to be positive, and Gaussian testing makes a hypothetical nonnegative profile integrable. The negative symbol then contributes a term of order $|\xi|^{2s}\log(1/|\xi|^2)$ that dominates the quadratic cosine defect at low frequency. This argument applies even when $\lambda>\lambda_*$ and the shifted operator is coercive. Section~\ref{sec:general} extends the criterion to other operators.

The sign theorem combines with two existence results. Above the spectral edge, logarithmic control of high frequencies rules out critical vanishing, giving least-action solutions through the same endpoint (Proposition~\ref{leastaction}). These sign-changing solutions have unconstrained Morse index one (Corollary~\ref{leastindex}). At fixed mass, global minimizers change sign in the mass-subcritical and mass-critical ranges. In the mass-supercritical Sobolev range, the radial existence theorem of Gouasmia--Hajaiej yields infinitely many distinct sign-changing pairs at every mass for $N\ge2$ (Corollaries~\ref{intro:minimizerssignchange} and~\ref{intro:radialmultiplicity}).

For zero exterior data, Proposition~\ref{bounded:sign} shows that $\rho_{N,s}$ is the sharp universal diameter guaranteeing positivity up to sign of constrained minimizers in the mass-subcritical and mass-critical ranges. The sharpness construction gives connected domains when $N\ge2$ with diameters arbitrarily close to $\rho_{N,s}$ from above, on which every global constrained minimizer changes sign.

Section~\ref{sec:radialnodal} derives signed far-field expansions, necessary cancellation at resonance, and a quantitative multiplier gap for constrained local minimizers. It also rules out exponential localization. The appendices compare the logarithmic Laplacian and the nonlinear fractional logarithmic $p$-Laplacian, and construct positive nonconstant periodic solutions outside the finite-energy class.

\begin{theorem}[Universal sign change of finite-energy stationary solutions]\label{intro:nonexistence}
Let $N\ge1$, $0<s<1$, $\lambda\in\R$, and let $p$ satisfy \eqref{stationaryrange}. Every nonzero real weak solution $u\in X\cap L^p(\R^N)$ of \eqref{EL} satisfies
\[
 \lambda>0,\qquad \|u^+\|_2>0,\qquad \|u^-\|_2>0.
\]
Consequently, for every $c>0$, equation \eqref{EL} has no nonnegative solution of norm $c$ in this class. Here $u^+=\max\{u,0\}$ and $u^-=\max\{-u,0\}$.
\end{theorem}
\begin{proof}
Proposition~\ref{stationaryregularity} supplies boundedness and uniform decay. Theorem~\ref{stationarypohozaev} gives $\lambda>0$ for a nonzero solution, and Theorem~\ref{nonnegativeobstruction} excludes a nonnegative profile. Applying the same argument to $-u$ excludes a nonpositive profile.
\end{proof}

\paragraph{Idea of the proof.}
The proof has three steps. First, every finite-energy solution is bounded, continuous and tends to zero at infinity (Proposition~\ref{stationaryregularity}). Second, a localized Pohozaev identity, obtained with localized dilation vector fields, gives $\lambda>0$ for every nonzero solution (Theorem~\ref{stationarypohozaev}). Third, suppose $u\ge0$ is nonzero. Since $u\to0$, the source $f=u^{p-1}$ is at most $\lambda u/4$ outside a large ball, and testing the equation against Gaussians shows $u\in L^1$ with $M_1=\int u>0$ and $\int f=\lambda M_1$. Taking real parts of the Fourier equation gives \eqref{lowfrequencyidentity},
\[
 \mathcal B(\xi)=(\lambda+2\ell(\xi))\mathcal A(\xi)-2\ell(\xi)M_1,
\]
where $\mathcal A,\mathcal B\ge0$ are the cosine defects of $u$ and $f$. The symbol $\ell(\xi)=|\xi|^{2s}\log|\xi|^2$ is negative near the origin, so the last term equals $2M_1|\xi|^{2s}\log(1/|\xi|^2)>0$, while the tail comparison gives $\mathcal B(\xi)\le\frac\lambda4\mathcal A(\xi)+C|\xi|^2$. Because $s<1$, the logarithmic term exceeds $C|\xi|^2$ for small $\xi$, a contradiction. For $(-\Delta)^s$ the symbol is positive and the corresponding term has the opposite sign. The signed kernel of $L$ explains the failure of modulus comparison, whereas the low-frequency argument explains the stronger stationary sign obstruction. Applying the result to $-u$ gives $\|u^\pm\|_2>0$.

\begin{corollary}[Normalized minimizers change sign]\label{intro:minimizerssignchange}
Let $N\ge1$, $0<s<1$, $2<p\le2+4s/N$, and $c>0$. Gouasmia--Hajaiej \cite[Theorems 2.6--2.7]{GH2026} prove attainment at norm $c$ and the multiplier gap $\lambda>\lambda_*$ in the normalization \eqref{EL}. Every real global minimizer changes sign by Theorem~\ref{intro:nonexistence}, and Proposition~\ref{quantitativesign} applies. Theorem~\ref{nodal:edgeindex} extends the gap to constrained local minimizers and gives a quantitative bound throughout \eqref{stationaryrange}.
\end{corollary}

\begin{corollary}[Infinitely many radial sign-changing solutions at every mass]\label{intro:radialmultiplicity}
Let $N\ge2$, $0<s<1$, $c>0$, and $2+4s/N<p\le2_s^*$, with $p<\infty$. Equation \eqref{EL} admits infinitely many distinct pairs $\{u_j,-u_j\}$ of real radial sign-changing finite-energy solutions with $\|u_j\|_2=c$. They can be chosen with
\[
 E(u_j)\longrightarrow+\infty,\qquad
 \lambda_j\longrightarrow+\infty,\qquad
 \|u_j\|_\infty\longrightarrow+\infty.
\]
\end{corollary}
\begin{proof}
Set $d=2^{1/(p-2)}$. Apply Gouasmia--Hajaiej \cite[Theorem 2.9]{GH2026} in the physical convention at norm $c/d$, choosing $(v_j,\mu_j)$ with physical energy $I(v_j)\to+\infty$ and $\mu_j\to+\infty$, where $I(v)=A(v)/2-\|v\|_p^p/p$. By \eqref{conversion}, $u_j=dv_j$ and $\lambda_j=2\mu_j$ give solutions of \eqref{EL} at norm $c$, preserving radiality and distinctness up to sign. Since $E(u_j)=2d^2I(v_j)$, the energies and multipliers diverge. Theorem~\ref{intro:nonexistence} gives sign change, and Proposition~\ref{stationaryregularity} gives $u_j\in L^\infty$. Testing with $u_j$ and using the spectral lower bound gives
\[
 (\lambda_j-\lambda_*)c^2
 \le 2A(u_j)+\lambda_j c^2
 =\|u_j\|_p^p\le \|u_j\|_\infty^{p-2}c^2.
\]
This proves amplitude divergence.
\end{proof}

\subsection{Least-action solutions: critical existence, spectral threshold and Morse index}
\begin{lemma}[Critical vanishing in the logarithmic energy space]\label{criticalvanishing}
Suppose $(v_n)$ is bounded in $X$ and $\sup_y\int_{B_1(y)}|v_n|^2\to0$. Then $v_n\to0$ in every $L^p$ in the range \eqref{stationaryrange}.
\end{lemma}
\begin{proof}
For $2<p<2_s^*$, choose $0<\sigma\le s$ with $2\sigma<N$ and $p<2_\sigma^*$. The fractional vanishing lemma \cite[Lemma 2.1]{ChenGao2019} applies to the bounded sequence in $H^\sigma$. For the critical endpoint when $N>2s$, let $P_R$ be a smooth Fourier cutoff equal to one on $B_R$ and supported in $B_{2R}$, with $R>2$. The critical Sobolev inequality and the logarithmic weight in $X$ give
\[
 \|(I-P_R)v_n\|_{2_s^*}\le C(\log R)^{-1/2}\|v_n\|_X.
\]
For fixed $R$ and $2<q<2_s^*$, Young's convolution inequality gives $\|P_Rv_n\|_{2_s^*}\le C_R\|v_n\|_q\to0$. Taking the upper limit in $n$ and then letting $R\to\infty$ proves the endpoint assertion.
\end{proof}

\begin{proposition}[Least-action solutions at every multiplier above the edge]\label{leastaction}
Let $N\ge1$, $0<s<1$, $2<p\le 2_s^*$ (any $p>2$ if $N\le2s$), and $\lambda>\lambda_*$. Then \eqref{EL} has a nonzero real weak solution $u\in X\cap L^p$ that minimizes the action
\[
 J_\lambda(v)=\frac12Q_\lambda(v)-\frac1p\|v\|_p^p,\qquad
 Q_\lambda(v)=\int(\lambda+2\ell(\xi))|\widehat v|^2\,d\xi,
\]
over the Nehari set $\mathcal N=\{v\in X\setminus\{0\}:Q_\lambda(v)=\|v\|_p^p\}$. By Theorem~\ref{intro:nonexistence}, every such least-action solution changes sign and has $\lambda>0$. In particular, for every $\lambda>\lambda_*$ the class of solutions in Theorem~\ref{intro:nonexistence} contains a nonzero element, in contrast with the positive least-action solutions of the fractional Schr\"odinger equation \cite{FL,FLS}.
\end{proposition}
\begin{proof}
\emph{Coercivity.} Since $\ell\ge-1/(es)$, we have $\lambda+2\ell\ge\lambda-\lambda_*>0$. Where $\ell\ge0$, $\lambda+2\ell\ge\min\{2,\lambda\}(1+\ell)$. Hence $c_1\|v\|_X^2\le Q_\lambda(v)\le c_2\|v\|_X^2$ with $c_1=\min\{2,\lambda-\lambda_*\}$ and $c_2=\max\{\lambda,2\}$. Since $X\hookrightarrow H^s\hookrightarrow L^p$, $\|v\|_p^p\le CQ_\lambda(v)^{p/2}$.

\emph{Positive infimum.} For $v\ne0$ the unique $t>0$ with $tv\in\mathcal N$ is $t^{p-2}=Q_\lambda(v)/\|v\|_p^p$, and $J_\lambda(tv)=(\frac12-\frac1p)Q_\lambda(v)^{p/(p-2)}\|v\|_p^{-2p/(p-2)}\ge c>0$ by the previous bound. Put $m=\inf_{\mathcal N}J_\lambda>0$.

\emph{Minimizing sequence.} Let $u_n\in\mathcal N$ with $J_\lambda(u_n)\to m$. Since $J_\lambda=(\frac12-\frac1p)Q_\lambda$ on $\mathcal N$, $(u_n)$ is bounded in $X$, and $Q_\lambda(u_n)=\|u_n\|_p^p\le CQ_\lambda(u_n)^{p/2}$ gives $\|u_n\|_p^p\ge c>0$. If $\sup_y\int_{B_1(y)}u_n^2\to0$, Lemma~\ref{criticalvanishing} would give $u_n\to0$ in $L^p$, a contradiction. Hence there are $y_n$ with $u_n(\cdot+y_n)\rightharpoonup u\ne0$ in $X$ and almost everywhere, after passing to a subsequence. We rename $u_n(\cdot+y_n)$ as $u_n$, which is allowed since $Q_\lambda$, $\|\cdot\|_p$ and $\mathcal N$ are translation invariant.

\emph{The limit is a minimizer.} Put $w_n=u_n-u$, $a=Q_\lambda(u)$, $a'=\|u\|_p^p$, $b=\lim Q_\lambda(w_n)$, $b'=\lim\|w_n\|_p^p$ (along a subsequence). Weak convergence and the Brezis--Lieb lemma \cite{BrezisLieb1983} give $a+b=a'+b'$ and $m=(\frac12-\frac1p)(a+b)$. Suppose $a'<a$. Then $b'=b+(a-a')>b\ge0$, so $b>0$, since $\|w_n\|_p^p\le CQ_\lambda(w_n)^{p/2}$ would force $b'=0$ if $b=0$. The Nehari scales $t_n$ of $w_n$ satisfy $t_n^{p-2}\to b/b'<1$, so
\[
 m\le J_\lambda(t_nw_n)=\Bigl(\frac12-\frac1p\Bigr)t_n^2Q_\lambda(w_n)\longrightarrow\Bigl(\frac12-\frac1p\Bigr)\Bigl(\frac b{b'}\Bigr)^{2/(p-2)}b<\Bigl(\frac12-\frac1p\Bigr)b\le m,
\]
a contradiction. Hence $a'\ge a$, so the Nehari scale $t_u$ of $u$ satisfies $t_u\le1$ and $m\le J_\lambda(t_uu)=(\frac12-\frac1p)t_u^2a\le(\frac12-\frac1p)a\le m$. Thus $t_u=1$, $b=0$, $u\in\mathcal N$ and $J_\lambda(u)=m$.

\emph{Critical point.} The set $\mathcal N=\{G=0\}$ with $G(v)=Q_\lambda(v)-\|v\|_p^p$, which is $C^1$ on $X$, and $G'(u)u=(2-p)Q_\lambda(u)\ne0$. A Lagrange multiplier $\mu$ with $J_\lambda'(u)=\mu G'(u)$ satisfies $0=J_\lambda'(u)u=\mu(2-p)Q_\lambda(u)$, so $\mu=0$ and $J_\lambda'(u)=0$. This is the weak form of \eqref{EL}. Theorem~\ref{intro:nonexistence} applies since $u\in X\cap L^p\setminus\{0\}$.
\end{proof}

\begin{theorem}[Sharp threshold for the best-constant problem and edge decay]\label{leastthreshold}
For $p$ in \eqref{stationaryrange}, define $S_\lambda=\inf_{v\in X\setminus\{0\}}Q_\lambda(v)/\|v\|_p^2$. Then $S_\lambda>0$ and is attained for $\lambda>\lambda_*$, $S_{\lambda_*}=0$ and is not attained, and $S_\lambda=-\infty$ for $\lambda<\lambda_*$. Moreover, for $0<\delta=\lambda-\lambda_*<1$,
\[
 S_\lambda\le C\sqrt\delta,\qquad m_\lambda\le C\delta^{p/(2(p-2))},\qquad \|u_\lambda\|_p\le C\delta^{1/(2(p-2))},
\]
where $m_\lambda$ is the least-action level and $u_\lambda$ is any least-action solution.
\end{theorem}
\begin{proof}
Above the edge the preceding proposition and Nehari scaling give attainment and $m_\lambda=(1/2-1/p)S_\lambda^{p/(p-2)}$. Below the edge choose a real Schwartz function with nonzero smooth even Fourier transform supported where $\lambda+2\ell<0$. For each fixed integer $k$, the sum of $k$ mutually diverging translates has quadratic energy tending to $kQ_\lambda(v)$ by the Riemann--Lebesgue lemma, and its $p$th power norm tends to $k\|v\|_p^p$ by approximation with compactly supported functions. Sending $k\to\infty$ proves the negative infinite infimum.

At the edge take $\widehat v_\varepsilon(\xi)=\varepsilon^{-1/2}\chi((|\xi|-r_*)/\varepsilon)$ with $\chi$ a nonzero nonnegative smooth function supported in $(-1,1)$ and $\varepsilon<r_*/2$. Its squared $L^2$ norm is bounded above and below independently of $\varepsilon$. The radial symbol has a quadratic minimum at $r_*$, so $Q_\lambda(v_\varepsilon)\le C(\delta+\varepsilon^2)$. On a fixed sufficiently small ball about the origin the cosine in Fourier inversion is bounded below by $1/2$ on the support; hence $v_\varepsilon\ge c\sqrt\varepsilon$ there and $\|v_\varepsilon\|_p^2\ge c\varepsilon$. This argument also applies in dimension one. Thus $S_\lambda\le C(\delta+\varepsilon^2)/\varepsilon$. At $\delta=0$ this proves the zero infimum, which cannot be attained since the zero set of the symbol has measure zero. For positive sufficiently small $\delta$ choose $\varepsilon=\sqrt\delta$; the remaining compact range of $\delta<1$ follows by a fixed trial function. The action formula and $\|u_\lambda\|_p^p=m_\lambda/(1/2-1/p)$ yield the other estimates.
\end{proof}

\begin{corollary}[Sign-changing least-action solutions of Morse index one]\label{leastindex}
For every $\lambda>\lambda_*$ and every $p$ in \eqref{stationaryrange}, each real least-action solution changes sign and has unconstrained Morse index exactly one.
\end{corollary}
\begin{proof}
Every nonzero solution lies on the Nehari manifold, whose minimum is attained by a solution. Thus every least-action solution minimizes on that manifold. Its action Hessian is nonnegative on the codimension-one tangent space, since the action is twice continuously differentiable and the solution is an unconstrained critical point. The direction $u$ has Hessian value $(2-p)\|u\|_p^p<0$. These two facts give index exactly one. The sign assertion follows from Theorem~\ref{intro:nonexistence}.
\end{proof}
\begin{remark}
The threshold in Theorem~\ref{leastthreshold} concerns the unrestricted best-constant quotient, not nonexistence of arbitrary stationary solutions at or below the edge. Sharper edge decay estimates are studied separately in \cite{Companion}. Corollary~\ref{leastindex} shows that sign change need not imply a second negative direction, unlike the classical local focusing equation where the positive and negative parts give independent negative directions.
\end{remark}

\begin{remark}[What is not covered]
The theorem concerns $p>2$. At $p=2$, the equation is linear and has no nonzero $L^2$ solution: its Fourier transform is supported on the zero set of $2\ell+\lambda-1$, a finite union of spheres and possibly the origin, which has Lebesgue measure zero. The sublinear case $1<p<2$ is not covered by the sign-change mechanism. The hypothesis $p>2$ enters through $f=u^{p-1}\le\frac\lambda4u$ at infinity. For $p<2$ the source $u^{p-1}$ is larger than $u$ at infinity. For $\lambda>\lambda_*$ the negative resolvent tail $-T(x)$, with $T(x)=\frac{4C_{N,s}F}{\lambda^2}\log|x|\,|x|^{-N-2s}$, then need not force $u<0$: formally, $u>0$ only requires $u^{p-1}\gtrsim\lambda T$, that is $u\gtrsim(\lambda T)^{1/(p-1)}$, which is compatible with $u\to0$. This is a heuristic, not a theorem. The variational problem is also different: for $1<p<2$ the normalized energy is unbounded below, since for a fixed $\chi\in C_c^\infty$ with $\|\chi\|_2=1$ and $u_R=cR^{-N/2}\chi(\cdot/R)\in\Sc$ one has $A(u_R)\to0$ (the Fourier mass concentrates at $\xi=0$, where $\ell\to0$) while $P(u_R)=c^pR^{N(1-p/2)}\|\chi\|_p^p\to\infty$, so $E(u_R)\to-\infty$ and $M(c)=-\infty$. Whether positive finite-energy solutions exist for $p<2$ is open, and the obstruction proved here does not exclude them.

For multipliers $0<\lambda\le\lambda_*$ (the spectral edge and below), existence of nonzero finite-energy solutions remains open here; the results of Section~\ref{sec:radialnodal} at and below the edge describe what such a solution must satisfy and are conditional on its existence. The number of nodal domains of a normalized minimizer is not determined here.
\end{remark}

\emph{Organization.} Section~\ref{sec:sign} proves the main sign-change theorem. Section~\ref{sec:general} gives sign criteria for general operators. Section~\ref{sec:radialnodal} treats spatial decay, source moments, constrained Morse index, and the cancellations forced at and below the spectral edge. The conclusions at and below the edge are conditional on the existence of a solution. Section~\ref{app:bounded} gives the sharp positivity diameter for zero exterior data. The appendices treat $L_0$ and the nonlinear fractional logarithmic $p$-Laplacian, the modulus-comparison identity, small-mass branches in bounded domains, and positive solutions outside the finite-energy class.

\section{Universal sign change and bounded entire profiles}\label{sec:sign}
\label{sec:signextension}
The results in this section apply to every real finite-energy stationary solution in the range \eqref{stationaryrange}, without a minimizing assumption. We first establish regularity and the Pohozaev identity, then exclude one-sign profiles. The conclusions for normalized minimizers follow in the mass-subcritical and mass-critical existence range of Corollary~\ref{intro:minimizerssignchange}.

\begin{proposition}[Automatic regularity and decay of stationary profiles]\label{stationaryregularity}
Let $0<s<1$, $\lambda\in\R$, and let $p$ satisfy \eqref{stationaryrange}. Every real weak solution $u\in X\cap L^p$ of \eqref{EL} belongs to $L^\infty\cap C_0(\R^N)$. Here $C_0$ denotes continuous functions tending to zero at infinity. More precisely, for every $\mu>2/(es)$, $0<\sigma\le s$, and $1<q<\infty$,
\begin{equation}\label{resolventLp}
 \|(2L+\mu)^{-1}f\|_{H^{2\sigma,q}}
 \le C_{N,s,\sigma,q,\mu}\|f\|_q,
\end{equation}
where $H^{a,q}=\{v:(1-\Delta)^{a/2}v\in L^q\}$ is the Bessel potential space. Every such solution also satisfies
\begin{equation}\label{fullstationarysobolev}
 u\in H^{1+2s,q}(\R^N)\qquad(2\le q<\infty).
\end{equation}
Consequently,
\begin{equation}\label{stationaryholder}
 u\in C^{1,\alpha}(\R^N)\quad
 (0<\alpha<\min\{2s,1\}),\qquad
 u(x),\ \nabla u(x)\longrightarrow0\quad(|x|\to\infty).
\end{equation}
Here $C^{k,\alpha}$ denotes functions with bounded continuous derivatives through order $k$, whose order-$k$ derivatives are uniformly $\alpha$-H\"older continuous. If $s>1/2$, then additionally
\begin{equation}\label{stationarysecondholder}
 u\in C^{2,\alpha}(\R^N)\qquad(0<\alpha<2s-1).
\end{equation}
If $p$ is an even integer, in particular $p=4$, then $u\in C^\infty(\R^N)$.
\end{proposition}
\begin{proof}
\emph{Resolvent estimate.} Fix $\mu>2/(es)$. The denominator $\mu+2\ell(\xi)$ is strictly positive, and
\[
 m_{\sigma,\mu}(\xi)=\frac{(1+|\xi|^2)^\sigma}{\mu+2|\xi|^{2s}\log|\xi|^2}
\]
satisfies the Mikhlin multiplier bounds
\[
 \sup_{\xi\ne0}|\xi|^{|\alpha|}
 |\partial_\xi^\alpha m_{\sigma,\mu}(\xi)|<\infty
 \quad (|\alpha|\le N+2).
\]
At zero, the weighted derivatives of $|\xi|^{2s}\log|\xi|^2$ tend to zero; at infinity, the multiplier and its weighted derivatives are bounded by a constant times $|\xi|^{2\sigma-2s}/\log|\xi|$. This remains bounded at the endpoint $\sigma=s$, giving the full $2s$-derivative gain. On the intervening annulus, the positive denominator gives the bounds. The Mikhlin theorem, in the form given in \cite{Grafakos}, proves \eqref{resolventLp}. On intersections with $H^{-s}$ this inverse agrees with the form inverse: approximate the data simultaneously in $L^q$ and $H^{-s}$ by smooth functions, and use both bounds. In particular it applies to $f=|u|^{p-2}u\in L^{p/(p-1)}\subset H^{-s}$ and to $u\in L^2$. The stationary equation can therefore be written
\[
 u=(2L+\mu)^{-1}f+(\mu-\lambda)(2L+\mu)^{-1}u.
\]

\emph{Subcritical bootstrap.} When $p<2_s^*$, choose $\sigma<s$ with
\[
 \frac{p-2}{p}<\frac{2\sigma}{N},
\]
which is possible precisely because $p<2_s^*$. Fix $\tau$ strictly between these two numbers. Starting with $r_0=p$, suppose $u\in L^{r_j}$. Then $f\in L^{q_j}$ with $q_j=r_j/(p-1)>1$, and \eqref{resolventLp} places the first resolvent term in $H^{2\sigma,q_j}$ and the second in $H^{2\sigma,r_j}$. As long as
\[
 a_{j+1}:=(p-1)a_j-\tau>0,\qquad a_j=1/r_j,
\]
Sobolev embedding places both terms in $L^{r_{j+1}}$: for the first the gain is $\tau<2\sigma/N$, and for the second the required gain is even smaller. Thus $u\in L^{r_{j+1}}$. The exponents $a_j$ decrease, and the recurrence
\[
 a_j=(p-1)^j\left(\frac1p-\frac\tau{p-2}\right)+\frac\tau{p-2}
\]
becomes nonpositive after finitely many steps. At the first such step, $1/q_j\le\tau<2\sigma/N$, so the preceding resolvent estimates and Sobolev embedding make both terms bounded and uniformly H\"older-continuous. The same is therefore true of $u$. Once boundedness is known, $f$ and $u$ belong to every sufficiently large finite $L^q$ space, so the shifted resolvent identity also gives $u\in H^{2\sigma,q}$ for every $0<\sigma<s$ and $q\ge\max\{2,p/(p-1)\}$. A uniformly continuous $L^p$ function vanishes at infinity: otherwise disjoint balls of one fixed radius, on each of which $|u|$ is bounded below, contradict integrability. Thus $u\in C_0$.

\emph{Sobolev-critical bootstrap.} Suppose $N>2s$ and
$p=2_s^*=2N/(N-2s)$. The preceding strict-gain iteration is replaced
by a critical-potential truncation argument of Brezis--Kato type
\cite{BrezisKato1979}, proved here using \eqref{resolventLp}.
Write $\rho=N/(2s)>1$ and $V=|u|^{p-2}$. Since $u\in L^p$,
$V\in L^\rho$. For $M>0$ split
\[
 V=V_M+W_M,\qquad V_M=\min\{V,M\},\qquad
 W_M=(V-M)_+,\qquad \|W_M\|_\rho\longrightarrow0.
\]
Let $R_\mu=(2L+\mu)^{-1}$, with $\mu>\lambda_*$. For every finite
$r\ge p$, put $q_r=(1/r+2s/N)^{-1}$. Then $1<q_r<N/(2s)$.
The full gain $\sigma=s$ in \eqref{resolventLp} and the Bessel-potential
Sobolev embedding give
\begin{equation}\label{criticalpotentialcontraction}
 \|R_\mu(W_Mh)\|_r
 \le C_r\|W_Mh\|_{q_r}
 \le C_r\|W_M\|_\rho\|h\|_r.
\end{equation}
Suppose $u\in L^r$, initially with $r=p$, and choose any finite
$t>r$ satisfying $1/r-1/t<2s/N$. The function
$g_M=(V_M+\mu-\lambda)u$ belongs to $L^r$, and
$R_\mu g_M\in L^r\cap L^t$ by the same resolvent estimate and embedding.
Choose $M$ so large that the right-hand operator in
\eqref{criticalpotentialcontraction} has norm less than $1/2$ on both
$L^r$ and $L^t$. The Neumann series for
\[
 v=R_\mu(W_Mv)+R_\mu g_M
\]
converges in $L^r\cap L^t$. Uniqueness in $L^r$ identifies $v$ with
the original solution $u$, so $u\in L^t$.
Iterating finite increases of this kind reaches any finite target
exponent. Choose $q>\max\{p,2,N/(2s)\}$ and reach both $q$ and $q(p-1)$ in this iteration. Thus $u\in L^q\cap L^{q(p-1)}$, so
$u$ and $|u|^{p-2}u$ belong to $L^q$, and the shifted equation gives
$u\in H^{2s,q}\hookrightarrow L^\infty\cap C^{0,\beta}$ for some
$\beta>0$. Uniform continuity and $u\in L^2$ imply $u\in C_0$.
This proves boundedness and uniform decay at the critical exponent
without a smallness, sign, or symmetry assumption.

\emph{Derivative bootstrap.} Fix $2\le q<\infty$ and set $F(t)=|t|^{p-2}t$. Since $u\in L^2\cap L^\infty$, both $u$ and $F(u)$ belong to $L^q$. The endpoint $\sigma=s$ in \eqref{resolventLp} first gives $u\in H^{2s,q}$. On the bounded range of $u$, $F$ agrees with a globally Lipschitz $C^1$ function fixing zero. The fractional composition estimate for $0<a<1$, using the Lipschitz bound for $F$ on the range of $u$ in the fractional chain rule of \cite{CW}, gives
\[
 \|F(u)\|_{H^{a,q}}\le C_{a,q,\|u\|_\infty}\|u\|_{H^{a,q}}.
\]
Only a bounded first derivative of $F$ on this range is used; Lipschitz continuity of $F'$, which can fail at zero when $2<p<3$, is not assumed. The shifted resolvent commutes with Bessel potentials, so it maps $H^{a,q}$ to $H^{a+2s,q}$. Iterating while $a<1$, and taking slightly smaller exponents if an intermediate order equals $1$, reaches some order greater than $1$ after finitely many steps. Thus $u\in W^{1,q}$. The ordinary Sobolev chain rule gives
\[
 \nabla F(u)=(p-1)|u|^{p-2}\nabla u\in L^q,
\]
so the right-hand side of the shifted equation belongs to $W^{1,q}$. A final resolvent estimate yields \eqref{fullstationarysobolev}.

Choose $q$ arbitrarily large in the Bessel-potential Sobolev embedding. If $1+2s-N/q>1+\alpha$, it gives the first assertion in \eqref{stationaryholder}; if $s>1/2$ and $1+2s-N/q>2+\alpha$, it gives \eqref{stationarysecondholder}. Each first derivative is uniformly continuous and belongs to $L^q$, hence vanishes at infinity by the disjoint-ball argument already used for $u$.

Finally, if $p$ is even, $F(u)=u^{p-1}$ is polynomial. The product estimate
\[
 \|u^{p-1}\|_{H^{t,2}}
 \le C_{t,p}\|u\|_\infty^{p-2}\|u\|_{H^{t,2}}
 \qquad(t>0)
\]
allows repeated gains of $2s$ in the shifted resolvent identity. Thus $u\in H^{t,2}$ for every $t>0$, and Sobolev embedding proves smoothness.
\end{proof}
\begin{remark}[Regularity at zeros]
The conclusions above apply to sign-changing solutions and require no minimizing or radiality assumption. For nonpolynomial powers, $t\mapsto |t|^{p-2}t$ need not be smooth at $t=0$, so the polynomial bootstrap does not imply global $C^\infty$ regularity across the nodal set $\{x:u(x)=0\}$. The exponents in \eqref{stationaryholder}--\eqref{stationarysecondholder} are guaranteed regularity bounds, not a claim of optimal nodal regularity.
\end{remark}

\begin{theorem}[Pohozaev identity and positivity of the stationary parameter]\label{stationarypohozaev}
Let $0<s<1$, $\lambda\in\R$, and let $p$ satisfy \eqref{stationaryrange}. Every real weak solution $u\in X\cap L^p$ of \eqref{EL} satisfies
\begin{align}
 2A(u)+\lambda\|u\|_2^2&=P(u),\label{stationarytesting}\\
 (N-2s)A(u)-2S(u)+\frac{N\lambda}{2}\|u\|_2^2
 &=\frac NpP(u),\label{stationarypohozaevfull}\\
 2sA(u)+2S(u)&=\frac{N(p-2)}{2p}P(u),\label{stationarymasspohozaev}
\end{align}
where $S(u)=\|(-\Delta)^{s/2}u\|_2^2$. Consequently,
\begin{equation}\label{stationaryparameterpositive}
 \lambda\|u\|_2^2
 =\left(1-\frac{N(p-2)}{2sp}\right)\|u\|_p^p
   +\frac2s\|(-\Delta)^{s/2}u\|_2^2.
\end{equation}
Every nonzero such solution has $\lambda>0$. In particular, for every $\lambda\le0$, including $\lambda=-1$, the only finite-energy solution is $u=0$. No radiality, sign, minimizing property, or spatial moment assumption is required.
\end{theorem}
\begin{proof}
\emph{Step 1: admissible localized dilation tests.} Proposition~\ref{stationaryregularity} gives $u\in H^{1+2s,2}\cap L^\infty$. Hence $\nabla u\in H^{2s,2}\subset X$, since $s>0$ and the logarithmic form weight grows more slowly than $|\xi|^{4s}$.
Choose $\chi\in C_c^\infty(\R^N)$ equal to one on $B_1$, and set $b_R(x)=x\chi(x/R)$. For fixed $R$, the function $b_R\cdot\nabla u$ belongs to $X$ and is an admissible weak test. The vector fields have uniformly bounded first derivatives, and $b_R(x)\to x$, $\operatorname{div}b_R(x)\to N$ pointwise.

\emph{Step 2: the quadratic term.} Put $d=N+2s$ and
\[
 k(z)=C_{N,s}(b_{N,s}-2\log|z|)|z|^{-d}.
\]
The signed-kernel representation \eqref{operatorintegralintro}, extended by polarization to the form domain, gives
\begin{align}
 \int Lu\,b_R\cdot\nabla u
 =-\frac14\iint (u(x)-u(y))^2
 \bigl[& (\operatorname{div}b_R(x)+\operatorname{div}b_R(y))k(x-y)\notag\\
       & +(b_R(x)-b_R(y))\cdot\nabla k(x-y)\bigr]\,dx\,dy.
 \label{localizedlogpohozaev}
\end{align}
To justify this formula, first truncate the kernel at $|x-y|=\varepsilon$, symmetrize, and integrate by parts in both variables. The inner boundary term tends to zero: $|b_R(x)-b_R(y)|\le C|x-y|$ and
\[
 \|u(\cdot+z)-u\|_2\le |z|\|\nabla u\|_2
\]
bound it by $C\varepsilon^{2-2s}(1+|\log\varepsilon|)\|\nabla u\|_2^2$. Smooth approximation in $H^{1+2s,2}$ then gives \eqref{localizedlogpohozaev} for $u$.

Uniformly in $R$, the absolute value of the bracket in \eqref{localizedlogpohozaev} is at most
\[
 C(1+|\log|x-y||)|x-y|^{-N-2s}.
\]
The integral of this weight against $(u(x)-u(y))^2$ is finite. Indeed, its Fourier form is bounded by $C\int(1+\ell_+)|\widehat u|^2$: at high frequency its multiplier is $O(|\xi|^{2s}(1+\log|\xi|))$, and at bounded frequency it is bounded. Dominated convergence therefore applies as $R\to\infty$. Since
\[
 z\cdot\nabla k(z)=-(N+2s)k(z)-2C_{N,s}|z|^{-N-2s},
\]
we obtain
\begin{equation}\label{logdilationpairing}
 \lim_{R\to\infty}\int Lu\,b_R\cdot\nabla u
 =\frac{2s-N}{2}A(u)+S(u).
\end{equation}

\emph{Step 3: the remaining terms and the sign of $\lambda$.}
Since $u\in H^1\cap L^\infty$, both $u^2$ and $|u|^p$ have integrable weak derivatives. Integration by parts gives
\[
 \int u\,b_R\cdot\nabla u=-\frac12\int\operatorname{div}b_R\,u^2,
 \qquad
 \int |u|^{p-2}u\,b_R\cdot\nabla u
 =-\frac1p\int\operatorname{div}b_R\,|u|^p.
\]
Their limits, together with \eqref{logdilationpairing}, yield \eqref{stationarypohozaevfull}. Testing the equation with $u$ gives \eqref{stationarytesting}; eliminating the mass term gives \eqref{stationarymasspohozaev}, and eliminating $A(u)$ gives \eqref{stationaryparameterpositive}.
Finally,
\[
 1-\frac{N(p-2)}{2sp}=\frac{2N-(N-2s)p}{2sp}\ge0
\]
in the stated range. At $p=2_s^*$, when $N>2s$, this coefficient
vanishes, while the second term in
\eqref{stationaryparameterpositive} remains strictly positive.
For a nonzero $L^2$ function, $S(u)>0$. Hence
\eqref{stationaryparameterpositive} forces $\lambda>0$, including at
the finite critical endpoint.
\end{proof}
\begin{remark}[Fixed negative parameter and uniqueness]
For every $\lambda\le0$, Theorem~\ref{stationarypohozaev} shows that the zero solution is the sole finite-energy solution. This does not imply uniqueness of nonzero solutions for positive multipliers. The identity uses the exact normalization \eqref{EL}; changing the side on which the parameter appears changes its sign convention.
\end{remark}

\begin{lemma}[Gaussian tests]\label{gaussiantests}
Let $\phi(x)=e^{-|x|^2}$. There are constants $C_0,C_1>0$ such that
\[
 L\phi\ge-C_0\phi,\qquad (-\Delta)^s\phi\le C_1\phi
 \quad\hbox{on }\R^N.
\]
Consequently, for $R\ge1$ and $\phi_R(x)=\phi(x/R)$,
\begin{equation}\label{gaussianlower}
 L\phi_R\ge-\varepsilon_R\phi_R,\qquad
 \varepsilon_R=R^{-2s}(C_0+2C_1\log R)\longrightarrow0.
\end{equation}
\end{lemma}
\begin{proof}
Use the constants $C_{N,s}$ and $b_{N,s}$ defined in \eqref{kernelconstantsintro}. The representation \eqref{operatorintegralintro} also holds for Schwartz functions and gives
\begin{equation}\label{signedlogkernel}
 L\phi(x)=\operatorname{PV}\int_{\R^N}
 (\phi(x)-\phi(z))\,
 \frac{C_{N,s}(b_{N,s}-2\log|x-z|)}{|x-z|^{N+2s}}\,dz.
\end{equation}
If $I_\phi=\int\phi>0$ and $r=|x|\to\infty$, then
\begin{align}
 (-\Delta)^s\phi(x)&=-C_{N,s}I_\phi r^{-N-2s}(1+o(1)),\label{gaussiantailfrac}\\
 L\phi(x)&=2C_{N,s}I_\phi r^{-N-2s}\log r
             +O(r^{-N-2s}).\label{gaussiantaillog}
\end{align}
For completeness, split the singular integrals into $|z|\le r/2$, $|z-x|<1$, and the remaining region. On the first region expand the kernel about $x$, using the finite first moment of $\phi$; the kernel-gradient error is $O(r^{-N-2s-1}(1+\log r))$. The omitted Gaussian mass is exponentially small. In the second region subtract the linear Taylor term, whose principal value vanishes, and bound the remainder by the Gaussian second derivatives near $x$. In the remaining region $\phi(z)$ is exponentially small and the kernel is integrable away from its singularity; the terms containing $\phi(x)$ are exponentially small as well. These estimates prove \eqref{gaussiantailfrac}--\eqref{gaussiantaillog}. Both operators applied to $\phi$ are continuous. Their eventual signs and $\phi>0$ on compact sets therefore give the two asserted global inequalities. Finally the exact scaling identity is
\[
 L\phi_R(x)=R^{-2s}\bigl[L\phi(x/R)-2\log R\,(-\Delta)^s\phi(x/R)\bigr],
\]
which proves \eqref{gaussianlower}.
\end{proof}

\begin{theorem}[No nonnegative uniformly decaying stationary profile]\label{nonnegativeobstruction}
Let $N\ge1$, $0<s<1$, $p>2$, and $\lambda>0$. Suppose $u\ge0$ solves
\[
 2Lu+\lambda u=u^{p-1}
\]
and
\begin{equation}\label{uniformdecayassumption}
 \lim_{R\to\infty}\operatorname*{ess\,sup}_{|x|>R}u(x)=0.
\end{equation}
Assume either that $u\in X\cap L^p$ is a weak solution, or that $u\in L^\infty$ is a distributional solution, meaning
\begin{equation}\label{boundeddistributionaldefinition}
 2\int uL\varphi+\lambda\int u\varphi
 =\int u^{p-1}\varphi
 \qquad(\varphi\in C_c^\infty(\R^N)).
\end{equation}
Then $u=0$ almost everywhere. In the bounded distributional class, no finite-energy or integrability assumption is required, and the result holds for every $p>2$.
\end{theorem}
\begin{proof}
Set $f=u^{p-1}\ge0$. By \eqref{uniformdecayassumption}, there is $R_0$ such that $f\le\lambda u/4$ outside $B_{R_0}$. Test with the Gaussian $\phi_R$ from Lemma~\ref{gaussiantests}. In the energy class this is legitimate in the form domain, with $\langle Lu,\phi_R\rangle=\int uL\phi_R$ and finite integrals by $u\in L^2\cap L^p$. In the bounded distributional class the same test follows by approximation. Indeed, the symmetric kernel formula and Taylor's inequality give
\begin{equation}\label{SchwartzLonebound}
 \|L\psi\|_1\le C\bigl(\|\psi\|_1+\|D^2\psi\|_1\bigr)
 \qquad(\psi\in\mathcal S(\R^N)),
\end{equation}
where $\|D^2\psi\|_1$ denotes the sum of the $L^1$ norms of the second partial derivatives and $C>0$ depends only on $N,s$. For $|z|<1$, use the second-difference bound $\|2\psi-\psi(\cdot+z)-\psi(\cdot-z)\|_1\le C|z|^2\|D^2\psi\|_1$; for $|z|\ge1$, use $4\|\psi\|_1$. Both weighted kernel integrals converge since $0<s<1$. If $\chi\in C_c^\infty$ equals one near zero, then $\chi(\cdot/T)\phi_R\to\phi_R$ in $W^{2,1}$ for fixed $R$, and \eqref{SchwartzLonebound} gives convergence of their images under $L$ in $L^1$. Since $u$ and $f$ are bounded, \eqref{boundeddistributionaldefinition} passes to the Gaussian test. Thus in either class
\[
 (\lambda-2\varepsilon_R)\int u\phi_R
 \le\int f\phi_R
 \le\int_{B_{R_0}} f+\frac\lambda4\int u\phi_R.
\]
For large $R$, this bounds $\int u\phi_R$ independently of $R$. Since $\phi_R\uparrow1$, monotone convergence implies $u\in L^1$. The tail comparison and local integrability imply $f\in L^1$ too.

Suppose $u\ne0$ and put $M_1=\int u>0$. The distributional Fourier equation is now an equality of continuous functions. At $\xi=0$ it gives $\int f=\lambda M_1$. Define the nonnegative quantities
\[
 \mathcal A(\xi)=\int u(x)(1-\cos(x\cdot\xi))\,dx,\qquad
 \mathcal B(\xi)=\int f(x)(1-\cos(x\cdot\xi))\,dx.
\]
Taking real parts of the Fourier equation and subtracting its value at zero yields
\begin{equation}\label{lowfrequencyidentity}
 \mathcal B(\xi)=(\lambda+2\ell(\xi))\mathcal A(\xi)-2\ell(\xi)M_1.
\end{equation}
The same tail comparison, together with $1-\cos t\le t^2/2$ on the fixed ball, gives
\[
 \mathcal B(\xi)\le\frac\lambda4\mathcal A(\xi)+C|\xi|^2.
\]
For sufficiently small nonzero $\xi$, $\ell(\xi)<0$ and $\lambda+2\ell(\xi)\ge3\lambda/4$. Hence
\[
 \frac\lambda2\mathcal A(\xi)
 +2M_1|\xi|^{2s}\log\frac1{|\xi|^2}\le C|\xi|^2.
\]
Since $s<1$, the second term divided by $|\xi|^2$ tends to infinity, a contradiction.
\end{proof}

\begin{proposition}[Quantitative sign change]\label{quantitativesign}
Let $p$ satisfy \eqref{stationaryrange}, let $u\in X\cap L^p$ be a real solution of \eqref{EL} with $\lambda>0$ such that $u\in L^1$ and $f=|u|^{p-2}u\in L^1$. This holds automatically when $\lambda>\lambda_*$ by Proposition~\ref{nodal:leadingtail}. Put $F=\int f$, so that $\lambda\int u=F$, and
\[
 \mathcal N^\pm(\xi)=\int u^\pm(x)\bigl(1-\cos(x\cdot\xi)\bigr)\,dx,\qquad
 \widetilde\ell(\xi)=|\xi|^{2s}\log\frac1{|\xi|^2}.
\]
Then there is $C<\infty$ such that, for all sufficiently small $\xi$,
\begin{equation}\label{quantitativesign:bound}
 \mathcal N^-(\xi)\ge\frac{2F}{\lambda^2}\,\widetilde\ell(\xi)-C|\xi|^2,
 \qquad
 \mathcal N^+(\xi)\ge-\frac{2F}{\lambda^2}\,\widetilde\ell(\xi)-C|\xi|^2 .
\end{equation}
Consequently, if $F\ne0$ then the component of $u$ whose sign is opposite to that of $F$ is nonzero and satisfies $\int|x|^{2s}u^{\mp}\,dx=\infty$ (with $u^-$ if $F>0$ and $u^+$ if $F<0$). If $\lambda>\lambda_*$, the constant $2F/\lambda^2$ is sharp: for $F>0$, $\mathcal N^-(\xi)/\widetilde\ell(\xi)\to2F/\lambda^2$ as $\xi\to0$.
\end{proposition}
\begin{proof}
Since $u,f\in L^1$, the Fourier equation $(\lambda+2\ell(\xi))\widehat u=\widehat f$ holds pointwise by continuity. Take real parts and subtract the value at $\xi=0$, where $\lambda M=F$ with $M=\int u$. With $\mathcal A=\int u(1-\cos x\cdot\xi)=\mathcal N^+-\mathcal N^-$ and $\mathcal B=\int f(1-\cos x\cdot\xi)=\mathcal B^+-\mathcal B^-$, where $\mathcal B^\pm=\int f^\pm(1-\cos x\cdot\xi)\ge0$, this gives \eqref{lowfrequencyidentity} without any sign assumption:
\[
 -2\ell(\xi)M=\mathcal B-(\lambda+2\ell(\xi))\mathcal A
 =\mathcal B^+-\mathcal B^--(\lambda+2\ell)\mathcal N^++(\lambda+2\ell)\mathcal N^- .
\]
By Proposition~\ref{stationaryregularity}, $u\to0$ at infinity, so there is $R_0$ with $f^+=(u^+)^{p-1}\le\frac\lambda4u^+$ on $\{|x|>R_0\}$. Using $1-\cos t\le t^2/2$ on $B_{R_0}$,
\[
 \mathcal B^+\le\frac\lambda4\mathcal N^++\frac{R_0^2}2\Bigl(\int f^+\Bigr)|\xi|^2 .
\]
For small $\xi$ one has $\ell(\xi)<0$ and $\lambda+2\ell(\xi)\ge3\lambda/4$, so $\mathcal B^+-(\lambda+2\ell)\mathcal N^+\le C|\xi|^2$. Also $\mathcal B^-\ge0$, $\mathcal N^-\ge0$ and $\lambda+2\ell<\lambda$. Hence
\[
 2M\,\widetilde\ell(\xi)=-2\ell(\xi)M\le C|\xi|^2+\lambda\,\mathcal N^-(\xi),
\]
which is the first inequality in \eqref{quantitativesign:bound} because $M=F/\lambda$. The second follows by applying the first to $-u$, which solves the same equation with $F$ replaced by $-F$ and $u^\pm$ interchanged.

If $F>0$, then $\mathcal N^-(\xi)>0$ for small $\xi$ because $\widetilde\ell(\xi)\gg|\xi|^2$, so $u^-\ne0$. If $\int|x|^{2s}u^-<\infty$, then $\mathcal N^-(\xi)/|\xi|^{2s}\le\int u^-(x)\,|x|^{2s}\,\frac{1-\cos(x\cdot\xi)}{|x\cdot\xi|^{2s}}\,dx\to0$ by dominated convergence, since $(1-\cos t)\le2^{1-2s}|t|^{2s}$ and the quotient tends to zero pointwise. This contradicts \eqref{quantitativesign:bound}, since $\widetilde\ell(\xi)/|\xi|^{2s}\to\infty$. The case $F<0$ is symmetric.

For sharpness let $\lambda>\lambda_*$ and $F>0$. By Proposition~\ref{nodal:leadingtail}, $u=-\frac{4C_{N,s}F}{\lambda^2}\log|x|\,|x|^{-D}+o(|x|^{-D}\log|x|)$, so $u^+$ has bounded support and $u^-=-u$ for large $|x|$. Since $\int C_{N,s}(1-\cos x\cdot\xi)|x|^{-D}\,dx=|\xi|^{2s}$, splitting $\log|x|=\log(1/|\xi|)+\log(|x||\xi|)$ gives $\int(1-\cos x\cdot\xi)\log|x|\,|x|^{-D}dx=C_{N,s}^{-1}|\xi|^{2s}\log(1/|\xi|)\,(1+o(1))$. The remainder terms are $o(|\xi|^{2s}\log(1/|\xi|))$ and the bounded part of $u^\pm$ contributes $O(|\xi|^2)$. Therefore $\mathcal N^-(\xi)=\frac{4F}{\lambda^2}|\xi|^{2s}\log\frac1{|\xi|}(1+o(1))=\frac{2F}{\lambda^2}\widetilde\ell(\xi)(1+o(1))$.
\end{proof}

\begin{corollary}[Directional moment divergence]
Under the hypotheses of Proposition~\ref{quantitativesign}, if $F>0$, then for every unit vector $e$,
\[
 \liminf_{t\downarrow0}\frac{\mathcal N^-(te)}{t^{2s}\log(1/t^2)}\ge\frac{2F}{\lambda^2},
 \qquad \int |x\cdot e|^{2s}u^-(x)\,dx=\infty.
\]
For $F<0$ the analogous statement holds with $u^+$ and $|F|$.
\end{corollary}
\begin{proof}
Apply \eqref{quantitativesign:bound} with $\xi=te$ and divide by $t^{2s}\log(1/t^2)$. If the directional moment were finite, the bound $1-\cos z\le C_s|z|^{2s}$ would give $\mathcal N^-(te)=O(t^{2s})$, a contradiction. Apply the same argument to $-u$ for $F<0$.
\end{proof}

\begingroup
\begin{theorem}[A sign obstruction for distributional subsolutions]\label{generalnonlinearobstruction}
Let $N\ge1$, $0<s<1$, and $\lambda>0$. Suppose that $u$ is bounded
and nonnegative, $f$ is measurable, and, for some $C<\infty$,
\[
 |f(x)|\le Cu(x)\quad\text{almost everywhere}.
\]
Assume, in the distributional sense, that
\[
 2Lu+\lambda u\le f,
\]
and that, for some $0\le\theta<\lambda$ and $R_0>0$,
\begin{equation}\label{nonlinearsubthresholdtail}
 f(x)\le\theta u(x)\quad\text{for almost every }|x|>R_0.
\end{equation}
Then $u=0$ almost everywhere. No finite-energy or spatial
integrability assumption is needed, and $f$ may change sign.

In particular, let $g:[0,\infty)\to\R$ be continuous, with
$g(0)=0$ and $\limsup_{t\downarrow0}|g(t)|/t<\infty$.
Every bounded nonnegative distributional subsolution of
$2Lu+\lambda u\le g(u)$ satisfying
\eqref{nonlinearsubthresholdtail} with $f=g(u)$ is zero.
Uniform decay \eqref{uniformdecayassumption} implies this tail condition
whenever $\limsup_{t\downarrow0}g(t)/t<\lambda$, in particular when
$g(t)=o(t)$.
\end{theorem}
\begin{proof}
Let $\phi_R(x)=e^{-|x|^2/R^2}$ and let $\varepsilon_R\to0$ be as in
Lemma~\ref{gaussiantests}. Nonnegative cutoff approximations to
$\phi_R$, together with \eqref{SchwartzLonebound}, justify Gaussian
testing of the distributional inequality. Thus
\[
 (\lambda-\theta-2\varepsilon_R)\int u\phi_R
 \le\int_{B_{R_0}}|f|
\]
for all sufficiently large $R$. Monotone convergence gives $u\in L^1$,
and $|f|\le Cu$ gives $f\in L^1$.

The positive distribution
$\nu=f-2Lu-\lambda u$ is a nonnegative Radon measure.
Choose a smooth radial cutoff $\chi$, nonincreasing in the radius,
equal to one near zero, and with $0\le\chi\le1$.
Testing the identity with $\chi(\cdot/T)\phi_R$ and sending
$T\to\infty$ gives
\[
 \int\phi_R\,d\nu
 =\int f\phi_R-\lambda\int u\phi_R-2\int uL\phi_R.
\]
Here monotone convergence applies on the left; convergence on the right
follows from the $W^{2,1}$ cutoff convergence and
\eqref{SchwartzLonebound}. The Gaussian lower bound yields
\[
 0\le\int\phi_R\,d\nu
 \le\|f\|_1+2\varepsilon_R\|u\|_1.
\]
Sending $R\to\infty$ proves that $\nu$ is a finite measure.

Suppose $M=\int u>0$, and define
\[
 \mathcal A(\xi)=\int u(x)(1-\cos(x\cdot\xi))\,dx,\qquad
 \mathcal B_f(\xi)=\int f(x)(1-\cos(x\cdot\xi))\,dx,
\]
with $\mathcal B_\nu(\xi)=\int(1-\cos(x\cdot\xi))\,d\nu(x)\ge0$.
The Fourier identity
$(\lambda+2\ell)\widehat u=\widehat f-\widehat\nu$
holds between continuous functions. Its value at zero gives
$\int f-\nu(\R^N)=\lambda M$; subtracting its real part at $\xi$
from this identity yields
\begin{equation}\label{subsolutiondefectidentity}
 \mathcal B_f(\xi)
 =(\lambda+2\ell(\xi))\mathcal A(\xi)
 -2\ell(\xi)M+\mathcal B_\nu(\xi).
\end{equation}
On the other hand, the tail hypothesis and $1-\cos t\le t^2/2$ give
$\mathcal B_f(\xi)\le\theta\mathcal A(\xi)+C_0|\xi|^2$.
For sufficiently small nonzero $\xi$, therefore,
\[
 \frac{\lambda-\theta}{2}\mathcal A(\xi)
 +2M|\xi|^{2s}\log\frac1{|\xi|^2}
 +\mathcal B_\nu(\xi)\le C_0|\xi|^2.
\]
Every term on the left is nonnegative, and the middle term divided
by $|\xi|^2$ tends to infinity because $s<1$. This contradiction
proves $u=0$. The assertions about $g$ follow from $|g(t)|\le C t$
on the bounded range of $u$ and the strict inequality at zero.
\end{proof}

\begin{lemma}[Automatic uniform continuity of bounded stationary profiles]\label{boundedprofilecontinuity}
Let $0<s<1$, $p>2$, and $\lambda\in\R$. Every real bounded
distributional solution of \eqref{EL} has a uniformly continuous
representative. More precisely, for every $\mu>2/(es)$,
\begin{equation}\label{boundedresolventidentity}
 u=G_\mu*\bigl(|u|^{p-2}u+(\mu-\lambda)u\bigr),
\end{equation}
where $G_\mu\in L^1$ is the resolvent kernel in
Lemma~\ref{nodal:kernel}. For every $0<\gamma<\min\{2s,1\}$,
\begin{equation}\label{boundedprofileholder}
 [u]_{C^{0,\gamma}}
 \le C_{N,s,\mu,\gamma}
       \bigl(\|u\|_\infty^{p-1}+|\mu-\lambda|\|u\|_\infty\bigr).
\end{equation}
No spatial integrability or decay is assumed.
More generally, for $\mu>2/(es)$, every bounded distributional
solution of $(2L+\mu)v=H$ with $H\in L^\infty$ satisfies
$v=G_\mu*H$ and is uniformly continuous.
\end{lemma}
\begin{proof}
The bounded distributional identity extends from compactly supported
tests to Schwartz tests by \eqref{SchwartzLonebound}.
Put $H=|u|^{p-2}u+(\mu-\lambda)u\in L^\infty$ and $z=G_\mu*H$.
For every Schwartz test $\varphi$, Fourier inversion in $L^1$ gives
\[
 G_\mu*((2L+\mu)\varphi)=\varphi.
\]
Indeed both factors are $L^1$, and their Fourier multipliers cancel.
Fubini therefore shows $(2L+\mu)z=H$ in distributions.
The bounded function $h=u-z$ satisfies $(2L+\mu)h=0$.
For a smooth frequency test supported away from zero, division by
$\mu+2\ell$ is smooth and produces an admissible Schwartz test.
Thus $\widehat h$ is supported at $\{0\}$.
A tempered distribution supported at a point is a finite sum of
Dirac derivatives, so $h$ is a polynomial. Boundedness makes it
constant, and $\mu h=0$ makes it zero. This proves
\eqref{boundedresolventidentity}.

Translations are continuous in $L^1$, so
\[
 \|u(\cdot+y)-u\|_\infty
 \le\|G_\mu(\cdot+y)-G_\mu\|_1\|H\|_\infty\longrightarrow0.
\]
For the quantitative estimate, choose
$\gamma<2\sigma<\min\{2s,1\}$.
The local kernel and derivative bounds \eqref{nodal:localG}, together
with the integrable derivative tail \eqref{nodal:kernelasymptotic},
give $\|G_\mu(\cdot+y)-G_\mu\|_1\le C_\gamma|y|^\gamma$.
One obtains this by integrating $|G_\mu|$ on $|x|\le2|y|$ and
$|y|\,|\nabla G_\mu|$ on its complement.
Substitution gives \eqref{boundedprofileholder}.
\end{proof}

\begin{theorem}[A sharp amplitude barrier at infinity for bounded positive profiles]\label{boundedpositivebarrier}
Let $N\ge1$, $0<s<1$, $p>2$, $\lambda>0$, and set
$a=\lambda^{1/(p-2)}$. Every nonzero bounded nonnegative
distributional solution of \eqref{EL} satisfies
\begin{equation}\label{positiveequilibriumbarrier}
 \operatorname*{ess\,liminf}_{|x|\to\infty}u(x)
 \le a\le
 \operatorname*{ess\,limsup}_{|x|\to\infty}u(x).
\end{equation}
Here the two quantities are the limits of the essential infimum and
supremum over complements of balls. Both bounds are sharp, as witnessed
by the constant solution $u\equiv a$.
Moreover,
\begin{equation}\label{positiveallLpdivergence}
 \int_{\R^N}u(x)^q\,dx=\infty\qquad\text{for every }q>0.
\end{equation}
More quantitatively, for every $0<\delta<a$, there are infinitely
many pairwise disjoint balls of one fixed positive radius, depending
on the profile and $\delta$, on which $u\ge a-\delta$.
The conclusions require neither finite energy nor a restriction on $p$
relative to a Sobolev exponent.
\end{theorem}
\begin{proof}
If the essential upper limit in \eqref{positiveequilibriumbarrier}
were less than $a$, there would be $b<a$ and $R_0>0$ with
$0\le u\le b$ outside $B_{R_0}$.
Then $u^{p-1}\le b^{p-2}u$ there, with $b^{p-2}<\lambda$.
Theorem~\ref{generalnonlinearobstruction} would give $u=0$,
a contradiction. This proves the lower bound on the upper limit.

If the essential lower limit were greater than $a$, there would
instead be $b>a$ with $u\ge b$ outside a fixed ball.
Thus $u^{p-1}-\lambda u\ge d>0$ there.
Gaussian testing is legitimate by \eqref{SchwartzLonebound}; since $u$
is bounded, the contribution from the fixed ball is bounded, and
\[
 d\int\phi_R-C
 \le\int(u^{p-1}-\lambda u)\phi_R
 =2\int uL\phi_R
 \le2\|u\|_\infty\|L\phi_R\|_1.
\]
The scaling identity in Lemma~\ref{gaussiantests} gives
\[
 \|L\phi_R\|_1
 \le R^{N-2s}\bigl(\|L\phi\|_1
                  +2\log R\,\|(-\Delta)^s\phi\|_1\bigr)
 =o(R^N).
\]
Both fixed Gaussian images are integrable by the same second-difference
estimate and tail integrability used in \eqref{SchwartzLonebound}.
Since $\int\phi_R=R^N\int\phi$, division by $R^N$ gives a
contradiction. This proves the other bound in
\eqref{positiveequilibriumbarrier}.

By Lemma~\ref{boundedprofilecontinuity}, choose the uniformly continuous
representative of $u$. The upper-limit bound gives points
$x_n\to\infty$ with $u(x_n)\ge a-\delta/2$.
Uniform continuity supplies a common radius $r>0$ such that
$u\ge a-\delta$ on every $B_r(x_n)$.
Extracting pairwise disjoint balls proves the final assertion and
\eqref{positiveallLpdivergence}.
\end{proof}

\begin{proposition}[Entire supersolutions at nonpositive multiplier]
\label{nonpositivemultipliersupersolution}
Let $N\ge1$, $0<s<1$, $\kappa\ge0$, $\lambda\le0$, and $u\ge0$ with
$\sup_{x\in\R^N}\int_{B_1(x)}u<\infty$. Write
$G_R(x)=(4\pi R^2)^{-N/2}e^{-|x|^2/(4R^2)}$ and
$M_R=\|G_R*u\|_\infty$. All inequalities below are distributional.
\begin{enumerate}[label=(\roman*)]
\item If $(2L+2\kappa(-\Delta)+\lambda)u\ge0$ and $\lambda<0$, then $u=0$.
\item If $(2L+2\kappa(-\Delta))u\ge0$ and $u\not\equiv0$, then
$\lim_{R\to\infty}M_R>0$. Thus the only nonnegative linear
supersolution at $\lambda=0$ in any $L^q$ with $1\le q<\infty$, or
among bounded uniformly decaying functions, is zero.
\item If $(2L+2\kappa(-\Delta)+\lambda)u\ge u^{p-1}$ with
$p>2$ and $u^{p-1}\in L^1_{\rm loc}$, then $u=0$.
\end{enumerate}
\end{proposition}
\begin{proof}
For a test function $\psi$, let $\mathcal W(\psi)$ denote the sum of the
suprema of $|\psi|$ over the unit cubes of the integer lattice.
The local mass bound yields $\int u|\psi|\le C_u\mathcal W(\psi)$.
Translations act on $\mathcal W$ with uniformly bounded norm, since
a translated cube meets at most a fixed number of lattice cubes.
Taylor's formula thus controls the symmetric difference in $\mathcal W$
by $C|z|^2\sum_{i,j}\mathcal W(\partial_{ij}\psi)$ for $|z|\le1$
and by $C\mathcal W(\psi)$ otherwise. Integration against the absolute
kernel gives the counterpart of \eqref{SchwartzLonebound} in
$\mathcal W$. This justifies testing with smooth cutoffs of translated
Gaussians and exchanging the convolution with $L$ by Fubini.

Set $v_R=G_R*u$. This is smooth with bounded derivatives at each fixed
$R$ by the local mass bound and Gaussian decay. The smoothed inequality
is $(2L+2\kappa(-\Delta)+\lambda)v_R\ge0$. In (iii), choose cutoffs
increasing to one. Monotone convergence on the source side and
convergence of the linear pairing show that the Gaussian average
of $u^{p-1}$ is finite and bounded by the linear expression.
Jensen's inequality gives
$(2L+2\kappa(-\Delta)+\lambda)v_R\ge v_R^{p-1}$.
The Gaussian semigroup makes $M_R$ nonincreasing in $R$ and gives
$v_{\sqrt2R}=G_R*v_R$. Since $|D^2G_R|\le C R^{-2}G_{\sqrt2R}$
and $u\ge0$,
\[
 \|D^2v_R\|_\infty\le C R^{-2}M_R.
\]
If $u\ne0$, then $M_R>0$. For fixed $R$, choose $x_n$ with
$v_R(x_n)\to M_R$. Along a subsequence $v_R(x_n+\cdot)$ converges in
$C^2_{\rm loc}$ to a function $w_R$ attaining its maximum $M_R$ at
zero. The smoothed inequalities pass to $w_R$ by the uniform Hessian
bound near the kernel singularity and the supremum bound against its
integrable tail. Likewise, $(G_R*w_R)(0)\le M_{\sqrt2R}$.
Put $D_R(z)=M_R-w_R(-z)\ge0$. Since $\nabla w_R(0)=0$,
$D_R(z)\le C R^{-2}M_R|z|^2$. The positive part of the interaction
kernel is supported in $B_{\rho_{N,s}}$ and has finite second moment.
Its contribution to $Lw_R(0)$ is at most $C R^{-2}M_R$.
The classical term is bounded above by $C\kappa R^{-2}M_R$.
Discarding the negative part of the kernel gives
\[
 0\le (2L+2\kappa(-\Delta)+\lambda)w_R(0)
 \le (C_\kappa R^{-2}+\lambda)M_R.
\]
This proves (i) for large $R$. In (iii) with $\lambda=0$,
the same upper bound, now with $M_R^{p-1}$ on the left, implies
$M_R^{p-2}\le C_\kappa R^{-2}$ and hence $M_R\to0$.

To prove (ii), retain the negative tail at the maximum.
Fix $r_1>\max\{1,\rho_{N,s}\}$ so large that $-K_{N,s}(r)$ is
decreasing for $r\ge r_1$. For all sufficiently large $R$,
\[
 -K_{N,s}(z)\ge c R^{-2s}\log R\,G_R(z)
 \qquad (|z|\ge r_1).
\]
For $r_1\le |z|\le R$, use $-K_{N,s}(z)\ge -K_{N,s}(R)$ and
$G_R(z)\le C R^{-N}$. For $|z|\ge R$, use the explicit kernel
formula and the positive infimum of $y^{-N-2s}e^{y^2/4}$ for
$y\ge1$. Also,
\[
 \int_{|z|\ge r_1}G_R(z)D_R(z)\,dz
 \ge M_R-M_{\sqrt2R}-C R^{-2}M_R,
\]
by $(G_R*w_R)(0)\le M_{\sqrt2R}$ and the Hessian bound on the
fixed ball $B_{r_1}$. The kernel is negative on the omitted interval
$\rho_{N,s}<|z|<r_1$, so that contribution can be discarded in an upper
bound. Evaluating the linear inequality at zero
now yields
\[
 0\le C_\kappa R^{-2}M_R
 -c R^{-2s}\log R\,\bigl(M_R-M_{\sqrt2R}-C R^{-2}M_R\bigr).
\]
Consequently, for all sufficiently large $R$,
\[
 M_{\sqrt2R}\ge
 \left(1-C_\kappa\frac{R^{-(2-2s)}}{\log R}\right)M_R .
\]
Along $R_j=2^{j/2}R_0$ the errors are summable since $s<1$.
Taking $R_0$ large enough that each factor is at least $1/2$,
their product stays strictly positive. By monotonicity in the scale,
$\lim_{R\to\infty}M_R>0$.
If $u\in L^q$ with $1\le q<\infty$, Young's inequality gives
$M_R\le C R^{-N/q}\|u\|_q$. For bounded uniformly decaying $u$,
split into the restriction to a ball and an arbitrarily small
bounded tail to obtain $M_R\to0$ as well. This proves (ii) and
contradicts the decay of $M_R$ obtained in (iii).
\end{proof}

\begin{corollary}[Sign change and the exact multiplier range for bounded positive profiles]\label{boundedLqsign}
Let $N\ge1$, $0<s<1$, $p>2$, and $\lambda\in\R$.
Every nonzero real bounded distributional solution of \eqref{EL}
that decays uniformly or belongs to $L^q$ for some $0<q<\infty$
changes sign. At nonpositive multiplier, every nonzero real solution
satisfying $\sup_x\int_{B_1(x)}|u|<\infty$ and
$|u|^{p-2}u\in L^1_{\rm loc}$ changes sign. In particular, a bounded
positive entire solution exists exactly when $\lambda>0$.
These conclusions allow Sobolev-supercritical powers.
\end{corollary}
\begin{proof}
By oddness it suffices to exclude nonnegative nonzero profiles.
For $\lambda>0$ the uniformly decaying case follows from
Theorem~\ref{nonnegativeobstruction}, and the $L^q$ case from
\eqref{positiveallLpdivergence}.
For $\lambda\le0$, apply
Proposition~\ref{nonpositivemultipliersupersolution}(iii).
Every bounded function satisfies the local mass hypothesis.
For $\lambda>0$, the constant $u\equiv\lambda^{1/(p-2)}$ gives
a bounded positive entire solution, proving the exact range.
\end{proof}

\begin{corollary}[Robustness under spatially varying potentials and nonlinearities]\label{spatialpotentialrobustness}
Let $N\ge1$, $0<s<1$, $p>2$, and $a,V\in L^\infty(\R^N;\R)$.
Assume that, for some $\delta>0$ and $R_0<\infty$,
\begin{equation}\label{positivetailpotential}
 \lambda+V(x)\ge\delta\quad\text{for almost every }|x|>R_0.
\end{equation}
Every bounded nonnegative distributional subsolution of
\begin{equation}\label{inhomogeneousEL}
 2Lu+(\lambda+V(x))u\le a(x)u^{p-1}
\end{equation}
that tends uniformly essentially to zero at infinity is identically zero.
Furthermore, for every $0<q<\infty$, every nonzero real bounded
distributional solution $u\in L^q(\R^N)$ of
\[
 2Lu+(\lambda+V(x))u=a(x)|u|^{p-2}u
\]
changes sign. Apart from \eqref{positivetailpotential}, the coefficients
may change sign and need not be small. There is no Sobolev-subcritical
restriction on $p$, and the potential need not converge at infinity.
\end{corollary}
\begin{proof}
For a nonnegative uniformly decaying subsolution, put
\[
 f(x)=a(x)u(x)^{p-1}+(\delta-\lambda-V(x))u(x).
\]
Boundedness gives $|f|\le C u$. Moreover, outside a sufficiently
large ball,
\[
 f(x)\le\|a\|_\infty u(x)^{p-1}
 \le\frac\delta2 u(x).
\]
Theorem~\ref{generalnonlinearobstruction}, with multiplier
$\delta$, applies.

For an arbitrary bounded solution of the equality, choose
$\mu>2/(es)$ and write
\[
 (2L+\mu)u=H,
 \qquad H=a(x)|u|^{p-2}u+(\mu-\lambda-V(x))u\in L^\infty.
\]
Lemma~\ref{boundedprofilecontinuity} gives $u=G_\mu*H$ and uniform
continuity. A uniformly continuous $L^q$ function, for any $q>0$,
tends uniformly to zero: otherwise disjoint balls of a common radius
on which $|u|$ is bounded below would contradict $\int|u|^q<\infty$.
The first assertion excludes nonnegative solutions; applying it to
$-u$ excludes nonpositive solutions.
\end{proof}

\begin{remark}[Localized defects do not restore positive localized states]
In particular, the corollary allows arbitrary bounded compactly supported
potentials when $\lambda>0$, and bounded spatial modulation of the
nonlinearity. More generally, it applies when $V$ converges uniformly
essentially to $V_\infty$ with $\lambda+V_\infty>0$, and to bounded
oscillatory potentials satisfying \eqref{positivetailpotential}.
Thus the sign obstruction survives localized defects even at powers
outside the finite-energy theory. Uniform positivity in
\eqref{positivetailpotential} is an explicit hypothesis; no automatic
multiplier sign is asserted for spatially varying potentials.
The strict tail gap in Theorem~\ref{generalnonlinearobstruction}
cannot simply be replaced by equality: a positive constant solves
$2Lu+\lambda u=\lambda u$.
\end{remark}

\begin{corollary}[Universal sign change for finite sums of focusing powers]\label{mixedpowerssign}
Let $a_j>0$ and $2<p_j\le2_s^*$ for $1\le j\le J$, with
$p_j<\infty$ and the upper endpoint included only when $N>2s$.
Every nonzero real weak solution
$u\in X\cap\bigcap_{j=1}^J L^{p_j}$ of
\[
 2Lu+\lambda u=\sum_{j=1}^J a_j|u|^{p_j-2}u,
 \qquad \lambda\in\R,
\]
has $\lambda>0$ and both signs. More precisely,
\begin{equation}\label{mixedpowersmultiplier}
 \lambda\|u\|_2^2
 =\sum_{j=1}^J a_j
 \left(1-\frac{N(p_j-2)}{2sp_j}\right)\|u\|_{p_j}^{p_j}
 +\frac2s S(u)>0.
\end{equation}
The conclusion concerns every such stationary profile, independently
of whether a constrained minimum is attained.
\end{corollary}
\begin{proof}
The regularity proof of Proposition~\ref{stationaryregularity}
extends to this finite sum. To see the relevant integrability point,
put $P=\max_jp_j$ and write the source as $V(x)u$.
On $\{|u|\le1\}$ the potential $V$ is bounded; on
$\{|u|>1\}$ it is bounded by $C|u|^{P-2}$.
For $P<2_s^*$, the strict-gain bootstrap uses this largest power
and treats the bounded part as a bounded multiple of $u$.
For $P=2_s^*$, the unbounded part belongs to $L^{N/(2s)}$,
so the truncation and contraction argument
\eqref{criticalpotentialcontraction} applies. Thus
$u\in L^\infty\cap C_0$.
The source is $C^1$ on bounded intervals, so the derivative bootstrap
and localized Pohozaev tests also apply. They give
\[
 2A(u)+\lambda\|u\|_2^2=\sum_j a_j\|u\|_{p_j}^{p_j},
 \qquad
 2sA(u)+2S(u)=\sum_j\frac{Na_j(p_j-2)}{2p_j}
                                      \|u\|_{p_j}^{p_j}.
\]
Eliminating $A(u)$ proves \eqref{mixedpowersmultiplier}.
Every coefficient in its sum is nonnegative, and $S(u)>0$ for
nonzero $u\in L^2$, so $\lambda>0$.
Theorem~\ref{generalnonlinearobstruction} excludes $u\ge0$;
oddness of the source excludes $u\le0$ by applying it to $-u$.
\end{proof}
\endgroup

In particular, by Theorem~\ref{intro:nonexistence}, every real
normalized minimizer has both signs and cannot be made nonnegative
by a translation and a global sign change.

\begin{proposition}[Failure of positivity preservation]\label{nopositivity}
For every $t>0$, the semigroup operator $e^{-tL}$ is not positivity preserving. Neither is $e^{-t(L+a)}$ for any real constant $a$.
\end{proposition}
\begin{proof}
Its bounded continuous multiplier is $m_t(\xi)=e^{-t\ell(\xi)}$. If the translation-invariant operator preserved positivity, its convolution distribution would be a positive measure. Boundedness and continuity of its Fourier transform at zero make this measure finite; consequently $|m_t(\xi)|\le m_t(0)$. But $m_t(0)=1$ and $m_t(\xi)>1$ for $0<|\xi|<1$. Multiplication by $e^{-ta}>0$ leaves this contradiction unchanged.
\end{proof}

\section{Sign criteria for general operators}\label{sec:general}
\label{sec:generaloperators}
\begingroup
The Fourier argument extends to operators with a sufficiently negative
low-frequency symbol. A difference of fractional Laplacians illustrates
the criterion.

Consider the translation-invariant operator
\begin{equation}\label{generaloperatorframework}
 \mathcal T u=-\operatorname{div}(B\nabla u)
    +\operatorname{PV}\int_{\R^N}(u(x)-u(x-z))K(z)\,dz,
\end{equation}
where $B$ is a constant symmetric nonnegative matrix, $K$ is real and
even, and
\[
 \int_{\R^N}\min\{|z|^2,1\}|K(z)|\,dz<\infty.
\]
Its real continuous Fourier symbol is
\[
 m(\xi)=\xi\cdot B\xi+\int(1-\cos(\xi\cdot z))K(z)\,dz,
 \qquad m(0)=0.
\]
Bounded distributional solutions are defined by duality with compactly
supported smooth tests, as in \eqref{boundeddistributionaldefinition}.
The absolute kernel condition gives
$\|\mathcal T\varphi\|_1\le C\|\varphi\|_{W^{2,1}}$,
so the Gaussian approximations used earlier remain legitimate.

\begin{theorem}[An abstract low-frequency sign obstruction]\label{abstractsigncriterion}
Assume there is a sequence $\xi_n\ne0$, $\xi_n\to0$, such that
\begin{equation}\label{abstractnegativefrequency}
 m(\xi_n)<0,\qquad \frac{-m(\xi_n)}{|\xi_n|^2}\longrightarrow\infty.
\end{equation}
Let $\lambda>0$. Suppose $u\ge0$ and $u,f\in L^1(\R^N)$ satisfy
$2\mathcal T u+\lambda u=f$ in distributions, and, for some
$0\le\theta<\lambda$ and $R_0>0$,
\[
 f(x)\le\theta u(x)\quad\text{for almost every }|x|>R_0.
\]
Then $u=0$ almost everywhere.

If, in addition, $\phi_R=e^{-|x|^2/R^2}$ satisfies
\begin{equation}\label{abstractgaussiancondition}
 \mathcal T\phi_R\ge-\varepsilon_R\phi_R,
 \qquad \varepsilon_R\to0,
\end{equation}
the same conclusion holds for bounded nonnegative distributional
solutions of $2\mathcal T u+\lambda u=g(u)$ whenever $g$ is continuous,
$g(0)=0$, $|g(t)|\le Ct$ on the range of $u$, and
$g(u)\le\theta u$ outside a ball for some $\theta<\lambda$.
For $g(u)=u^{p-1}$, uniform decay is sufficient for this tail condition
for every $p>2$.
\end{theorem}
\begin{proof}
Suppose $M=\int u>0$. Put
$\mathcal A(\xi)=\int u(1-\cos(x\cdot\xi))\ge0$ and
$\mathcal B(\xi)=\int f(1-\cos(x\cdot\xi))$.
The continuous Fourier identity, evaluated at $\xi$ and at zero, gives
\[
 \mathcal B=(\lambda+2m)\mathcal A-2mM,
 \qquad \mathcal B\le\theta\mathcal A+C|\xi|^2.
\]
Along the sequence in \eqref{abstractnegativefrequency}, continuity
of $m$ gives, for sufficiently large $n$,
\[
 \frac{\lambda-\theta}{2}\mathcal A(\xi_n)
           +2M|m(\xi_n)|\le C|\xi_n|^2,
\]
contradicting \eqref{abstractnegativefrequency}.
For the bounded-solution assertion, Gaussian testing first gives
\[
 (\lambda-\theta-2\varepsilon_R)\int u\phi_R
       \le\int_{B_{R_0}}|g(u)|.
\]
Thus $u\in L^1$ and $g(u)\in L^1$, and the first assertion applies.
\end{proof}

\begin{remark}[Which operator properties must be checked]\label{abstractscope}
Kernel monotonicity is not used in Theorem~\ref{abstractsigncriterion}.
The quantitative negative low-frequency condition is the Fourier
input; integrability or \eqref{abstractgaussiancondition} supplies the
admissible global tests. To conclude that \emph{every} nonzero
finite-energy stationary solution changes sign for arbitrary initial
$\lambda\in\R$, one must also prove regularity and $\lambda>0$ in that
operator's energy class. The Pohozaev identity supplies these steps
for the logarithmic symbol, but they do not follow just from a signed
nonmonotone kernel.
At the Fourier step, additions with symbol $O(|\xi|^2)$ preserve
\eqref{abstractnegativefrequency}; their integrability and multiplier
properties still require verification.
A constant zeroth-order term can be absorbed by replacing $m$ with
$m-m(0)$ and $\lambda$ with $\lambda+2m(0)$.

For example, if $\int |z|^2|K(z)|\,dz<\infty$, then
\[
 |m(\xi)|\le\left(\|B\|+\frac12\int|z|^2|K(z)|\,dz\right)|\xi|^2.
\]
Such a kernel cannot satisfy \eqref{abstractnegativefrequency}, even
if it changes sign and monotonicity in precisely the same order as
$K_{N,s}$. Theorem~\ref{abstractsigncriterion} therefore gives no conclusion
for kernels with finite absolute second moment.
\end{remark}

\begin{theorem}[A nonlogarithmic application: competing fractional orders]\label{competingfractionalsign}
Let $N\ge1$, $0<t<s<1$, $\kappa>0$, and
\[
 \mathcal T_{s,t}=(-\Delta)^s-\kappa(-\Delta)^t.
\]
For $p$ in \eqref{stationaryrange}, every nonzero real weak solution
$u\in H^s(\R^N)\cap L^p(\R^N)$ of
\begin{equation}\label{competingfractionalequation}
 2\mathcal T_{s,t}u+\lambda u=|u|^{p-2}u,
 \qquad \lambda\in\R,
\end{equation}
has $\lambda>0$ and changes sign. More precisely,
\begin{equation}\label{competingfractionalmultiplier}
 \lambda\|u\|_2^2
 =\left(1-\frac{N(p-2)}{2sp}\right)\|u\|_p^p
       +2\kappa\left(1-\frac ts\right)
                        \|(-\Delta)^{t/2}u\|_2^2>0.
\end{equation}
In the mass-subcritical range $2<p<2+4s/N$, the constrained energy
\[
 \|(-\Delta)^{s/2}u\|_2^2
       -\kappa\|(-\Delta)^{t/2}u\|_2^2-\frac1p\|u\|_p^p
\]
attains its infimum at every prescribed norm $c>0$. All real minimizers
change sign and have $\lambda>-2m_0$, where
$m_0=\min_{r\ge0}(r^{2s}-\kappa r^{2t})$ is the spectral bottom of $\mathcal T_{s,t}$.
\end{theorem}
\begin{proof}
Its symbol is $m(r)=r^{2s}-\kappa r^{2t}$, so
$m(r)\sim-\kappa r^{2t}$ at zero, proving
\eqref{abstractnegativefrequency}.
For the Gaussian $\phi=e^{-|x|^2}$, write $F_j=(-\Delta)^j\phi$.
The fractional Gaussian tail in \eqref{gaussiantailfrac}, at each order,
gives $F_j(x)=-c_j|x|^{-N-2j}(1+o(1))$ with $c_j>0$.
Consequently
\[
 \mathcal T_{s,t}\phi_R(x)
 =R^{-2t}\bigl(R^{-2(s-t)}F_s-\kappa F_t\bigr)(x/R)
 \ge-C R^{-2t}\phi_R(x).
\]
Indeed $-\kappa F_t$ is eventually positive and dominates $F_s$
uniformly for the coefficient $R^{-2(s-t)}\in[0,1]$;
on the remaining fixed ball divide by $\phi>0$.
This proves \eqref{abstractgaussiancondition}.

The shifted resolvent has the full $2s$-derivative Mikhlin gain.
The subcritical and critical-potential bootstraps of
Proposition~\ref{stationaryregularity} therefore give
$u\in L^\infty\cap C_0$ and the derivative regularity for localized
dilation tests. Writing $S_j=\|(-\Delta)^{j/2}u\|_2^2$ and
$P=\|u\|_p^p$, those tests and the equation give
\[
 2S_s-2\kappa S_t+\lambda\|u\|_2^2=P,\qquad
 2sS_s-2\kappa tS_t=\frac{N(p-2)}{2p}P.
\]
Their elimination gives \eqref{competingfractionalmultiplier}; its
right side is positive for nonzero $u$ throughout the stated range.
Theorem~\ref{abstractsigncriterion} applied to $u$ or $-u$ now excludes
one sign.

\emph{Existence.}
Write $Q(v)=S_s(v)-\kappa S_t(v)$, $\mathcal E(v)=Q(v)-\|v\|_p^p/p$,
and $I(c)=\inf_{\|v\|_2=c}\mathcal E(v)$. The symbol attains its minimum
$m_0<0$ at $r_0=(\kappa t/s)^{1/(2(s-t))}$. Let
$\eta$ be a real Schwartz function with compact Fourier support and
$\|\eta\|_2=1$. For large $R$, set
\[
 v_R(x)=\sqrt2\,cR^{-N/2}\eta(x/R)\cos(r_0x_1).
\]
Its Fourier support consists of two disjoint packets of width $O(R^{-1})$
centered at $\pm r_0e_1$, so $\|v_R\|_2=c$. A Taylor estimate at those
minima gives $0\le Q(v_R)-m_0c^2\le CR^{-2}$.
After rescaling $x=Ry$, periodic averaging of $|\cos(r_0Ry_1)|^p$
against $|\eta(y)|^p$ gives
$\|v_R\|_p^p=C_{\eta,p,c}R^{-N(p-2)/2}(1+o(1))$, with
$C_{\eta,p,c}>0$. Since $N(p-2)/2<2s<2$, this proves $I(c)<m_0c^2$.

At fixed norm, lower-order interpolation and the mass-subcritical
Gagliardo--Nirenberg inequality give
$\mathcal E(v)\ge \tfrac12 S_s(v)-C(c)$ after absorption.
Thus minimizing sequences are bounded in $H^s$. For any minimizing
sequence at norm $c$, the bound $Q(v)\ge m_0c^2$ gives
$\liminf_n\|v_n\|_p^p\ge p(m_0c^2-I(c))>0$. For $\theta>1$,
\[
 \mathcal E(\theta v_n)
 =\theta^2\mathcal E(v_n)
 -\frac{\theta^p-\theta^2}{p}\|v_n\|_p^p,
\]
so $I(\theta c)<\theta^2I(c)$. In particular
$I(c)<I(a)+I(b)$ whenever $a,b>0$ and $a^2+b^2=c^2$.

By the fractional vanishing lemma \cite[Lemma 2.1]{ChenGao2019},
applied at an order $\sigma\le s$ as in the proof of
Lemma~\ref{criticalvanishing}, the lower bound on $\|v_n\|_p$ excludes
vanishing. After translations, local compactness gives a nonzero weak
limit $v$ in $H^s$ and almost-everywhere convergence along a subsequence.
With $w_n=v_n-v$, the squared norms and $Q$ split by weak convergence,
and the nonlinear term splits by Brezis--Lieb \cite{BrezisLieb1983}.
Set $a=\|v\|_2$ and $b=(c^2-a^2)^{1/2}$. If $b>0$, rescaling $w_n$
to norm $b$ changes its energy by $o(1)$, giving
$I(c)\ge I(a)+I(b)$, a contradiction. Thus $a=c$ and
$\|w_n\|_2\to0$. Interpolation gives $\|w_n\|_p\to0$ and
$S_t(w_n)\to0$, so $\mathcal E(w_n)=S_s(w_n)+o(1)$.
The energy splitting now gives $\mathcal E(v)=I(c)$ and convergence
in $H^s$. Every real minimizer $u$ solves \eqref{competingfractionalequation}
by the Lagrange multiplier rule and hence changes sign. Testing with $u$
and using $Q(u)=I(c)+\|u\|_p^p/p$ gives
\[
 (\lambda+2m_0)c^2=2\bigl(m_0c^2-I(c)\bigr)
                     +\left(1-\frac2p\right)\|u\|_p^p>0.
\]
The strict inequality follows from binding.
\end{proof}

\begin{remark}[The two changes are present, but the spectral test is decisive]
The kernel in this example is
$C_{N,s}r^{-N-2s}-\kappa C_{N,t}r^{-N-2t}$.
It changes from positive to negative at
$R_{\rm sign}=(C_{N,s}/(\kappa C_{N,t}))^{1/(2(s-t))}$,
and its derivative changes from negative to positive at
\[
 R_{\rm mon}=\left(\frac{N+2s}{N+2t}\right)^{1/(2(s-t))}
                  R_{\rm sign}>R_{\rm sign}.
\]
Thus it has the same qualitative sign and monotonicity pattern as
the logarithmic kernel. The preceding proof verifies the spectral,
Gaussian, regularity, and multiplier hypotheses separately; it does
not infer them from that pattern.
\end{remark}

\endgroup

\section{Spatial decay, resonance, and source-moment cancellation}\label{sec:radialnodal}
\subsection{Nodal domains, radial zeros, and the scope of a count}\label{nodal:definitions}
For a continuous real function $u$, put
\[
 Z(u)=\{x:u(x)=0\},\qquad \Omega_\pm(u)=\{x:\pm u(x)>0\}.
\]
A nodal domain is a connected component of $\{u\ne0\}$. The sign is constant on each such component. By Theorem~\ref{intro:nonexistence}, every nonzero real finite-energy solution in its exponent range has at least two nodal domains. Indeed, points of opposite signs cannot lie in one connected component of $\{u\ne0\}$, and every path joining them intersects $Z(u)$.

For $u(x)=q(|x|)$ define the radial sign-change count by
\[
 \operatorname{sc}(q)=\sup\{k:\ \exists\,0<r_0'<\cdots<r_k',\quad
 q(r_j')q(r_{j+1}')<0\ (0\le j<k)\}\in\mathbb N\cup\{0,\infty\}.
\]
This definition does not count a zero at which the sign merely touches zero. Let $n_q(R)$ denote the number of distinct positive zero radii in $(0,R)$, allowing $+\infty$. Each positive zero radius gives an entire nodal sphere. Thus ``finitely many zeros'' below means finitely many positive \emph{radii}; a nodal sphere is not a finite point set in $\R^N$. If $N\ge2$, $q(0)\ne0$, and $q$ has exactly $k$ positive zeros, all simple, its nodal domains are a central ball and $k$ successive annular regions, so their number is $k+1$. In dimension one an even profile with $k$ positive simple zeros instead has $2k$ crossings and $2k+1$ nodal intervals.

Radial sign change supplies at least one positive zero radius, but alone establishes neither isolated zeros nor a finite count. Uniqueness of an orbit and invertibility of a radial linearization likewise do not by themselves imply simplicity of its spatial zeros.

Chen--Chen--Hauer give an extension characterization of $L$
\cite[Theorem 1.3]{CCH}. Differentiating the fractional extension
energy in the order produces a signed bulk weight, because the
derivative of $y^{1-2s}$ contributes $-2\log y$. The resulting
identity on the fractional harmonic extension therefore gives no
positive bulk energy for the usual extension-based nodal-domain
argument.

\subsection{Above-edge resolvents and automatic algebraic decay}\label{nodal:tailsection}
Throughout this subsection $D=N+2s$, $0<s<1$, and
\[
 \lambda_*=\frac{2}{es},\qquad \lambda>\lambda_*,\qquad
 R_\lambda=(2L+\lambda)^{-1}.
\]
We use the convolution kernel $G_\lambda$ normalized by $R_\lambda f=G_\lambda*f$. This convention makes $\int G_\lambda=1/\lambda$ independently of the unitary Fourier convention for $\widehat u$.

\begin{lemma}[Resolvent kernel]\label{nodal:kernel}
The kernel $G_\lambda$ is radial, belongs to $L^1$, and is smooth away from zero. For every fixed multi-index $\alpha$, as $r=|x|\to\infty$,
\begin{equation}\label{nodal:kernelasymptotic}
 D^\alpha G_\lambda(x)
 =\frac{2}{\lambda^2}D^\alpha K_{N,s}(x)
 +O\bigl(r^{-N-4s-|\alpha|}(1+\log r)^2\bigr)
 +O(r^{-M}),
\end{equation}
where $M$ can be chosen arbitrarily large and $K_{N,s}$ is defined in \eqref{kernelconstantsintro}. For each $0<\sigma<\min\{s,N/2\}$ and each integer $j\ge0$,
\begin{equation}\label{nodal:localG}
 |D^jG_\lambda(x)|\le C_j|x|^{-N+2\sigma-j}\quad(0<|x|\le1).
\end{equation}
In particular,
\[
 G_\lambda(r)=-\frac{4C_{N,s}}{\lambda^2}\frac{\log r}{r^D}+O(r^{-D}).
\]
\end{lemma}
\begin{proof}
The denominator of $m_\lambda(\xi)=(\lambda+2\ell(\xi))^{-1}$ is strictly positive. Near zero write
\[
 m_\lambda=\frac1\lambda-\frac{2\ell}{\lambda^2}
       +\frac{4\ell^2}{\lambda^2(\lambda+2\ell)}.
\]
Away from the spatial origin the convolution distribution of $L$ is $-K_{N,s}$, so the second term gives $2K_{N,s}/\lambda^2$. Insert a smooth frequency cutoff equal to one near zero. Derivatives of the remainder on a low-frequency annulus of radius $2^{-j}$ are bounded by
$C_\alpha 2^{-j(4s-|\alpha|)}(1+j)^2$. Scaling and integration by parts on the annuli give the first error in \eqref{nodal:kernelasymptotic}, including any fixed spatial derivatives. The complementary multiplier has integrable derivatives of sufficiently high order and contributes $O(r^{-M})$ away from zero. At high frequency the multiplier has order $-2s$ with an additional logarithmic denominator. A high-frequency dyadic decomposition gives \eqref{nodal:localG} for every $0<\sigma<\min\{s,N/2\}$. Local integrability and the tail estimate give $G_\lambda\in L^1$. Its Fourier multiplier at zero is $1/\lambda$, which proves the integral identity.
\end{proof}

\begin{proposition}[Decay and the leading signed tail]\label{nodal:leadingtail}
Let $p$ satisfy \eqref{stationaryrange} and let $u\in X$ be a real solution of
\[
 2Lu+\lambda u=|u|^{p-2}u,\qquad \lambda>\lambda_*.
\]
Then, with $f=|u|^{p-2}u$,
\begin{equation}\label{nodal:decaybound}
 |u(x)|\le C\,\frac{\log(e+|x|)}{(1+|x|)^D},\qquad u,f\in L^1.
\end{equation}
If $F=\int f\ne0$, then, uniformly in direction,
\begin{equation}\label{nodal:leadingtailformula}
 u(x)=-\frac{4C_{N,s}F}{\lambda^2}\frac{\log|x|}{|x|^D}
       +o\bigl(|x|^{-D}\log|x|\bigr),\qquad \lambda\int u=F.
\end{equation}
If $F\ne0$, the differentiated asymptotic is
\begin{equation}\label{nodal:gradient-tail}
 \nabla u(r\omega)=
 \frac{4C_{N,s}DF}{\lambda^2}\,\omega\,\frac{\log r}{r^{D+1}}
       +o(r^{-D-1}\log r)
 \qquad(r\to\infty),
\end{equation}
uniformly in $\omega\in\mathbb S^{N-1}$. The profile therefore
has a fixed sign outside a ball and is strictly monotone toward
zero along every ray there. For $N\ge2$ it has exactly one
unbounded nodal domain.
\end{proposition}
\begin{proof}
Proposition~\ref{stationaryregularity} gives $u\in L^\infty\cap C_0$ and $u=G_\lambda*f$. Put $w(x)=\log(e+|x|)(1+|x|)^{-D}$. The bounds of Lemma~\ref{nodal:kernel}, splitting the convolution where either argument has size at least $|x|/2$, imply $|G_\lambda|*w\le Cw$. Write
\[
 f=h+Vu,\qquad h=\mathbf1_{B_R}f,\qquad
 V=\mathbf1_{\R^N\setminus B_R}|u|^{p-2}.
\]
For sufficiently large $R$, $\|V\|_\infty$ makes $z\mapsto G_\lambda*(Vz)$ a contraction both on $L^\infty$ and on the Banach space with norm $\sup|z|/w$. The compact bounded source satisfies $|G_\lambda*h|\le C_Rw$. Uniqueness in $L^\infty$ identifies the weighted solution with $u$, proving \eqref{nodal:decaybound}. Hence $f=O(w^{p-1})=o(w)$ and $f\in L^1$.

For the convolution asymptotic, on $|y|\le|x|/2$ divide $G_\lambda(x-y)$ by $|x|^{-D}\log|x|$ and use dominated convergence. On the complement, the region near the kernel singularity is $o(w(x))$ because $f=O(w^{p-1})$, while the region where both arguments are large is bounded by $Cw(x)\int_{|y|>|x|/2}|f(y)|dy$. This proves \eqref{nodal:leadingtailformula}. Integrating the convolution gives $\lambda\int u=F$.

To justify differentiation despite the singularity of
$\nabla G_\lambda$, fix an evaluation point $x$ with $r=|x|\ge2$.
Let $\chi_r(z)=\chi(z/r)$, where $\chi$ is smooth, is one on
$B_{1/4}$, and is supported in $B_{1/2}$. Keep $r$ fixed
when taking the convolution derivative at $x$. In distributions,
and then pointwise by continuity, one has
\[
 \nabla u(x)
 =\int (1-\chi_r(x-y))\,\nabla G_\lambda(x-y)f(y)\,dy
   +((\chi_r G_\lambda)*\nabla f)(x)
   -([(\nabla\chi_r)G_\lambda]*f)(x).
\]
The first term uses the ordinary derivative off zero. The
second transfers the derivative to the source inside the
cutoff. Proposition~\ref{stationaryregularity} gives bounded
$\nabla u$ and thus bounded $\nabla f$, which makes the
second convolution absolutely convergent. On the support
of $\nabla\chi_r$, $|x-y|$ is comparable to $r$ and
$|\nabla\chi_r|\le C/r$. Consequently the third term is
$O(r^{-D-1}\log r)\int_{|y|\ge r/2}|f(y)|\,dy$.
The first term is $O(r^{-D-1}\log r)$ by
Lemma~\ref{nodal:kernel} and $f\in L^1$.

For the second term, $|y|\ge r/2$ and
$|\nabla f(y)|\le(p-1)|u(y)|^{p-2}|\nabla u(y)|$.
Choose any $0<d<D$ and set
$M(r)=\sup_{|x|\ge r}|\nabla u(x)|$. The preceding bounds
and \eqref{nodal:decaybound} give, for large $r$,
\[
 M(r)\le Cr^{-D-1}\log r+Cr^{-d(p-2)}M(r/2).
\]
Iterate this inequality a fixed integer number $k$ of times
with $kd(p-2)>D+1$, using boundedness of $M$ on the final
term. This gives $M(r)=O(r^{-D-1}\log r)$. Therefore
$\nabla f=o(r^{-D-1}\log r)$, and the second convolution is
of that smaller order. The cutoff derivative term is also
of smaller order by integrability of $f$. In the first term,
for each fixed $y$ the leading gradient agrees, uniformly
in direction, with $\nabla G_\lambda(x)$ after division by
$r^{-D-1}\log r$. The cutoff keeps its argument at distance
at least $r/4$, providing an integrable majorant proportional
to $|f(y)|$. Dominated convergence and
\eqref{nodal:kernelasymptotic} give \eqref{nodal:gradient-tail}.
The exterior of a ball is connected for $N\ge2$ and has
one sign by \eqref{nodal:leadingtailformula}; this proves
the assertion about unbounded nodal domains.
\end{proof}

\begin{corollary}[Sharp weighted integrability above the edge]
Under the hypotheses of Proposition~\ref{nodal:leadingtail}, assume $F\ne0$. For $1\le q<\infty$ and $\beta\in\R$,
\[
 (1+|x|)^\beta u\in L^q(\R^N)
 \quad\Longleftrightarrow\quad \beta<N+2s-N/q.
\]
In particular, the sharp weighted $L^1$ threshold is $\beta=2s$, with failure at equality.
\end{corollary}
\begin{proof}
The uniform asymptotic \eqref{nodal:leadingtailformula} bounds $|u|$ above and below by positive multiples of $r^{-N-2s}\log r$ for large $r$. Polar integration reduces the assertion to convergence of $\int_2^\infty r^{q(\beta-N-2s)+N-1}(\log r)^q\,dr$. Local integrability follows from boundedness.
\end{proof}

\begin{remark}[The multiplier gap is a hypothesis]\label{nodal:gapscope}
The general stationary Pohozaev theorem proves $\lambda>0$, while constrained minimizers satisfy $\lambda>\lambda_*$. If $0<\lambda<\lambda_*$ the denominator $\lambda+2\ell$ vanishes at two positive radial frequencies. At $\lambda=\lambda_*$ it has a double radial zero. The next result treats both cases for radial solutions in an explicit exponent range.
\end{remark}

\subsection{Algebraic tails at resonant multipliers for radial solutions}
For $\lambda>0$, a \emph{resonant sphere} is the frequency set
$\{\xi\in\R^N:|\xi|=\rho\}$ associated with a positive root $\rho$ of
\begin{equation}\label{nodal:resonantdef}
 \lambda+2\rho^{2s}\log(\rho^2)=0.
\end{equation}
The radial symbol $\ell(r)=r^{2s}\log(r^2)$ has its unique minimum
at $r_*=e^{-1/(2s)}$, with $\ell(r_*)=-1/(e\,s)$ and
$\ell''(r_*)=4s r_*^{2s-2}>0$. Thus there are two simple positive
roots when $0<\lambda<\lambda_*$, one double root $r_*$ when
$\lambda=\lambda_*$, and no root when $\lambda>\lambda_*$.
In dimension one each sphere consists of the two points $\pm\rho$.

\begin{proposition}[Automatic radial decay at and below the spectral edge]
\label{nodal:resonantdecay}
Let $p$ satisfy \eqref{stationaryrange}, and let
$u\in X\cap L^p(\R^N)$ be a real radial stationary solution at
$0<\lambda\le\lambda_*$. Put $j=1$ when $\lambda<\lambda_*$ and
$j=2$ when $\lambda=\lambda_*$. Assume $N\ge2$ if $j=2$, and suppose
\begin{equation}\label{nodal:resonantp}
 p-2\ge\frac{2j}{N}.
\end{equation}
Thus $p=2+2/N$ below the edge and $p=2+4/N$ at the edge
are included. Put
$f=|u|^{p-2}u$ and $F=\int_{\R^N}f$. Then $u,f\in L^1$,
$\lambda\int u=F$, and
\[
 |u(x)|\le C\frac{\log(e+|x|)}{(1+|x|)^{N+2s}}.
\]
If $F\ne0$, the signed leading term is exactly
\eqref{nodal:leadingtailformula}. In that case the sharp weighted condition is
\begin{equation}\label{nodal:resonantweightedsharp}
 (1+|x|)^b\{\log(e+|x|)\}^{-\gamma}u\in L^2
 \quad\Longleftrightarrow\quad
 b<\frac N2+2s
 \ \text{or}\
 b=\frac N2+2s,\ \gamma>\frac32 .
\end{equation}
The radial Fourier transform of
$f$ is $C^j$ and vanishes through order $j-1$ at every positive
zero of $\lambda+2\ell$. These are conditional tail conclusions
for stationary solutions in the stated multiplier range.
\end{proposition}
\begin{proof}
Write $a_0=(N-1)/2$ and $D=N+2s$. Proposition~\ref{stationaryregularity}
gives $u\in H^1\cap L^\infty$. The radial $H^1$ bound gives
$u(r)=o(r^{-a_0})$: integrate the derivative of $r^{N-1}|u(r)|^2$
from $r$ to a sequence tending to infinity along which this quantity
tends to zero, discard the nonnegative derivative of the weight,
and bound the remaining product by Cauchy--Schwarz.

Choose smooth radial frequency cutoffs $\chi_i$, equal to one near
the respective resonant spheres of radii $\rho_i$, with disjoint annular
supports. Put $\chi_0=1-\sum_i\chi_i$. Since $f\in L^2$ by boundedness
of $u$, the Fourier equation gives
\[
 u=G_0*f+\sum_i w_i,\qquad
 \widehat w_i=\chi_i\widehat u,\qquad
 \widehat{G_0*f}=\frac{\chi_0}{\lambda+2\ell}\widehat f .
\]
The kernel is normalized as in Lemma~\ref{nodal:kernel}.
Its proof, using the same expansion at zero, applies to the
truncated multiplier $\chi_0/(\lambda+2\ell)$. In particular, $G_0\in L^1$,
and it has the far-field expansion in \eqref{nodal:kernelasymptotic}
with $\lambda$ in place of the above-edge parameter.

On each annulus, factor
$\lambda+2\ell(\xi)=(|\xi|^2-\rho_i^2)^j b_i(\xi)$
with $b_i$ smooth and nonvanishing there. Thus
\[
 (-\Delta-\rho_i^2)^j w_i=h_i,\qquad
 \widehat h_i=(\chi_i/b_i)\widehat f.
\]
The multiplier for $h_i$ is smooth and compactly supported. Its
convolution kernel is Schwartz, so it preserves every pointwise decay
bound $O((1+r)^{-b})$ and every weighted $L^2$ bound
$\|(1+|x|)^\beta f\|_2<\infty$ with $\beta\ge0$.
The functions $(-\Delta-\rho_i^2)^k w_i$ for $0\le k<j$ are smooth,
radial and in $L^2$, since their Fourier transforms have compact support.

\emph{Radial Helmholtz estimate.}
For a single factor, conjugation by $r^{a_0}$ on $r\ge1$ gives an ODE
with homogeneous part
\[
 y''+\left(\rho_i^2-\frac{(N-1)(N-3)}{4r^2}\right)y=0.
\]
This equation has a bounded fundamental pair with bounded derivatives
and constant nonzero Wronskian. Indeed, in the rotating coordinates of
the free sine and cosine system the coefficient matrix is $O(r^{-2})$.
The fundamental matrix and its inverse have bounded norms by Gronwall's
inequality, and both converge at infinity. Each nonzero homogeneous
solution therefore has a nonzero sinusoidal leading term.
For integrable conjugated forcing, variation of constants with upper
limit infinity gives a particular solution tending to zero, bounded by
a constant times the integral of the absolute conjugated forcing from
$r$ to infinity. Any nonzero homogeneous contribution would violate
square integrability of the conjugated solution. For $j=2$ apply the
same argument first to $(-\Delta-\rho_i^2)w_i$ and then to $w_i$.
Fubini bounds the iterated integral by the first absolute moment of
the conjugated forcing on $[r,\infty)$. Thus for either $j$,
\begin{equation}\label{nodal:resonantvolterra}
 |w_i(r)|\le C r^{-a_0}\int_r^\infty
      (t-r)^{j-1}t^{a_0}|h_i(t)|\,dt
\end{equation}
whenever the right-hand integral is finite for $r\ge1$.

\emph{Decay at the limiting power.}
Put $q_0=2j/N$. Throughout the proof, any factor $|u|^{p-2-q_0}$
may be bounded by a constant. Splitting the convolution for $G_0*f$
according to which argument has size at least $r/2$ shows that a source
with $f(r)=O((1+r)^{-d})$ gives
\[
 |G_0*f(x)|\le C\left(r^{-D}\log r+r^{-d}\right),\qquad r\ge2.
\]
Indeed, where the source argument is large use its pointwise bound
and $\|G_0\|_1$. Elsewhere use the tail of $G_0$ times the truncated
$L^1$ norm of $f$. If $d\le N$ the growth of that norm is absorbed
by the second term since $D>N$. The same splitting gives
$G_0*f=o(r^{-d})$ if $f=o(r^{-d})$ and $d<D$. Applying this to the
initial radial estimate shows $G_0*f=o(r^{-N/2})$ whenever
$q_0\le1$ or $(N,j)=(3,2)$, since $(1+q_0)a_0\ge N/2$.

If $q_0\le1$, then $f\in L^v$ with $v=2/(1+q_0)$ by $u\in L^2$.
Schwartz convolution preserves this bound for $h_i$. In
\eqref{nodal:resonantvolterra}, use H\"older's inequality with respect
to $dt$, writing the integrand with factors bounded by
$t^{j-1-a_0q_0}$ and $t^{(N-1)/v}|h_i(t)|$.
The first factor has $L^{v'}(r,\infty)$ norm $O(r^{-1/2})$ because
$j-1-a_0q_0+1/v'=-1/2$. This includes $v'=\infty$.
The second factor has tail norm tending to zero. Thus $w_i(r)=o(r^{-N/2})$.

If $(N,j)=(3,2)$, then $q_0=4/3$. Set
$B_a=\sup_{r\ge0}(1+r)^a|u(r)|$. For $1\le a\le3/2$ with $B_a<\infty$,
\[
 \|(1+|x|)^{a/3} f\|_1\le C B_a^{1/3}\|u\|_2^2.
\]
This follows by bounding $|u|^{1/3}$ with $B_a$ and using the
remaining factor $|u|^2$. Schwartz convolution preserves the
weighted norm with a constant uniform on the indicated interval.
In \eqref{nodal:resonantvolterra}, use $(t-r)t\le t^2$ to obtain
$w_i(r)=O(B_a^{1/3}r^{-1-a/3})$. The nonresonant bound therefore gives
$B_{1+a/3}\le C(1+B_a^{1/3})$ with a constant independent of $a$.
Starting at $a=1$, these constants stay bounded as the exponents increase
to $3/2$. Passing to the limit gives $B_{3/2}<\infty$. Using the tail
of the weighted $L^1$ norm of $h_i$ in the same estimate now gives
$w_i(r)=o(r^{-3/2})$.

\emph{Passage to the algebraic tail.}
In both cases just treated, $u=o(r^{-N/2})$ and consequently
$V=|u|^{p-2}=o(r^{-j})$. The remaining cases are
$(N,j)=(1,1)$ and $(N,j)=(2,2)$. In both, $p-2\ge2$,
so $V\in L^1$ by $u\in L^2\cap L^\infty$, and we retain
the starting exponent $a_0=(N-1)/2$. The initial bound
$u=O((1+r)^{-a_0})$ gives $f\in L^1$ and, for $(N,j)=(2,2)$,
$\langle x\rangle^{1/2}f\in L^1$ by separating one factor $|u|$
and bounding $|u|^{p-2}$ by a multiple of $|u|^2$. Thus the
Schwartz convolutions supply the integrability required in
\eqref{nodal:resonantvolterra} at the starting exponent.

Write $f=h+V_Ru$ with $h=\mathbf1_{B_R}f$ and
$V_R=\mathbf1_{\R^N\setminus B_R}V$. Majorize the decomposition of $u$
and \eqref{nodal:resonantvolterra} by using the absolute values of
$G_0$ and of the Schwartz kernels for $h_i$. This gives
$|u|\le b_R+T_R|u|$, where $T_R$ is the positive linear operator
obtained by applying these bounds to $V_Rg$ in place of $f$.
Use the integral in \eqref{nodal:resonantvolterra} for $r\ge1$,
and set $T_Rg=0$ on $r<1$, absorbing the bounded interior
values of $u$ into $b_R$. The compact source $h$ gives a contribution
to $b_R$ of size $O(r^{-D}\log r)$ from $G_0$ and arbitrarily rapid
decay from the Schwartz convolutions and their integrals.

For each fixed $a_0<a<D$, in the cases with $V=o(r^{-j})$,
a function $g$ with $\sup_r(1+r)^a|g(r)|\le1$ gives
$|V_Rg|\le \eta_R(1+r)^{-a-j}$ with $\eta_R\to0$.
Schwartz convolution preserves this bound, and the integral in
\eqref{nodal:resonantvolterra} maps it into $O(\eta_R r^{-a})$
because $a>a_0$. The same bound for $G_0$ follows from the
convolution splitting above. Thus $\|T_R\|\to0$ in this weighted
supremum norm, in particular at the starting exponent $N/2$.
For $(N,j)=(1,1)$ and $(2,2)$ and $a_0\le a<D$, instead use
$\|(1+|x|)^a V_Rg\|_1\le\|V_R\|_1$.
In these cases $a_0+j-1=N-1+a_0$, so the right-hand side of
\eqref{nodal:resonantvolterra} is bounded by
$Cr^{-a}\int_r^\infty t^{N-1+a}|h_i(t)|\,dt$.
The Schwartz convolution bound therefore gives
$O(\|V_R\|_1r^{-a})$. For $G_0$, the same splitting gives the needed
bound using $\|V_R\|_\infty\to0$.

Fix $a=D-\varepsilon$ with $\varepsilon>0$ so small that
$d=(p-1)(D-\varepsilon)>D+j$. Choose $R$ large enough that $T_R$
is a contraction both in this weighted norm and in the starting norm.
Iterating the pointwise inequality in the starting norm gives
$|u|\le\sum_{n\ge0}T_R^n b_R$. The sum converges also in the stronger
norm because $b_R$ belongs to it. Hence $f=O(r^{-d})$.
Now \eqref{nodal:resonantvolterra} gives $w_i=O(r^{j-d})=o(r^{-D})$,
and the nonresonant estimate gives the stated decay of $u$.

Dominated convergence in the convolution for $G_0*f$, as in
Proposition~\ref{nodal:leadingtail}, gives its leading term
$-4C_{N,s}F\lambda^{-2}r^{-D}\log r$ when $F\ne0$. The resonant
components are of smaller order. When $F\ne0$, the weighted radial
integral is comparable at infinity to
$\int^\infty r^{2b-2D+N-1}(\log r)^{2-2\gamma}\,dr$,
which proves \eqref{nodal:resonantweightedsharp}.
The bound $d>D+j$ gives
$\int|x|^j|f(x)|\,dx<\infty$, hence $\widehat f\in C^j$.
If any derivative of order less than $j$ were the first nonzero
radial derivative of $\widehat f$ at $\rho_i$, division by the
order-$j$ zero of $\lambda+2\ell$ would contradict
$\widehat u\in L^2$ on that annulus. Finally the Fourier equation
at zero, where both transforms are continuous, gives
$\lambda\int u=F$.
\end{proof}

\begin{remark}[Sharp rate and sufficient powers]
If $F\ne0$, the nonzero leading coefficient excludes both
$o(r^{-D}\log r)$ decay and removal of the logarithm from the bound.
At a resonant multiplier,
\eqref{nodal:resonantweightedsharp} identifies the exact thresholds
conditional on a solution with $F\ne0$. Existence of such a
resonant solution and necessity of the power condition
\eqref{nodal:resonantp} remain open. When $F=0$ the higher radial
moments are treated in Theorem~\ref{nodal:multipoles}.
\end{remark}

\subsection{Resonance cancellation and weighted tails without radial symmetry}
\label{nodal:nonradialresonance}
For $a\ge0$ write $L^2_a=\{g:\langle x\rangle^a g\in L^2\}$, where
$\langle x\rangle=(1+|x|^2)^{1/2}$. As above, let $0<\lambda\le\lambda_*$,
let $j=1$ below the edge and $j=2$ at the edge, and let $\Sigma$ be the
union of the resonant spheres defined in \eqref{nodal:resonantdef}.

\begin{lemma}[Cancellation and weighted division at resonance]
\label{nodal:weighteddivision}
For every finite-energy solution in \eqref{stationaryrange}, with
$f=|u|^{p-2}u$,
\[
 \big\|\widehat f\big\|_{L^2(\{\operatorname{dist}(\xi,\Sigma)<\varepsilon\})}
 =o(\varepsilon^j)\qquad(\varepsilon\downarrow0).
\]
If $\widehat f$ is continuous, it vanishes on $\Sigma$. At the edge,
if $\widehat f$ is continuously differentiable, its normal derivative
also vanishes on $\Sigma$.
For each annular cutoff $\chi_i$ in the proof of
Proposition~\ref{nodal:resonantdecay}, put $\widehat w_i=\chi_i\widehat u$.
For every $b\ge0$, if $f\in L^2_{b+j}$ then
\begin{equation}\label{nodal:weighteddivisionestimate}
 \|w_i\|_{L^2_b}\le C_b\|f\|_{L^2_{b+j}}.
\end{equation}
\end{lemma}
\begin{proof}
The Fourier equation and boundedness of $u$ give
$\widehat f=(\lambda+2\ell)\widehat u$ in $L^2$.
On the indicated tube the symbol is $O(\varepsilon^j)$.
The $L^2$ norm of $\widehat u$ on the tube tends to zero.
A nonzero continuous trace would give a lower bound of order
$\varepsilon^{1/2}$ for the tube norm on a smaller chart.
After that trace vanishes, a nonzero continuous normal derivative
gives the analogous lower bound of order $\varepsilon^{3/2}$,
which excludes it for $j=2$. In particular the first trace
vanishes for $p\ge3$, since then $f\in L^1$.

For the weighted assertion, use Plancherel to identify $L^2_a$
in physical space with $H^a$ in the frequency variables. In
local coordinates $(y,t)$ on an annulus, $t=|\xi|^2-\rho_i^2$,
the problem is to divide $g\in H^{b+j}$ by $t^j$, knowing
$g/t^j\in L^2$. The smooth factor $b_i$ in the symbol is
bounded away from zero on the cutoff support. It and the chart
cutoffs can thus be included in $g$. Since
$g\in H^j(\mathbb R_t;L^2_y)$, its normal traces through order
$j-1$ exist in $L^2_y$. Taylor's formula in $L^2_y$ and the
condition $g/t^j\in L^2$ force all those traces to vanish:
a first nonzero trace of order $k<j$ would give
$\|g(\cdot,t)\|_{L^2_y}\ge c|t|^k$ for small $t$.
Consequently
\[
 \frac{g(y,t)}{t^j}
 =\frac1{(j-1)!}\int_0^1(1-\theta)^{j-1}
                      (\partial_t^j g)(y,\theta t)\,d\theta .
\]
For $b\ge0$, the map $h(y,t)\mapsto h(y,\theta t)$ has
$H^b$ norm at most $\theta^{-1/2}$ times that of $h$, by
scaling the normal variable in the Fourier integral. The displayed
integral is therefore bounded in $H^b$. Multiplication by smooth
cutoffs and the changes of coordinates on compact chart supports
preserve these Sobolev norms. A finite partition of unity gives
\eqref{nodal:weighteddivisionestimate}. The integral also defines
a linear extension of the division map on arbitrary inputs in
$H^{b+j}$, with the same localizations and smooth output cutoffs
within the coordinate charts. In dimension one the same proof uses
signed coordinates near the two points of each sphere.
\end{proof}

\begin{corollary}[Radial trace cancellation below the decay range]
\label{nodal:radialtrace}
Let $N\ge2$, let $u$ satisfy the hypotheses of
Lemma~\ref{nodal:weighteddivision}, and suppose $u$ is radial. Put
$q=p-2$ and $k=j-1$. The radial Fourier profile of $f$ vanishes
through order $k$ on every resonant sphere if
\[
 0<q<1\ \text{ and }\ q>\frac{2k+1}{N},
 \qquad\text{or}\qquad
 q\ge1\ \text{ and }\ \frac{N-1}{2}q\ge k.
\]
\end{corollary}
\begin{proof}
Write $a_0=(N-1)/2$. On compact positive intervals of the frequency
radius $\rho$, the spherical average of $e^{-ir\rho\omega_1}$ and
its $l$th $\rho$ derivative are bounded by $C_l(1+r)^{l-a_0}$,
by stationary phase at the two poles of the sphere. For $l\le k$,
differentiation under the radial Fourier integral is thus justified by
$\int_1^\infty r^{a_0+k}|u(r)|^{1+q}\,dr<\infty$.
For $q<1$, apply H\"older to
$(r^{2a_0}|u|^2)^{(1+q)/2}r^{k-a_0q}$ and use $qN>2k+1$.
For $q\ge1$, use $|u(r)|=O(r^{-a_0})$ to bound the integrand
by $Cr^{2a_0}|u|^2$ when $a_0 q\ge k$.
Truncation in physical space gives local uniform convergence of these
Fourier integrals and their derivatives on positive frequency intervals,
and convergence in $L^2$ to $\widehat f$. This gives the required
continuous representative and Lemma~\ref{nodal:weighteddivision}
applies.
\end{proof}

\begin{theorem}[Weighted decay classification under a short-range bound]
\label{nodal:weightedresonance}
Let $u$ be any real finite-energy stationary solution in
\eqref{stationaryrange} with $0<\lambda\le\lambda_*$. Suppose that
for some $\delta>0$,
\begin{equation}\label{nodal:shortpotential}
 |u(x)|^{p-2}\le C\langle x\rangle^{-j-\delta}.
\end{equation}
Put $D=N+2s$ and $B=D-N/2$. The source moments of $f$ exist
successively in order of degree as long as those of lower degree vanish.
If $m$ is the first degree with a nonzero moment, set
\[
 P_m(\partial)=
 \sum_{|\alpha|=m}\frac{(-1)^m}{\alpha!}
        \left(\int x^\alpha f(x)\,dx\right)\partial^\alpha .
\]
Then on $A=\{z:1<|z|<2\}$ one has
\begin{equation}\label{nodal:annulartail}
 \frac{R^{D+m}}{\log R}u(R\,\cdot)
 \longrightarrow
 -\frac{4C_{N,s}}{\lambda^2}P_m(\partial)|\cdot|^{-D}
 \qquad\text{in }L^2(A),\qquad R\to\infty.
\end{equation}
The limit is nonzero, and
\begin{equation}\label{nodal:generalweightedsharp}
 \langle x\rangle^b\{\log(e+|x|)\}^{-\gamma}u\in L^2
 \quad\Longleftrightarrow\quad
 b<B+m\ \text{or}\ b=B+m,\ \gamma>\tfrac32 .
\end{equation}
If every degree cancels, all polynomial source moments exist,
$\widehat f$ is flat at the origin, and $u\in L^2_b$ for every $b\ge0$.
In this case $u$ also decays pointwise faster than every algebraic power.
\end{theorem}
\begin{proof}
Use the decomposition $u=G_0*f+\sum_iw_i$ from
Proposition~\ref{nodal:resonantdecay}; it does not require radiality.
The short-range bound gives $f\in L^2_{a+j+\delta}$
whenever $u\in L^2_a$. By Lemma~\ref{nodal:weighteddivision}
the resonant pieces then belong to $L^2_{a+\delta}$.

We record the corresponding weight estimate for $G_0*f$.
Suppose $f\in L^2_d$ with $d\ge0$. If $m\ge1$, assume
$d>m-1+N/2$ and that the moments through degree $m-1$ vanish. Then
\begin{equation}\label{nodal:nonresweighted}
 G_0*f\in L^2_b \quad(0\le b\le d,\ b<B+m).
\end{equation}
For $r=|x|\ge2$, split into $|y|\ge r/2$ and $|y|<r/2$.
The first part is bounded in $L^2_b$ by weighted Young's inequality,
using $\langle x\rangle^b\le C\langle y\rangle^b$ there.
On the inner region subtract the Taylor polynomial through degree
$m-1$, with no subtraction if $m=0$. The remainder is bounded by
$Cr^{-D-m}\log r\int_{|y|<r/2}|y|^m|f(y)|\,dy$.
By Cauchy--Schwarz the truncated integral grows at most as
$r^{(m+N/2-d)_+}$, with a factor $(\log r)^{1/2}$ in the equality
case. Each Taylor term of degree $k<m$ has a truncated moment
equal to minus its exterior moment. If $d>k+N/2$, the exterior
contribution is bounded by $Cr^{-D+N/2-d}\log r$ for each term.
These estimates give \eqref{nodal:nonresweighted} because
$b<B+m$ and $b\le d<d+2s$.

Starting with $u\in L^2$, take $m=0$ and increase the weight in
steps of at most $\delta$ up to any $b<B$. Since $B+j+\delta>N/2$,
$f\in L^1$. If its integral vanishes, take $m=1$ and start
from a weight just below $B$. More generally, starting from
a weight just below $B+m-1$ gives $d=a+j+\delta>m+N/2$
since $2s+j+\delta>1$. This ensures the Taylor estimates at
the next step and absolute existence of the degree-$m$ moments.
Inductively one reaches every weight $b<B+m$ while the lower
moments vanish. If cancellation never stops, this proves all
weighted memberships. To pass to pointwise decay, use the bounded
gradient from Proposition~\ref{stationaryregularity}. On a ball
about $x$ of radius $c|u(x)|\le1$, one has $|u|\ge|u(x)|/2$
for a fixed sufficiently small $c>0$. Hence
$|u(x)|^{N+2}\le C_b\langle x\rangle^{-2b}$ for every $b\ge0$.

If there is a first degree $m$, choose $a<B+m$ sufficiently
close to $B+m$ that for $d=a+j+\delta$ one has $d-j>B+m$.
The shell pieces lie in $L^2_{d-j}$, so their $L^2$ norms on
$\{R<|x|<2R\}$ are $o(R^{-B-m}\log R)$.
For $G_0*f$, expand the inner part through degree $m$.
Here $d>N/2+m+\eta$ for some $0<\eta<1$, so the source has
an absolute moment of order $m+\eta$. The inner Taylor error
and the exterior moment corrections are
$O(r^{-D-m-\eta}\log r)$. The outer convolution on
$\{R<|x|<2R\}$ has $L^2$ norm $O(R^{-d})$ by unweighted
Young's inequality with input $\mathbf1_{\{|y|\ge R/2\}}f$.
Thus only $P_m(\partial)G_0$ contributes to the limit.
The kernel asymptotic \eqref{nodal:kernelasymptotic} gives
\eqref{nodal:annulartail} after rescaling.

For nonvanishing, decompose the homogeneous polynomial of
$P_m$ into terms $|z|^{2k}H_{m-2k}(z)$, with $H_{m-2k}$
harmonic and homogeneous. Acting on $r^{-D}$, each such term
gives $r^{-D-m}$ times a nonzero scalar multiple of
$H_{m-2k}(\omega)$. This follows from the radial Laplacian
formula and
$H_h(\partial)r^{-\nu}=(-1)^h2^h(\nu/2)_h
 r^{-\nu-2h}H_h(x)$ for a harmonic homogeneous polynomial of
degree $h$. The Laplacian factors are nonzero since $D>N$.
Distinct harmonic degrees are orthogonal on the sphere.
For $N=1$ the result follows directly by differentiating
$r^{-D}$ on each ray. The nonzero limit now makes the squared,
weighted norm on dyadic annuli comparable to
$2^{2n(b-B-m)}n^{2-2\gamma}$ for large $n$.
Summability gives \eqref{nodal:generalweightedsharp}.
\end{proof}

\begin{corollary}[Improvement at the borderline short-range rate]
\label{nodal:borderlineshortpotential}
The conclusions of Theorem~\ref{nodal:weightedresonance} also follow if
\[
 |u(x)|^{p-2}=o(|x|^{-j})\quad\text{and}\quad (p-2)B>j.
\]
\end{corollary}
\begin{proof}
Let $S$ be convolution with $G_0$ plus the sum of the localized
extensions of shell division from Lemma~\ref{nodal:weighteddivision}.
For $0\le b<B$ it is bounded from $L^2_{b+j}$ to $L^2_b$, by
\eqref{nodal:nonresweighted} with $m=0$ and the division estimate.
The actual source satisfies $f\in L^2_j$, and $u=Sf$ by its
vanishing shell traces in the local $H^j$ sense used in that lemma.
Split $f=h+V_Ru$, with $h=\mathbf1_{B_R}f$ and
$V_R=\mathbf1_{\R^N\setminus B_R}|u|^{p-2}$.
The compact source gives $Sh\in L^2_b$. The norm of $S V_R$
tends to zero on both $L^2$ and $L^2_b$, since
$\sup_x\langle x\rangle^j |V_R(x)|\to0$. The Neumann series
for $u=Sh+S V_Ru$ thus gives $u\in L^2_b$.

Consequently $f\in L^2_{b+j}$, and $w_i\in L^2_b$. Their
frequency supports are compact, so convolution with a Schwartz
kernel whose multiplier equals one on those supports gives
$|w_i(x)|\le C_b\langle x\rangle^{-b}$. Indeed,
apply Cauchy--Schwarz and use
$\langle x\rangle^b\le C_b\langle x-y\rangle^b\langle y\rangle^b$.
The compact part of $G_0*f$ has the same pointwise bound.
For $b<B<D$, direct convolution splitting gives
$|G_0|*\langle\cdot\rangle^{-b}\le C_b\langle x\rangle^{-b}$.
For example, use the source weight on $|y|\ge |x|/2$, and the
kernel tail on $|y|<|x|/2$. Thus the positive operator
$g\mapsto |G_0|*(V_R g)$ is a contraction for large $R$ in both
the unweighted and the $\langle x\rangle^b$-weighted supremum norms.
In the inequality for $|u|$, its remaining terms are
$O(\langle x\rangle^{-b})$. Iteration starts in the unweighted norm
and the resulting series converges in the weighted norm, so
$|u(x)|=O(\langle x\rangle^{-b})$. Choose $b<B$ with
$(p-2)b>j$ to obtain \eqref{nodal:shortpotential}.
\end{proof}

\subsection{Nonradial cancellation and angular tails}\label{nodal:anisotropicsection}
\begin{theorem}[Dipole and quadrupole tails without radial symmetry]\label{nodal:anisotropic}
Let $N\ge1$ and let $u$ satisfy the hypotheses of
Proposition~\ref{nodal:leadingtail}. Put $f=|u|^{p-2}u$,
$D=N+2s$, and suppose $\int f=0$.
\begin{enumerate}[label=(\roman*)]
\item The first absolute source moment is finite. Define
$m=\int x f(x)\,dx\in\R^N$. Uniformly for $\omega\in S^{N-1}$,
\begin{equation}\label{nodal:dipoletail}
 u(r\omega)=-\frac{4C_{N,s}D}{\lambda^2}
 (m\cdot\omega)\frac{\log r}{r^{D+1}}
 +o(r^{-D-1}\log r).
\end{equation}
If $m\ne0$, $u$ has opposite fixed signs on two opposite cones outside
a sufficiently large ball. It has at least two unbounded nodal domains,
and, when $N\ge2$, its zero set meets every sufficiently large sphere.
\item If $m=0$, the second absolute source moment is finite. Define
the symmetric matrix $S=\int xx^{\mathsf T}f(x)\,dx$. Then, uniformly
for $\omega\in S^{N-1}$,
\begin{equation}\label{nodal:quadrupoletail}
 u(r\omega)=-\frac{2C_{N,s}D}{\lambda^2}
 \bigl((D+2)\omega^{\mathsf T}S\omega-\operatorname{tr}S\bigr)
 \frac{\log r}{r^{D+2}}+o(r^{-D-2}\log r).
\end{equation}
If $S\ne0$, the angular coefficient is not identically zero.
If the smallest and largest eigenvalues $\mu_{\min},\mu_{\max}$ of $S$ satisfy
\begin{equation}\label{nodal:quadrupolesigncondition}
 (D+2)\mu_{\min}<\operatorname{tr}S<(D+2)\mu_{\max},
\end{equation}
the same conclusions about opposite signs at infinity, unbounded nodal
domains hold; when $N\ge2$, there are zeros on all large spheres as well. In particular, these conclusions hold
whenever $S\ne0$ and $\operatorname{tr}S=0$.
\end{enumerate}
The vector $m$ is invariant under translation when $\int f=0$;
the matrix $S$ is invariant under translation when also $m=0$.
The conclusions are conditional on these cancellations and do not
assert existence of stationary profiles with the prescribed moments.
\end{theorem}
\begin{proof}
We first justify moment existence without a symmetry assumption.
For any fixed integer $k\ge1$, suppose all source moments of degree less than $k$
exist and vanish, and $f(x)=O((1+|x|)^{-b})$, with $b>N+k-1$.
For $r=|x|$, split $G_\lambda*f$ at $|y|=r/2$ and subtract the
Taylor polynomial of $G_\lambda(x-y)$ in $y$ of degree $k-1$.
Its full integral is zero. On the inner region the remainder is bounded by
\[
 Cr^{-D-k}\log r\int_{|y|<r/2}|y|^k|f(y)|\,dy.
\]
Every subtracted exterior term of degree $j<k$ is bounded by
\[
 Cr^{-D-j}\log r\int_{|y|\ge r/2}|y|^j|f(y)|\,dy
 \le Cr^{-D+N-b}\log r.
\]
In the remaining exterior convolution, the part $|x-y|<r/2$ is
$O(r^{-b})$ by $G_\lambda\in L^1$; its complement is
$O(r^{-D+N-b}\log r)$. Thus, for every small $\epsilon>0$,
\begin{equation}\label{nodal:anisotropicbootstrap}
 u(x)=O\bigl(r^{-\min\{b,D+k\}+\epsilon}\bigr).
\end{equation}
Proposition~\ref{nodal:leadingtail} starts the iteration with every
decay exponent for $u$ below $D$. Each improvement multiplies the
source exponent by $p-1>1$. Choosing $\epsilon$ sufficiently small
and iterating \eqref{nodal:anisotropicbootstrap} gives a source
exponent strictly greater than $D+k$. For $k=1$ only $\int f=0$
is used, proving the first absolute moment. If that moment vanishes,
the same argument with $k=2$ proves the second absolute moment.
The initial source exponent for $k=2$ is available from the first step.

With these decay margins, Taylor expansion one order further gives,
uniformly in direction,
\[
 u(x)=-m\cdot\nabla G_\lambda(x)+o(r^{-D-1}\log r)
\]
in the first case, and, when $m=0$,
\[
 u(x)=\frac12\sum_{i,j}S_{ij}\partial_i\partial_jG_\lambda(x)
       +o(r^{-D-2}\log r).
\]
For the remainders, the source has a small additional absolute moment
beyond the retained order; split the inner region once more, use the
next kernel derivative there, and use the source decay near $y=x$.
Lemma~\ref{nodal:kernel} and direct differentiation yield
\[
 \nabla(r^{-D})=-Dr^{-D-1}\omega,\qquad
 \partial_i\partial_j(r^{-D})
 =Dr^{-D-2}\bigl((D+2)\omega_i\omega_j-\delta_{ij}\bigr).
\]
Combining these formulas with the leading term
$G_\lambda=-4C_{N,s}\lambda^{-2}r^{-D}\log r+O(r^{-D})$
proves \eqref{nodal:dipoletail} and \eqref{nodal:quadrupoletail}.

A nonzero dipole has angular coefficients of opposite signs at
$\omega=\pm m/|m|$. In the second case,
\eqref{nodal:quadrupolesigncondition} gives opposite signs at
eigenvectors for the extreme eigenvalues. If the quadratic angular
coefficient vanished identically, the quadratic form of $S$ would
be constant on the sphere, so $S=\sigma I$ for a scalar $\sigma$.
The angular coefficient would then be $(D+2-N)\sigma$, so $\sigma=0$
because $D+2-N=2s+2>0$.
A nonzero trace-free symmetric matrix has both positive and negative
eigenvalues, proving the stated sufficient condition.

Uniformity of the expansions gives two small connected angular caps
on whose exterior cones the signs are fixed and opposite. Each cone
lies in an unbounded nodal domain, and those domains have different
signs. Every large sphere is connected for $N\ge2$, so continuity
also forces a zero on each sphere. The translation formulas follow
by expanding $x+a$ and $(x+a)(x+a)^{\mathsf T}$ in the corresponding
moments.
\end{proof}

\begin{corollary}[Reflection symmetry forces additional nodal domains]\label{nodal:oddreflectioncount}
Let $u\not\equiv0$ satisfy the hypotheses of
Proposition~\ref{nodal:leadingtail}, and let $1\le k\le N$.
Suppose $u$ is odd under reflection across each of $k$ mutually
perpendicular affine hyperplanes. Then $u$ takes both signs in each
of the $2^k$ open regions determined by those hyperplanes, and
\begin{equation}\label{nodal:reflectiondomainbound}
 \#\{\text{nodal domains of }u\}\ge2^{k+1}.
\end{equation}
In particular, one odd reflection forces at least four nodal domains,
two perpendicular odd reflections force at least eight, and three
force at least sixteen. No nonzero-moment assumption is imposed.
\end{corollary}
\begin{proof}
Translation and rotation reduce the reflection hyperplanes to
$x_1=0,\ldots,x_k=0$. The source $f=|u|^{p-2}u$ is odd across each.
We first justify its moments through order $k$. Its integral exists
and is zero. Suppose the absolute moments through order $j-1$ have
been obtained, where $1\le j\le k$. Every monomial of degree less
than $j$ has an even exponent in at least one of the first $k$
coordinates, so its source moment vanishes by parity. The successive
iteration of \eqref{nodal:anisotropicbootstrap}, as in the proof of
Theorem~\ref{nodal:anisotropic}, therefore gives a source decay
exponent strictly greater than $D+j$, and in particular its $j$th
absolute moment. At the first step the initial source decay exponent can be chosen above $D$; at every later step the preceding exponent exceeds $D+j-1>N+j-1$, supplying the starting bound for the next iteration. This proves the induction.

All moments of degree $k$ also vanish except possibly the mixed one
\[
 M=\int_{\R^N}x_1\cdots x_k f(x)\,dx.
\]
Indeed, a degree-$k$ monomial with an odd exponent in every one of
the first $k$ coordinates must be exactly $x_1\cdots x_k$.
Taylor expansion to degree $k$, with the source decay margin just
proved, gives uniformly in direction
\[
 u(x)=(-1)^kM\,\partial_1\cdots\partial_kG_\lambda(x)
       +o(r^{-D-k}\log r).
\]
The remainder is controlled as in the preceding proof: the source
has a small additional absolute moment, and the kernel has every
required derivative away from zero. Since
\[
 \partial_1\cdots\partial_k(r^{-D})
 =(-1)^k\left(\prod_{j=0}^{k-1}(D+2j)\right)
       r^{-D-k}\omega_1\cdots\omega_k,
\]
Lemma~\ref{nodal:kernel} yields
\begin{equation}\label{nodal:oddmixedtail}
 u(r\omega)=-\frac{4C_{N,s}}{\lambda^2}
 \left(\prod_{j=0}^{k-1}(D+2j)\right)
 M\omega_1\cdots\omega_k\frac{\log r}{r^{D+k}}
 +o(r^{-D-k}\log r).
\end{equation}

Suppose $u$ had a fixed sign on
$\mathcal O=\{x_1>0,\ldots,x_k>0\}$. Choose it nonnegative there.
Oddness and $u\not\equiv0$ imply that it is nonzero in this region,
and hence
\[
 M=2^k\int_{\mathcal O}x_1\cdots x_k f(x)\,dx>0.
\]
For $\omega=(e_1+\cdots+e_k)/\sqrt{k}$ the leading coefficient in
\eqref{nodal:oddmixedtail} is strictly negative. Thus
$u(r\omega)<0$ for large $r$, a contradiction. Both signs occur
in $\mathcal O$, and reflection transfers them to every region.

The reflection hyperplanes lie in $Z(u)$ by continuity. A nodal
domain cannot cross one of them: its image under the corresponding
coordinate function is connected and cannot contain both positive
and negative numbers without containing zero. Each of the $2^k$
regions contains points of both signs, and therefore at least two
nodal domains. This proves \eqref{nodal:reflectiondomainbound}.
\end{proof}

\begin{remark}[Consistency with the radial tail and the role of symmetry]
For radial $f$, $m=0$ and $S=(M_2/N)I$. Formula
\eqref{nodal:quadrupoletail} then has a constant angular coefficient
and agrees with the $k=1$ case of Theorem~\ref{nodal:multipoles}.
For nonradial sources, cancellation can instead leave a sign-changing
angular tail. The fixed exterior sign in the radial moment theorem
therefore has no unconditional nonradial counterpart.
\end{remark}

\subsection{Cancellation of the source integral and higher signed moments}\label{nodal:momentssection}
For radial $f=|u|^{p-2}u$ define $M_{2j}=\int|x|^{2j}f(x)dx$ whenever absolutely convergent. These are signed moments; they are not moments of $|f|$.

\begin{theorem}[First nonzero radial moment]\label{nodal:multipoles}
Let $u$ be radial and satisfy the hypotheses of
Proposition~\ref{nodal:leadingtail} or Proposition~\ref{nodal:resonantdecay}.
Starting with $M_0$, the following induction is valid. If
\[
 M_0=M_2=\cdots=M_{2k-2}=0,
\]
then $\int|x|^{2k}|f(x)|dx<\infty$. If $M_{2k}\ne0$, then
\begin{equation}\label{nodal:multipoleformula}
 u(r)\sim -\frac{4C_{N,s}}{\lambda^2}
 \frac{(N/2+s)_k(s+1)_k}{k!(N/2)_k}
 M_{2k}\,\frac{\log r}{r^{N+2s+2k}}.
\end{equation}
Here $(a)_0=1$ and $(a)_k=a(a+1)\cdots(a+k-1)$. In particular, the eventual sign is $-\operatorname{sign}M_{2k}$. For $M_0=0$ and $M_2\ne0$, the coefficient in braces is $(N+2s)(s+1)/N$.

Either such a first nonzero moment occurs at a finite order, or every signed even moment exists and vanishes and $u$ decays faster than every algebraic power.
\end{theorem}
\begin{proof}
Above the edge set $j=0$ and $G=G_\lambda$. At or below the
edge use $G=G_0$ and the $j$ of Proposition~\ref{nodal:resonantdecay}.
Then $u=G*f$ plus the resonant terms when $j>0$.

Suppose $f=O((1+r)^{-d})$ and its lower even moments through
order $2k-2$ vanish, where $k\ge1$. These moments already
exist absolutely in the induction. In $G*f$, split at $|y|=r/2$
and subtract the Taylor polynomial through degree $2k-1$ in
the inner region. Odd truncated moments vanish by radiality.
At each step the source exponent satisfies $d>N+2k-2$, as
verified below. The inner remainder is bounded by
\[
 Cr^{-D-2k}\log r\int_{|y|<r/2}|y|^{2k}|f(y)|\,dy .
\]
If this integral grows, the growth is at most
$O(1+r^{N+2k-d})$, with a logarithm when $d=N+2k$.
Each lower even truncated moment equals minus its exterior
moment. Since $d>N+2k-2$, its contribution is
$O(r^{-d-2s}\log r)$.
The outer convolution is $O(r^{-d})$ by $G\in L^1$. At resonance
Schwartz convolution followed by \eqref{nodal:resonantvolterra}
bounds each $w_i$ by $O(r^{j-d})$ whenever $d>a_0+j$. Thus
for every small $\varepsilon>0$,
\begin{equation}\label{nodal:momentbootstrap}
 u(r)=O\bigl(r^{-\min\{d-j,D+2k\}+\varepsilon}\bigr).
\end{equation}

Both basic decay propositions give any exponent just below $D$.
At the $k$th step we can start with an exponent $a$ arbitrarily
close to $D+2k-2$ from below. The source exponent is $d=(p-1)a$.
The strict inequality $(p-2)D>j$ holds above the edge and follows
from \eqref{nodal:resonantp} at resonance. Therefore $a$ can be
chosen so that $d>a+j$ and $d>N+2k-2$. Also $d>a_0+j$ at
resonance. Each application of \eqref{nodal:momentbootstrap}
gains a fixed positive amount until the exponent for $u$ is
arbitrarily close to $D+2k$ from below. At that point one can
take $d>D+2k+j$, which proves absolute existence of $M_{2k}$
and makes the resonant terms $o(r^{-D-2k}\log r)$. This proves
the induction when $M_{2k}=0$. The case $k=0$ follows directly
from the basic decay propositions.

When $M_{2k}\ne0$, Taylor expansion with the now available moments gives
\[
 u(x)=\frac{M_{2k}}{4^k k!(N/2)_k}\Delta^kG(x)
       +o(r^{-D-2k}\log r).
\]
To control the remainder choose a small positive additional moment order below the decay margin just obtained, and split near the kernel singularity as before. The leading logarithmic coefficient of $\Delta^k(r^{-D}\log r)$ is
\[
 \prod_{j=0}^{k-1}(D+2j)(D+2j+2-N)
 =4^k(N/2+s)_k(s+1)_k.
\]
All factors are positive. Lemma~\ref{nodal:kernel} proves \eqref{nodal:multipoleformula}. If every moment cancels, the decay induction reaches arbitrarily high powers.
\end{proof}

\begin{remark}[Complete cancellation is not excluded]\label{nodal:allcancel}
In the completely cancelled alternative, $\widehat f$ is smooth and flat at the frequency origin. The present analysis does not prove that a stationary solution in that alternative is impossible. Moment cancellation alone is insufficient: nonzero radial Schwartz functions with Fourier transform supported away from zero have all polynomial moments zero. Such examples are not asserted to solve the stationary equation.
\end{remark}

\begin{theorem}[Cancellation forces additional crossings]\label{nodal:momentcrossings}
Let $u(x)=q(|x|)\not\equiv0$ satisfy the hypotheses of Theorem~\ref{nodal:multipoles}.
\begin{enumerate}[label=(\roman*)]
\item If the first nonzero signed even source moment is $M_{2j}$, then
\begin{equation}\label{nodal:momentcount}
 \operatorname{sc}(q)\ge j+1.
\end{equation}
Combining this with (ii), cancellation of $M_0$ forces at least two radial sign changes without any assumption on later noncancellation. More generally, if $M_0=\cdots=M_{2m-2}=0$, then $\operatorname{sc}(q)\ge m+1$, whether or not any later moment is nonzero.
\item If all signed even source moments vanish, then $q$ assumes both positive and negative values arbitrarily far from the origin. Thus it has infinitely many radial sign changes escaping to infinity, in addition to the faster-than-algebraic decay from Theorem~\ref{nodal:multipoles}.
\item Consequently, an eventual strict sign occurs if and only if a first nonzero signed even source moment occurs at a finite order. If $\operatorname{sc}(q)=k<\infty$, that first index satisfies $j\le k-1$. In particular, a profile with exactly one radial sign change must have $M_0\ne0$.
\end{enumerate}
These conclusions count sign changes rather than tangential zeros and do not require simplicity or isolation of the complete zero set.
\end{theorem}
\begin{proof}
Write $f(x)=g(|x|)=|q(|x|)|^{p-2}q(|x|)$; its nonzero signs agree with those of $q$. For (i), suppose to the contrary that $k=\operatorname{sc}(q)\le j$. The eventual sign from Theorem~\ref{nodal:multipoles} is
$\tau=-\operatorname{sign}M_{2j}$. Since $k$ is finite, the nonzero values of $g$ form $k+1$ successive sign blocks. Choose a separating radius $a_i$ at each transition, $i=1,\ldots,k$, and put
\[
 P(t)=\prod_{i=1}^k(t-a_i^2),\qquad P=1\quad\hbox{if }k=0.
\]
A separating radius may lie in an interval on which $q=0$; isolated zeros are not needed. The leading coefficient of $P$ is positive, so
\[
 \tau P(r^2)g(r)\ge0\quad\hbox{for all }r>0,
 \qquad \tau\int_{\R^N}P(|x|^2)f(x)\,dx>0.
\]
The integral is absolutely convergent by the available moments. If $k<j$, expansion of $P$ expresses it as a linear combination of the zero moments $M_0,\ldots,M_{2k}$, a contradiction. If $k=j$, the integral equals $M_{2j}$, which has sign $-\tau$, again a contradiction. This proves \eqref{nodal:momentcount} even when the sign-change count could initially be infinite.

For (ii), suppose, after reversing the sign if necessary, that $g\ge0$ on $(R,\infty)$. If $g$ is nonzero there, continuity gives an annulus $a<|x|<b$ with $a>R$ and
$A=\int_{a<|x|<b}f(x)\,dx>0$. Set $B=\int_{|x|\le R}|f(x)|\,dx$. Then for every integer $n\ge0$,
\[
 M_{2n}\ge a^{2n}A-R^{2n}B>0
 \quad\hbox{for sufficiently large }n,
\]
contrary to complete cancellation. If instead $g=0$ on $(R,\infty)$, push forward the finite signed measure $f(x)\,dx$ by $x\mapsto|x|^2$. It is supported on $[0,R^2]$ and annihilates all polynomials. Polynomial density in $C([0,R^2])$ makes this measure zero. Radiality then gives $f=0$ and $u=0$, another contradiction. Reversing the sign treats an eventual nonpositive source. Therefore both signs occur beyond every $R$. Choosing successive radii of alternating signs tending to infinity proves the assertion about crossings.

The dichotomy in Theorem~\ref{nodal:multipoles} and the eventual nonzero tail in its first alternative prove (iii). Applying (i) gives $j\le k-1$. If the first $m$ moments vanish, either the first nonzero index is at least $m$, or (ii) gives infinitely many crossings; both cases imply $\operatorname{sc}(q)\ge m+1$.
\end{proof}

\begin{corollary}[Polynomial localization forces additional radial sign changes]\label{nodal:weightedoscillation}
Let $u(x)=q(|x|)\not\equiv0$ satisfy the hypotheses of
Theorem~\ref{nodal:multipoles} (including the additional decay hypotheses in the resonant case).
Set $\vartheta_j=N/2+2s+2j$ for integers $j\ge0$.
\begin{enumerate}[label=(\roman*)]
\item If the first nonzero signed even source moment is $M_{2j}$,
then for all real $\vartheta,\gamma$,
\begin{equation}\label{nodal:exactweightedthreshold}
 \begin{aligned}
 &(1+|x|)^{\vartheta}[\log(e+|x|)]^{-\gamma}u\in L^2(\R^N)\\
 &\qquad\Longleftrightarrow\quad
 \vartheta<\vartheta_j\ \text{ or }\quad
 \bigl(\vartheta=\vartheta_j\ \text{ and }\ \gamma>3/2\bigr).
 \end{aligned}
\end{equation}
In particular, the polynomial threshold itself is not attained
without a logarithmic correction.
\item For every integer $m\ge0$,
\begin{equation}\label{nodal:localizationforcesnodes}
 (1+|x|)^{N/2+2s+2m}u\in L^2(\R^N)
 \quad\Longrightarrow\quad \operatorname{sc}(q)\ge m+2.
\end{equation}
Consequently, a profile with exactly $k<\infty$ radial sign changes
satisfies
\begin{equation}\label{nodal:finitecountlocalizationbarrier}
 \int_{\R^N}(1+|x|)^{N+4s+4(k-1)}|u(x)|^2\,dx=\infty.
\end{equation}
\item The profile belongs to every polynomially weighted $L^2$ space
if and only if every signed even source moment exists and vanishes. In that case
it has infinitely many radial sign changes escaping to infinity.
\end{enumerate}
\end{corollary}
\begin{proof}
In the finite-moment alternative, Theorem~\ref{nodal:multipoles}
gives $u(r)\sim a_jr^{-D-2j}\log r$ with $a_j\ne0$ and $D=N+2s$.
Thus the exterior part of the squared weighted norm in
\eqref{nodal:exactweightedthreshold} is comparable to
\[
 \int_R^\infty
 r^{2\vartheta-2D-4j+N-1}(\log r)^{2-2\gamma}\,dr.
\]
It converges when the power of $r$ is strictly less than $-1$ and
diverges when that power is greater than $-1$. At equality,
$\vartheta=D+2j-N/2=\vartheta_j$, convergence holds precisely when
$2-2\gamma<-1$. This proves (i); the weights are bounded on compact
sets, where $u\in L^2$.

If the weighted hypothesis in (ii) holds, (i) with $\gamma=0$
excludes every first nonzero moment with $j\le m$. Any finite first
index must therefore satisfy $j\ge m+1$, and
Theorem~\ref{nodal:momentcrossings} gives at least $j+1\ge m+2$
crossings. If there is no finite first index, the same theorem gives
infinitely many crossings. Taking $m=k-1$ proves
\eqref{nodal:finitecountlocalizationbarrier}; here $k\ge1$ by the
universal sign theorem.

Finally, membership in every polynomially weighted $L^2$ space
excludes the finite-index alternative by (i). Conversely, complete
cancellation gives decay faster than every algebraic power by
Theorem~\ref{nodal:multipoles}, hence all polynomially weighted
$L^2$ memberships. Theorem~\ref{nodal:momentcrossings} supplies the
sign changes escaping to infinity.
\end{proof}

\begin{remark}[What complete cancellation would mean]\label{nodal:cancellationmeaning}
The remaining cancellation question is now more specific: any nonzero stationary profile with every signed even source moment zero would have to oscillate at arbitrarily large radii while decaying faster than every algebraic power. It cannot have an eventual sign or merely an infinite collection of tangential zeros. The theorem neither constructs such a solution nor excludes it. For a nonzero profile with $M_0=0$, either a later moment determines the eventual sign and forces at least two crossings, or both signs persist arbitrarily far out.
\end{remark}

\begin{theorem}[No exponential localization for any stationary profile]\label{nodal:noexponential}
Let $N\ge1$, $0<s<1$, $\lambda\in\R$, and let $p$ satisfy \eqref{stationaryrange}.
Every nonzero real weak solution $u\in X\cap L^p(\R^N)$ of
\eqref{EL} satisfies
\begin{equation}\label{nodal:noexponentialweight}
 \int_{\R^N}e^{2a|x|}|u(x)|^2\,dx=\infty
 \qquad\text{for every }a>0.
\end{equation}
In particular, no such nonzero solution is compactly supported or obeys
$|u(x)|\le Ce^{-a|x|}$ for any $C,a>0$.
Neither radial symmetry nor the gap $\lambda>\lambda_*$ is assumed.
\end{theorem}
\begin{proof}
Suppose instead that $e^{a|x|}u\in L^2$ for some $a>0$.
For $0<b<a$, Cauchy--Schwarz gives
\[
 \int e^{b|x|}|u(x)|\,dx
 \le\|e^{a|x|}u\|_2
       \left(\int e^{-2(a-b)|x|}\,dx\right)^{1/2}<\infty.
\]
By Proposition~\ref{stationaryregularity}, $u$ is bounded. Thus
$f=|u|^{p-2}u$ has the same exponential $L^1$ moment, since
$|f|\le\|u\|_\infty^{p-2}|u|$. Consequently $U=\widehat u$ and
$H=\widehat f$ extend holomorphically to $|\operatorname{Im}\zeta|<b$
and are real analytic on $\R^N$. Indeed, their defining integrals
converge there, and every derivative is dominated on smaller tubes by
the available exponential moment.

The Fourier equation holds pointwise, because both sides are continuous:
\[
 H(\xi)-\lambda U(\xi)
 =2|\xi|^{2s}\log|\xi|^2\,U(\xi).
\]
If $U$ is not identically zero, real analyticity and connectedness give
a first nonzero homogeneous Taylor polynomial $P_m$ at zero. Choose
$\omega\in S^{N-1}$ with $A=P_m(\omega)\ne0$. Along this line,
\[
 U(t\omega)=At^m+O(t^{m+1}),\qquad
 H(t\omega)-\lambda U(t\omega)
 =4At^{m+2s}\log t\,(1+O(t))\quad(t\downarrow0).
\]
The expression on the left is a nonzero real-analytic function of $t$,
so it has a finite integer vanishing order $n$, and its quotient by
$t^n$ has a finite nonzero limit. The expression on the right has no
such order: $t^{m+2s-n}\log t$ tends either to zero or has unbounded
modulus, including when $m+2s=n$. This contradiction gives $U=0$ and
hence $u=0$.

A pointwise bound with exponent $a$ implies the weighted $L^2$
condition with every smaller positive exponent. Compact support also
implies that condition, proving both consequences.
\end{proof}

\begin{remark}[Scope of the localization obstruction]
Theorem~\ref{nodal:noexponential} uses the nonanalytic logarithmic
factor at the frequency origin, rather than radial moment expansions
or inversion of the resolvent. It therefore also applies at or below
the spectral edge, if a nonzero stationary solution exists there.
It does not exclude faster-than-algebraic but subexponential decay,
so the completely cancelled alternative in
Theorem~\ref{nodal:multipoles} remains unresolved. Spatial analyticity,
when available, concerns a different variable and is compatible with
the obstruction to exponential spatial localization.
\end{remark}

\subsection{Constrained Morse index and a quantitative multiplier gap}
\label{nodal:edgeindexsection}
The spectral edge also separates local minimizers from resonant
stationary states. We use the real Hessian
\[
 H_u=2L+\lambda-(p-1)|u|^{p-2},
 \qquad
 T_u=\{v\in X:\langle u,v\rangle_{L^2}=0\}.
\]
Here the Morse index of a quadratic form is the supremum of the
dimensions of subspaces on which it is strictly negative. The
constrained Morse index uses subspaces of $T_u$. The shell trial
functions below use the kinetic degeneracy underlying the
weak-coupling results of Hainzl--Seiringer \cite{HS2010} and
Cuenin--Merz \cite{CM2021}. They give a direct estimate on
the real tangent space at a stationary profile.

\begin{theorem}[Morse index at the spectral edge]
\label{nodal:edgeindex}
Let $u$ be a nonzero real finite-energy stationary solution in
\eqref{stationaryrange}. The essential spectrum of $H_u$ is
$[\lambda-\lambda_*,\infty)$. The following hold.
\begin{enumerate}
\item Above the edge, both Morse indices are finite. Below the
edge, both are infinite.
\item At the edge, both Morse indices are infinite in $N\ge2$.
In this case $H_u$ has infinitely many negative eigenvalues
accumulating at zero. In dimension one, the unconstrained index
is at least two and the constrained index is at least one.
\item In every dimension, there are constants $c_0,R_0>0$,
depending only on $N,s$, such that a constrained local minimizer
satisfies
\begin{equation}\label{nodal:quantifiedmultiplier}
 \lambda-\lambda_*\ge c_0\min\{\alpha^2,\alpha\},
 \qquad \alpha=(p-1)\mu^{p-2}R^{N+2},
\end{equation}
whenever $|u|\ge\mu>0$ on some ball of radius $0<R\le R_0$.
\end{enumerate}
In particular every nonzero real constrained local minimizer
has $\lambda>\lambda_*$, throughout the stated Sobolev range.
\end{theorem}
\begin{proof}
The potential $V=(p-1)|u|^{p-2}$ is bounded, continuous and tends
to zero by Proposition~\ref{stationaryregularity}. It is a
relatively compact perturbation of $2L+\lambda$. Indeed, for a
sufficiently large shift the free resolvent maps $L^2$ into $H^{2s}$
by its Fourier symbol. Rellich compactness after localization, and
smallness of the potential at infinity, give the compactness
claim. The range of the continuous free symbol is
$[\lambda-\lambda_*,\infty)$, which is also its essential range.
The assertion about essential spectrum follows. Above the edge
$H_u$ is bounded below with finite-dimensional negative spectrum.
Below the edge an open annulus has $2\ell+\lambda<0$. Real
functions with Fourier support on a compact subannulus give an
infinite-dimensional negative subspace even before subtracting $V$.
A single real orthogonality condition leaves infinite dimension.

For the edge and the quantitative estimate, set
$r_* = e^{-1/(2s)}$, the minimizing radius of $\ell$. Let
$\eta\in C_c^\infty((-1,1))$ be nonnegative with
$\|\eta\|_2=1$, fixed henceforth. For
$0<\varepsilon\le\varepsilon_0<r_*/2$, an angular profile $a$
with $a(-\omega)=\overline{a(\omega)}$, and a center $x_0$,
take the real trial function
\[
 \widehat v_{\varepsilon,a}(r\omega)
 = e^{-ix_0\cdot r\omega}\,
   \varepsilon^{-1/2} r^{-(N-1)/2}
   \eta((r-r_*)/\varepsilon)a(\omega).
\]
In dimension one the sphere consists of two points with counting
measure. These functions belong to $X$, and
$\|v_{\varepsilon,a}\|_2=\|a\|_{L^2(\mathbb S^{N-1})}$.
The free quadratic form at the edge is at most
$C\varepsilon^2\|a\|_2^2$, since its symbol vanishes quadratically
at $r_*$. For fixed $a$, locally uniformly in $y$ one has
\[
 \varepsilon^{-1/2} v_{\varepsilon,a}(x_0+y)
 \longrightarrow c_*\int_{\mathbb S^{N-1}}
              e^{ir_* y\cdot\omega}a(\omega)\,d\omega,
 \qquad c_*=(2\pi)^{-N/2}r_*^{(N-1)/2}\int\eta>0 .
\]
Convergence is uniform on bounded subsets of any fixed
finite-dimensional space of angular profiles. The integral on the
right is an entire function of $y$. If it vanishes on a ball, it
vanishes everywhere, and Fourier uniqueness for finite measures
implies $a=0$. Therefore its squared $L^2$ norm on any fixed
ball has a positive minimum on the unit sphere of any such space.
A nonzero $u$ gives $V\ge v_0>0$ on some ball. The potential
energy on that ball then dominates
$c\varepsilon\|a\|_2^2$ for small $\varepsilon$. This dominates
the free cost at the edge. In $N\ge2$ the real space of angular
profiles has arbitrarily large finite-dimensional subspaces, and
in $N=1$ it has real dimension two. Intersecting each negative
subspace with $T_u$ loses at most one dimension. At the edge
the essential spectrum begins at zero, so the infinitely many
negative eigenvalues in $N\ge2$ can accumulate only at zero.

For the quantitative bound use only the two normalized angular
profiles proportional to $1$ and $i\omega_1$. About $x_0$, their
rescaled spatial profiles are respectively even and odd in $y_1$.
The even profile has value at least $c>0$ at $y=0$ and the odd
one has $|\partial_1(\varepsilon^{-1/2}v_{\varepsilon,a})(x_0)|
\ge c>0$, uniformly for $\varepsilon\le\varepsilon_0$.
These bounds follow directly from the frequency integral, since
its radial support stays away from zero. The derivatives of the
rescaled profiles through order two are uniformly bounded.
Consequently the even profile has $L^2(B_R)^2$ at least $cR^N$,
and the odd profile at least $cR^{N+2}$, uniformly for
$R\le R_0\le1$. For the odd profile use its linear Taylor term
at the center and bound the Taylor remainder by $C|y|^2$.
The two profiles are orthogonal on $B_R$ by parity. Thus on
their full real two-dimensional span,
\[
 \langle H_uv_{\varepsilon,a},v_{\varepsilon,a}\rangle
 \le \big(\lambda-\lambda_*+C\varepsilon^2
                     -c\varepsilon\alpha\big)\|a\|_2^2 .
\]
For a constrained local minimizer, the Hessian is nonnegative
on $T_u$, by the second variation along the norm sphere.
The two-dimensional trial space has a nonzero intersection
with $T_u$. It follows that
$\lambda-\lambda_*\ge c\varepsilon\alpha-C\varepsilon^2$
for every $0<\varepsilon\le\varepsilon_0$. Choosing
$\varepsilon=\min\{\varepsilon_0,c\alpha/(2C)\}$ proves
\eqref{nodal:quantifiedmultiplier}.
\end{proof}

\begin{corollary}[A nonvanishing core forces index growth]
\label{nodal:edgeindexgrowth}
Let $N\ge2$ and fix $s,p$ in the stated range. Suppose
$\lambda_n\to\lambda_*$ for a sequence of real finite-energy
stationary solutions $u_n$. If there are fixed $R,\mu>0$ and
centers $x_n$ with $|u_n|\ge\mu$ on $B_R(x_n)$, the constrained
Morse indices tend to infinity. In particular, uniformly
equicontinuous profiles of uniformly bounded constrained
index satisfy $\|u_n\|_\infty\to0$.
\end{corollary}
\begin{proof}
For every fixed finite-dimensional angular space the proof of
Theorem~\ref{nodal:edgeindex} bounds the quadratic form by
$(\lambda_n-\lambda_*+C\varepsilon^2-c\varepsilon)\|a\|_2^2$,
where $c>0$ is uniform in $n$ by the common ball bound. Fix
$\varepsilon$ sufficiently small, and then let $n$ tend to
infinity. This gives at least the dimension of that space minus
one negative directions in $T_{u_n}$ for all sufficiently large
$n$. The last assertion follows because uniform equicontinuity
turns a uniform positive lower bound at one point per profile
into a common ball bound.
\end{proof}

\section{Zero-exterior problems and the sharp positivity diameter}\label{app:bounded}
With zero exterior data, the equation permits positive solutions on sufficiently small domains. This section gives the sharp universal positivity diameter and a small-mass uniqueness result. The existence constructions adapt the variational frameworks of Gouasmia--Hajaiej \cite[Theorems 2.6--2.8]{GH2026}. Chen--Chen--Hauer \cite{CCH} provide the bounded-domain linear framework. Restricting a whole-space solution to a domain changes its nonlocal equation.

\subsection{Formulation and variational existence}
Let $\Omega\subset\R^N$ be bounded with $C^{1,1}$ boundary, let $0<s<1$, and set
\[
 X_0(\Omega)=\{u\in X:u=0\text{ a.e. in }\R^N\setminus\Omega\},
 \qquad p_{\mathrm m}=2+\frac{4s}{N}.
\]
Here $L$ acts on the zero extension, so the realization is not the spectral function of the classical Dirichlet Laplacian. Define
\[
 \mathcal S_{c,\Omega}=\{u\in X_0(\Omega):\|u\|_2=c\},\qquad
 M_\Omega(c)=\inf_{\mathcal S_{c,\Omega}}E(u).
\]
The stationary equation is
\begin{equation}\label{bounded:eq}
 2Lu+\lambda u=|u|^{p-2}u\text{ in }\Omega,
 \qquad u=0\text{ in }\Omega^c,\qquad\|u\|_2=c>0.
\end{equation}
It is understood weakly against $X_0(\Omega)$. Write $\mu_1=\mu_1(\Omega)$ for the first Dirichlet eigenvalue of $L$, with an $L^2$-normalized real eigenfunction $\phi_1$. The compact-resolvent construction is established in \cite[Theorem 1.5]{CCH}. No sign or simplicity assumption is needed for the existence result below.

\begin{theorem}[Bounded-domain existence]\label{bounded:existence}
For every $2<p\le p_{\mathrm m}$ and every $c>0$, $M_\Omega(c)$ is attained, and each minimizer solves \eqref{bounded:eq} for some real multiplier. If $p_{\mathrm m}<p<2_s^*$, there is $c_0>0$ such that \eqref{bounded:eq} has a constrained local energy minimizer for $0<c<c_0$. In this latter range the global constrained infimum is $-\infty$.
\end{theorem}
\begin{proof}
Put $A_+(u)=\int\ell_+|\widehat u|^2$ and $S(u)=\|(-\Delta)^{s/2}u\|_2^2$. The spectral bound gives
\[
 A(u)\ge A_+(u)-\frac{c^2}{es}\quad(u\in\mathcal S_{c,\Omega}).
\]
For $p<p_{\mathrm m}$, fractional Gagliardo--Nirenberg interpolation bounds the nonlinear term by a power strictly smaller than two of the $X$ norm at fixed mass. This gives the coercivity used in the subcritical variational argument of Gouasmia--Hajaiej \cite[Theorem 2.6]{GH2026}. On a bounded domain, compact embedding into $L^2$ and $L^p$ replaces the translation and strict-subadditivity arguments needed on $\R^N$. A minimizing sequence has a weak $X_0(\Omega)$ limit, converges strongly in these two Lebesgue spaces, and recovers exactly the prescribed mass. The positive Fourier part is weakly lower semicontinuous; the negative part is continuous under strong $L^2$ convergence because $\ell_-$ is bounded. Thus the infimum is attained.

At $p=p_{\mathrm m}$, the logarithmic factor gives a refinement of the elementary small-mass estimate. For every $\varepsilon>0$,
\[
 S(u)\le\varepsilon A_+(u)+C_\varepsilon\|u\|_2^2,
 \qquad \|u\|_p^p\le Cc^{p-2}S(u).
\]
The first inequality follows directly by splitting Fourier space where $\log|\xi|^2$ is large and its complement. Choosing $\varepsilon$ according to the fixed mass yields
\[
 E(u)\ge\tfrac12A_+(u)-C(c).
\]
Since $p_{\mathrm m}<2_s^*$, the same compactness argument applies for every $c>0$. The logarithmic coercivity also underlies the all-mass critical result of Gouasmia--Hajaiej \cite[Theorem 2.7]{GH2026}.

For $p_{\mathrm m}<p<2_s^*$, fix $R>\mu_1$ and minimize
\[
 F_c(v)=A(v)-\frac{c^{p-2}}p\|v\|_p^p
 \quad\text{on }\quad
 \mathcal K_R=\{v\in X_0(\Omega):\|v\|_2=1,\ A(v)\le R\}.
\]
The set is bounded in $X$, and compactness yields a minimizer. Its $L^p$ norm is bounded by a constant $C_R$ independent of $c$. On $A(v)=R$,
\[
 F_c(v)\ge R-\frac{c^{p-2}}pC_R>\mu_1
\]
for sufficiently small $c$, whereas $F_c(\phi_1)\le\mu_1$. The minimizer therefore lies in $A(v)<R$, where the extra energy constraint is inactive. Setting $u=cv$ gives a constrained local minimizer of $E$ on $\mathcal S_{c,\Omega}$ and a multiplier for \eqref{bounded:eq}. For the whole-space Pohozaev-branch construction, see \cite[Theorem 2.8]{GH2026}.

Finally, concentrate a fixed smooth bump of mass $c$ around an interior point of $\Omega$. Its quadratic energy grows like $t^{2s}\log t$, whereas its nonlinear energy grows like $t^{N(p-2)/2}$. The latter dominates for $p>p_{\mathrm m}$, proving $M_\Omega(c)=-\infty$.
\end{proof}

\subsection{Boundedness and interior regularity}
\begin{proposition}[Regularity of weak stationary profiles]\label{bounded:interior}
For $2<p<2_s^*$, every real weak solution $u\in X_0(\Omega)$ of \eqref{bounded:eq} is bounded. For every finite $q\ge2$,
\[
 u\in H^{1+2s,q}_{\mathrm{loc}}(\Omega),\qquad
 u\in C^{1,\alpha}_{\mathrm{loc}}(\Omega)
 \quad(0<\alpha<\min\{2s,1\}).
\]
Positive solutions are smooth in the interior. For even integer $p$, every real solution is smooth in the interior, including across its zeros.
\end{proposition}
\begin{proof}
Decompose the kernel as $K=K_+-K_-$, where $K_-$ is supported away from zero and belongs to $L^1\cap L^2$. Let $L_+$ denote the operator with kernel $K_+$ and set $\kappa=\int K_-$. Then
\[
 2L_+u=|u|^{p-2}u+(2\kappa-\lambda)u-2K_-*u,
 \qquad \|K_-*u\|_\infty\le\|K_-\|_2\|u\|_2.
\]
The positive near-field form controls the $H^s$ seminorm up to an $L^2$ term. Also
\[
 |u|^{p-2}\in L^q(\Omega),\qquad q=\frac{p}{p-2}>\frac{N}{2s}.
\]
Testing the positive-kernel equation with truncated powers of $u$ gives the usual Moser estimate for $|u|^\beta$. The potential term is controlled by $\||u|^{p-2}\|_q\||u|^\beta\|_{2q'}^2$. Since $2q'<2_s^*$, interpolation absorbs this term into the Sobolev term, with the remaining $L^2$ factor producing the iteration. If $N\le2s$, choose any finite Sobolev target exponent exceeding $2q'$. The bounded convolution term is controlled by Young's inequality and the lower-order integral of $|u|^{2\beta-1}$. Iteration gives $u\in L^\infty$. This is the nonlinear-potential adaptation of the truncation method used for linear boundedness in \cite[Theorem 1.4]{CCH}; the displayed strict inequality is what permits absorption.

For the interior bootstrap, fix a finite $q\ge2$ and
$\mu>2/(es)$. Write $H=|u|^{p-2}u+(\mu-\lambda)u$ on
$\Omega$. Let $\zeta,\zeta_1\in C_c^\infty(\Omega)$ with
$\zeta_1=1$ on a neighborhood of $\supp\zeta$.
On the whole space one has
\[
 (2L+\mu)(\zeta u)
 =\zeta H+[2L,\zeta](\zeta_1u)-2\zeta L((1-\zeta_1)u).
\]
The last term is smooth and compactly supported: the kernel
is differentiated only at positive separation from $\supp\zeta$,
and each such derivative has an integrable tail there.
For any fixed $0<\varepsilon<1$, the smooth high-frequency
part of the symbol belongs to $S^{2s+\varepsilon}_{1,0}$.
The cutoff commutator consequently maps $H^{a,q}$ to
$H^{a-2s+1-\varepsilon,q}$ by the standard order-one
commutator estimate for smooth symbols \cite[Sections 0.3 and 0.11]{Taylor1991}. The low-frequency
part is smoothing on the localized functions: its symbol
has compact support and is bounded, so its convolution
kernel has bounded derivatives of every order. Convolution
with the compactly supported inputs and localization gives
every finite Bessel order (for $q\ge2$, use also Plancherel
on the bounded-frequency part).

By \eqref{resolventLp}, if $u\in H^{a,q}_{\rm loc}$ and
$H\in H^{b,q}_{\rm loc}$, this gives
\[
 u\in H^{\,\min\{b+2s,\,a+1-\varepsilon\},q}_{\rm loc}.
\]
Here the same estimates at negative intermediate Bessel
orders follow by commuting the whole-space resolvent with
Bessel potentials. Boundedness provides $a=b=0$ locally
to start. For $0<a<1$, the composition estimate of
Proposition~\ref{stationaryregularity} gives $b=a$.
Iterating on nested cutoffs gives $u\in W^{1,q}_{\rm loc}$;
if a step gives order exactly one, the Sobolev chain rule
applies at that step. The chain rule then gives $b=1$, so
finitely many further cutoff steps yield $H^{1+2s,q}_{\rm loc}$.
Sobolev embedding gives the stated H\"older bounds.
On compact subsets where $u>0$, the nonlinearity is smooth
and the bootstrap continues to every order. For even $p$
the nonlinearity is polynomial, so the same holds across
zeros.
\end{proof}

\subsection{Regularity up to the boundary}
Let $d(x)=\dist(x,\partial\Omega)$ for $x\in\Omega$. The boundary scale contains a logarithmic correction. Recent work of Chen--Chen--Hauer \cite{CCHBoundary2026} establishes sharp boundary estimates for the fractional-logarithmic operator itself, using an explicit boundary factor. The argument below instead uses a positive-kernel decomposition and its associated renewal function. The positive-kernel boundary results used here are those of Kim--Kim--Lee--Lee \cite[Theorems 2.1--2.2]{KKLL2018}; we verify the required kernel hypotheses rather than applying them directly to the signed kernel $K$.

\begin{theorem}[Global and weighted boundary regularity]\label{bounded:global}
Every solution in Proposition~\ref{bounded:interior} has a zero extension belonging to $C^s(\R^N)$. There is an increasing reference function $V$ with
\begin{equation}\label{bounded:Vscale}
 V(r)\asymp\frac{r^s}{\sqrt{\log(1/r)}}\quad(r\downarrow0)
\end{equation}
such that, for some $\eta\in(0,1)$,
\begin{equation}\label{bounded:weightedregularity}
 \frac{u}{V(d)}\in C^\eta(\overline\Omega).
\end{equation}
In particular, $u=0$ continuously on $\partial\Omega$, and for small $d(x)$ and small $|x-y|$ respectively,
\begin{align}
 |u(x)|&\le C_u\frac{d(x)^s}{\sqrt{\log(e/d(x))}},\label{bounded:boundarydecay}\\
 |u(x)-u(y)|&\le C_u\frac{|x-y|^s}{\sqrt{\log(e/|x-y|)}}
 \quad(x,y\in\R^N).\label{bounded:globalmodulus}
\end{align}
The constants may depend on the domain, $N,s,p,\lambda$, and $\|u\|_\infty$. No small-diameter or sign assumption is required.
\end{theorem}
\begin{proof}
In this proof write $K(r)=C_{N,s}(b_{N,s}-2\log r)r^{-N-2s}$ for the radial interaction kernel. Choose $r_b\in(0,1)$ sufficiently small that $B=b_{N,s}-2\log r_b>0$, and write $D=N+2s$, $m=D+2/B$. Define the positive radial kernel
\[
 J(r)=\begin{cases}
 K(r),&0<r\le r_b,\\
 K(r_b)(r/r_b)^{-m},&r>r_b.
 \end{cases}
\]
The choice of $m$ makes $J$ and $J'$ continuous at $r_b$. Both $J$ and $-J'/r$ are decreasing: on $(0,r_b)$ the latter is
\[
 C_{N,s}r^{-D-2}\{D(b_{N,s}-2\log r)+2\},
\]
which has negative derivative, while on $(r_b,\infty)$ it is a positive multiple of $r^{-m-2}$. Since $J$ is decreasing, $J(r+1)\le J(r)$ for all $r>0$. Thus $J$ defines an isotropic unimodal pure-jump process, with the density and derivative conditions in \cite[(2.4)]{KKLL2018}. Put $H=K-J\in L^1(\R^N)$ and $q_H=\int H$. Its characteristic exponent satisfies
\[
 \Psi_J(\xi)=|\xi|^{2s}\log|\xi|^2+O(1)\quad(|\xi|\to\infty),
\]
because $H$ vanishes near zero and its multiplier is bounded. Its large-frequency growth therefore gives, for any fixed
$0<\alpha_1<s<\alpha_2<1$, constants $c,C>0$ such that
\[
 c(R/r)^{2\alpha_1}\le\frac{\Psi_J(R)}{\Psi_J(r)}
 \le C(R/r)^{2\alpha_2}\qquad(1<r\le R).
\]
The estimate follows first at large frequencies from
$\Psi_J(r)\asymp r^{2s}\log r$; positivity and continuity on the
remaining compact frequency interval absorb the other values into
the constants. This is the large-frequency weak scaling hypothesis
in \cite[(2.3)]{KKLL2018}; no scaling assumption at zero is needed.

The equation is equivalent to
\[
 L_Ju=G:=\tfrac12|u|^{p-2}u
 -(\lambda/2+q_H)u+H*u\quad\text{in }\Omega.
\]
Proposition~\ref{bounded:interior} gives $G\in C(\Omega)\cap L^\infty(\Omega)$, and
\[
 \|G\|_\infty\le C\{\|u\|_\infty^{p-1}+(1+|\lambda|)\|u\|_\infty\}.
\]
For continuity of the convolution, use $H\in L^1$, boundedness of $u$, and continuity of translations in $L^1$. The positive-kernel Dirichlet Green operator identifies the energy solution with the potential solution for this right-hand side; uniqueness follows from its coercive positive Dirichlet form. This identification permits application of the viscosity/potential estimates without assuming boundary continuity in advance. Bounded smooth approximations of $G$ with a uniform $L^\infty$ bound justify the estimates for the energy solution: coercivity identifies the energy limit, and compactness passes the uniform modulus and boundary-quotient bounds to that limit.

The generator convention in \cite{KKLL2018} is $-L_J$, so their estimates apply to $-L_Ju=-G$ with the same right-hand-side norm. Let $V$ be the renewal function of the ascending ladder-height process of the one-dimensional projection associated with $J$, normalized once and for all. Kim--Kim--Lee--Lee \cite[Theorems 2.1--2.2 and Lemma 2.4]{KKLL2018} give the $V$-modulus estimate and \eqref{bounded:weightedregularity}, together with
\[
 V(r)\asymp\Psi_J(1/r)^{-1/2}
 \asymp r^s\{\log(1/r)\}^{-1/2}
 \quad(r\downarrow0).
\]
The boundary estimate follows. For two points of $\Omega$, the generalized H\"older estimate gives $|u(x)-u(y)|\le C\|G\|_\infty V(|x-y|)$. If $x\in\Omega$ and $y\notin\Omega$, use $d(x)\le|x-y|$ and $u(y)=0$ to obtain the same bound from the boundary estimate. Both values vanish if both points are outside. This proves \eqref{bounded:globalmodulus}, and $V(r)\le Cr^s$ proves global $C^s$ regularity.
\end{proof}

\begin{remark}[Meaning of the boundary statement]
The exact renewal scale $V$ appears in the H\"older quotient. Its comparability with the elementary expression in \eqref{bounded:Vscale} gives explicit upper decay, but does not by itself permit replacing $V$ by that expression in \eqref{bounded:weightedregularity}. Global $C^s$ regularity concerns the zero extension; it does not imply global $H^{1+2s,q}$ regularity or smoothness across the boundary. A positive lower boundary coefficient requires a separate Hopf-type argument, and is not asserted for arbitrary nodal solutions.
\end{remark}

\subsection{Positive minimizers on small domains and nodal minimizers on large balls}
\begin{proposition}[Sharp universal diameter for positivity of constrained minimizers]\label{bounded:sign}
Assume $\operatorname{diam}(\Omega)\le\rho_{N,s}$. For $2<p\le p_{\mathrm m}$, every real global constrained minimizer has a fixed sign and, after multiplication by $-1$ if necessary, admits a representative that is strictly positive in $\Omega$. For $p_{\mathrm m}<p<2_s^*$, the small-mass restricted minimizers constructed in Theorem~\ref{bounded:existence} likewise admit a strictly positive representative after a possible global sign change.

Fix $c>0$ and $2<p\le p_{\mathrm m}$. For each $d_0>\rho_{N,s}$
there is a smooth bounded open set of diameter less than $d_0$
on which every real global constrained minimizer changes sign.
For $N\ge2$ this set can be chosen connected.
Every real normalized minimizer on $B_R$ also changes sign when $R$
is sufficiently large.
\end{proposition}
\begin{proof}
For a real zero-exterior competitor, the exact modulus identity of Appendix~\ref{app:modulus} reads
\[
 A(|u|)-A(u)=-4\iint_{\Omega\times\Omega}
 u^+(x)u^-(y)K(x-y)\,dx\,dy.
\]
Under the diameter condition the kernel is positive on almost every such pair, since $|x-y|=\rho_{N,s}$ is a product null set. Hence the inequality is strict if both sign components are nontrivial. Taking the modulus preserves mass, the nonlinear term and admissibility in $\mathcal K_R$. Both classes of minimizers thus have one sign.

After choosing the global sign, Proposition~\ref{bounded:interior} gives local $C^{1,\alpha}$ regularity with $1+\alpha>2s$. Symmetrizing the integral near the kernel singularity and using boundedness for the separated tail shows that $Lu$ is continuous in $\Omega$ and represents the weak operator there. Hence the equation holds pointwise. If $u(x_0)=0$ at an interior point, then $\nabla u(x_0)=0$. The integral at $x_0$ converges absolutely and
\[
 Lu(x_0)=-\int_\Omega u(y)K(x_0-y)\,dy<0.
\]
The equation gives $Lu(x_0)=0$, a contradiction. Hence $u>0$ in $\Omega$.

For optimality, choose two small open balls $B_1,B_2$ whose closures
have mutual distance greater than $\rho_{N,s}$ and whose union
$U$ has diameter less than $d_0$. The kernel is strictly negative
on all cross interactions. Suppose a real minimizer on $U$ has
one sign, and choose it nonnegative. If both restrictions $u_i$
to $B_i$ are nonzero, replacing $u_1+u_2$ by $u_1-u_2$ preserves
mass and the nonlinear term and changes $A$ by
$4\int_{B_1\times B_2}u_1(x)u_2(y)K(x-y)\,dx\,dy<0$.
The cut into restrictions preserves $X$ by smooth cutoffs between
the separated balls. If one restriction vanishes identically, then
on that ball $Lu=-\int K(x-y)u(y)\,dy>0$, contrary to the Euler equation.
Thus every real minimizer on $U$ changes sign.

For $N\ge2$, let $C$ be the union of the two closed balls and the
segment joining their centers. Choose smooth bounded connected
open sets $U_n$ containing $C$ and contained in its $1/n$-neighborhood.
Such sets are obtained by mollifying the distance to $C$, taking a
regular sublevel set, and keeping the component containing $C$.
Their diameters are eventually less than $d_0$ because adding the
segment does not change the diameter of the union of the balls.
If one-sign minimizers existed along a subsequence, choose them
nonnegative and apply the coercivity of Theorem~\ref{bounded:existence}
in a fixed enclosing ball. There is a subsequence converging weakly
in $X$ and strongly in $L^2$ and $L^p$ to a nonnegative function
with norm $c$. The limit is zero almost everywhere outside $U$,
since the two boundaries and the joining segment are null sets.
Weak lower semicontinuity of the positive part of the quadratic
form and strong convergence for the other energy terms give
$E(u)\le\liminf_n M_{U_n}(c)\le M_U(c)$.
The last inequality uses $U\subset U_n$. The limit would be a
nonnegative minimizer on $U$, which was just excluded.

For large balls, let $M_R(c)$ be the constrained minimum on $B_R$. Density of compactly supported functions in the whole-space form domain, followed by mass normalization, gives $M_R(c)\downarrow M(c)$. Proposition~\ref{positiverestrictiongap} gives $M_+(c)>M(c)$, where $M_+$ is the whole-space infimum over nonnegative competitors. Thus $M_R(c)<M_+(c)$ for large $R$. A one-sign minimizer on $B_R$, extended by zero and with its sign chosen nonnegative, would have energy at least $M_+(c)$, a contradiction. This last assertion classifies normalized minimizers on those balls, not every stationary solution there.
\end{proof}

\begin{corollary}[Simplicity of the first Dirichlet eigenvalue]\label{bounded:firstsimple}
If $\operatorname{diam}(\Omega)\le\rho_{N,s}$, the first Dirichlet eigenvalue $\mu_1(\Omega)$ is simple, and its real eigenfunction can be chosen strictly positive in $\Omega$.
\end{corollary}
\begin{proof}
Under the small-diameter condition, the modulus argument applies to first eigenfunctions as well. Every nonzero first eigenfunction has one sign, and linear interior regularity followed by the interior-zero argument makes its nonnegative representative strictly positive. If the eigenspace had dimension greater than one, it would contain a nonzero eigenfunction orthogonal to this positive representative, which could not have one sign. Hence the first eigenvalue is simple in this case.
\end{proof}

The small-mass uniqueness and multiplier expansion near the first
Dirichlet eigenfunction are proved in Theorem~\ref{bounded:uniqueness}.

\section*{Concluding remarks and open problems}
The results suggest several distinct directions for further investigation. First, existence of nonzero finite-energy solutions for $0<\lambda\le\lambda_*$ remains unresolved; the resonance conditions derived in Section~\ref{sec:radialnodal} are necessary conditions, not existence statements. Second, the optimality of the quantitative multiplier gap for constrained local minimizers and the number of their nodal domains are not determined. Third, complete source-moment cancellation has not been excluded: the obstruction to exponential localization does not by itself exclude decay faster than every algebraic power.

For the nonlinear fractional logarithmic $p$-Laplacian, a central question is whether the order restriction in Theorem~\ref{thm:nonlinearpweakpoho} can be removed. This requires additional control of the deformation remainder, potentially through improved regularity of stationary solutions. Finally, the existence of positive finite-energy solutions in the sublinear regime and of sign-changing solutions at the pure logarithmic endpoint remains open here. These questions concern different mechanisms and are not consequences of the failure of rearrangement alone.

\appendix
\section{Two related logarithmic operators}\label{app:relatedoperators}

\subsection{The logarithmic Laplacian}\label{app:logendpoint}
We first consider the whole-space operator $L_0=\log(-\Delta)$, with symbol $\log|\xi|^2$, and the pure-power equation
\begin{equation}\label{logendpoint:eq}
 2L_0u+\lambda u=|u|^{p-2}u\quad\text{in }\R^N,
 \qquad N\ge1,\quad p>2,\quad\lambda\in\R.
\end{equation}
The integral representation used below is due to Chen--Weth \cite{ChenWeth2019}; see also Pollastro--Soave \cite{PollastroSoave2025} for Dirichlet spectral and symmetry theory. These background results are not claimed as new. Specifically,
\[
 L_0\varphi(x)=c_N\int_{\R^N}
 \frac{\varphi(x)\mathbf1_{\{|x-y|<1\}}-\varphi(y)}{|x-y|^N}\,dy
 +\rho_N\varphi(x),
\]
where $c_N=\pi^{-N/2}\Gamma(N/2)>0$ and
$\rho_N=2\log2+\psi(N/2)-\gamma$, with $\gamma$ the Euler constant.
We use the explicit whole-space form space
\[
 \mathcal X_0=\left\{u\in L^2(\R^N;\R):
 \int_{\R^N}|\log|\xi|^2|\,|\widehat u(\xi)|^2\,d\xi<\infty\right\},
 \qquad \mathcal Y_0=\mathcal X_0\cap L^p(\R^N),
\]
with norm $\|u\|_{\mathcal X_0}^2=\int(1+|\log|\xi|^2|)|\widehat u|^2$ and the sum norm on $\mathcal Y_0$. Write
\[
 A_0(u)=\int\log|\xi|^2|\widehat u|^2,\qquad
 E_0(u)=A_0(u)-\frac1p\|u\|_p^p.
\]
A weak solution in this section satisfies
$2\langle L_0u,v\rangle+\lambda\int uv=\int|u|^{p-2}uv$ for every $v\in\mathcal Y_0$, with the Fourier bilinear pairing.

\paragraph{Relation to previous work and scope.}
Chen--Zhou \cite{ChenZhou2024} classify positive entire profiles for $L_0u=(4/N)u\log u$ and prove a nonexistence result away from that coefficient under additional integrability assumptions. Arora--Giacomoni--Vaishnavi \cite{AGV2025} study bounded-domain problems with logarithmic nonlinearities. Failure of coercivity for the focusing pure-power energy is discussed in \cite{HLogNLS2026}. The result below is a whole-space distributional supersolution theorem in $L^2$, proved by Gaussian testing. It applies to nonnegative pure-power sources and to positive-order perturbations without requiring local boundedness or finite logarithmic energy. The logarithmic source $u\log u$ in the Chen--Zhou equation can be negative, so its positive profiles do not contradict this supersolution result.

\begin{theorem}[No nonnegative $L^2$ supersolution]\label{logendpoint:sign}
Let $N\ge1$, $\lambda\in\R$, $\kappa\ge0$, $0<t\le1$, and set
\[
 L_{0,\kappa,t}=\log(-\Delta)+\kappa(-\Delta)^t.
\]
If $u\in L^2(\R^N)$ is nonnegative and
\begin{equation}\label{logendpoint:supersolution}
 (2L_{0,\kappa,t}+\lambda)u\ge0
 \qquad\text{in }\mathcal D'(\R^N),
\end{equation}
then $u=0$. Here the distributional inequality means
\[
 \int u\,(2L_{0,\kappa,t}\psi+\lambda\psi)\ge0
 \quad\text{for every nonnegative }\psi\in C_c^\infty(\R^N).
\]
In particular, for every $p>2$, every nonzero real $L^2$
distributional solution of
\begin{equation}\label{logendpoint:mixedpower}
 2L_{0,\kappa,t}u+\lambda u=|u|^{p-2}u,
 \qquad |u|^{p-2}u\in L^1_{\mathrm{loc}}(\R^N),
\end{equation}
has nontrivial positive and negative parts. Thus no positive
normalized profile exists, including for $\kappa=0$ in
\eqref{logendpoint:eq}. No local boundedness, global $L^p$
bound, or finite logarithmic energy is assumed.
\end{theorem}
\begin{proof}
Let $\phi(x)=e^{-|x|^2}$. We first prove the global upper bound
\begin{equation}\label{logendpoint:gaussianupper}
 L_0\phi\le C_0\phi\qquad\text{on }\R^N.
\end{equation}
The function $L_0\phi$ is continuous, since its Fourier transform
$\log|\xi|^2\widehat\phi(\xi)$ is integrable. For $r=|x|\ge2$,
the near-field part of the integral representation is bounded
above in absolute value by
$C(1+r)e^{-(r-1)^2}$: use the mean value theorem on $B_1(x)$
and $\int_{|z|<1}|z|^{1-N}\,dz<\infty$.
The negative far-field integral contains the contribution of
$y\in B_1(0)$, and hence is at most $-c(1+r)^{-N}$.
Absorbing the Gaussian zeroth-order term into the first bound gives
\[
 L_0\phi(x)\le C(1+r)e^{-(r-1)^2}-c(1+r)^{-N}<0
\]
for sufficiently large $r$. On the remaining compact set,
$\phi>0$ and continuity bounds $L_0\phi/\phi$ above.
This proves \eqref{logendpoint:gaussianupper}.

For $0<t<1$, the fractional Gaussian estimate in
Lemma~\ref{gaussiantests}, with the order replaced by $t$,
gives $(-\Delta)^t\phi\le C_t\phi$, where $C_t>0$.
For $t=1$ the same estimate holds with $C_t=2N$, since
$-\Delta\phi=(2N-4|x|^2)\phi$. The exact scaling identity
for $\phi_R(x)=\phi(x/R)$ therefore yields
\begin{equation}\label{logendpoint:mixedgaussian}
 \begin{split}
 L_{0,\kappa,t}\phi_R(x)
 &=(L_0\phi)(x/R)-2\log R\,\phi_R(x)
       +\kappa R^{-2t}((-\Delta)^t\phi)(x/R)\\
 &\le\bigl(C_0-2\log R+\kappa C_tR^{-2t}\bigr)\phi_R(x).
 \end{split}
\end{equation}

Gaussian testing is legitimate for an arbitrary $L^2$
distributional supersolution. Indeed, $L_{0,\kappa,t}$ maps
$\mathcal S(\R^N)$ continuously into $L^2$: the logarithmic
symbol is square integrable near zero, and both symbol terms
have at most polynomial growth at infinity. Choose
$0\le\chi\in C_c^\infty$ equal to one near zero. For fixed
$R$, the nonnegative compactly supported functions
$\psi_n(x)=\chi(x/n)\phi_R(x)$ converge to $\phi_R$ in
$\mathcal S$. Thus
$(2L_{0,\kappa,t}+\lambda)\psi_n$ converges in $L^2$ to
$(2L_{0,\kappa,t}+\lambda)\phi_R$. Passing to the limit in
\eqref{logendpoint:supersolution} gives
\[
 \begin{split}
 0&\le\int u(2L_{0,\kappa,t}\phi_R+\lambda\phi_R)\\
  &\le\bigl(2C_0+2\kappa C_tR^{-2t}+\lambda-4\log R\bigr)
                                                          \int u\phi_R.
 \end{split}
\]
If $u\ge0$ is nonzero, the last integral is finite and strictly
positive. The coefficient is negative for all sufficiently large
$R$, a contradiction. A nonnegative solution of
\eqref{logendpoint:mixedpower} is a supersolution because its
source is nonnegative. Applying the same argument to $-u$
excludes nonpositive nonzero solutions as well.
\end{proof}

\begin{corollary}[Several positive-order perturbations]
Let $T=L_0+\sum_{j=1}^m\kappa_j(-\Delta)^{t_j}$, where $\kappa_j\ge0$ and $0<t_j\le1$. For every real $\lambda$, a nonnegative $u\in L^2$ satisfying $(2T+\lambda)u\ge0$ distributionally is zero.
\end{corollary}
\begin{proof}
The Gaussian estimates in Theorem~\ref{logendpoint:sign} give
$T\phi_R\le(C_0-2\log R+\sum_j\kappa_j C_{t_j}R^{-2t_j})\phi_R$.
The same compact approximation is valid because the finite sum of symbols maps Schwartz functions continuously into $L^2$. Testing the supersolution yields a strictly negative upper bound for large $R$ if $u\ne0$, a contradiction.
\end{proof}

\begin{proposition}[No constrained local energy minima]\label{logendpoint:minima}
For every $c>0$ and $p>2$, $E_0$ is unbounded below on $\{u\in\mathcal Y_0:\|u\|_2=c\}$ and has no local minimum there in the $\mathcal Y_0$ topology.
\end{proposition}
\begin{proof}
For $u_t(x)=e^{Nt/2}u(e^tx)$, put $a=N(p-2)/2>0$. Direct Fourier scaling yields
\[
 \|u_t\|_2=c,\qquad
 E_0(u_t)=A_0(u)+2c^2t-\frac{e^{at}}p\|u\|_p^p.
\]
This tends to $-\infty$ as $t\to\pm\infty$. Its second derivative is $-a^2e^{at}\|u\|_p^p/p<0$. The dilation curve is continuous in $\mathcal Y_0$: this is standard in $L^p$, and follows in $\mathcal X_0$ by density and the bound
$1+|\log|e^t\xi|^2|\le(1+2|t|)(1+|\log|\xi|^2|)$.
A local minimum on the mass sphere would give a local minimum of this strictly concave scalar function, a contradiction.
\end{proof}

\begin{remark}[Endpoint limitations]
There are no constrained energy minimizers for the pure logarithmic energy $E_0$; least-action solutions are not addressed. Theorem~\ref{logendpoint:sign} requires only $L^2$ membership and the distributional supersolution inequality; its pure-power consequence requires the source to be locally integrable so that the equation is defined. For fixed $p>2$, the positive-order mass-subcritical condition $2<p<2+4s/N$ fails as $s\downarrow0$, so the positive-order existence results do not pass to this endpoint. Neither existence nor uniqueness of nonzero sign-changing solutions of \eqref{logendpoint:eq} is proved here.
\end{remark}

\subsection{Whole-space sign change for the fractional logarithmic \texorpdfstring{$p$}{p}-Laplacian}
\label{sec:nonlinearp}
Here $p>1$ is the operator exponent and $q>p$ is the source exponent.
Write $J_p(a)=|a|^{p-2}a$ and use the weak kernel realization of
$(-\Delta)_p^{s+\log}$ from \cite[Section 2]{BGHO2026}. Its kernel is
\begin{equation}\label{eq:nonlinearpkernel}
 K(z)=C_{N,s,p}\frac{B_{N,s,p}-p\log|z|}{|z|^{N+sp}},
 \qquad C_{N,s,p}>0,\qquad
 B_{N,s,p}=\partial_s\log C_{N,s,p}.
\end{equation}
Put $K_+=\max\{K,0\}$ and $K_-=\max\{-K,0\}$. The kernel $K_+$
is supported in $\overline B_\rho$, $\rho=\exp(B_{N,s,p}/p)$,
and $K_-\in L^1$. For any kernel $H$ occurring below, use
\begin{align*}
 A_H(v)&=\frac12\iint |v(x)-v(y)|^pH(x-y)\,dx\,dy,\\
 \langle\mathcal L_H v,\phi\rangle
 &=\frac12\iint J_p(v(x)-v(y))(\phi(x)-\phi(y))H(x-y)\,dx\,dy .
\end{align*}
The energy space is $X_p=\{v\in L^p:A_{K_+}(v)<\infty\}$.
Since $K_+(z)\gtrsim |z|^{-N-sp}$ near zero, its form and the
$L^p$ norm control the $W^{s,p}$ norm. Thus
$\|v\|_q^p\le C(A_{K_+}(v)+\|v\|_p^p)$ in the finite
Sobolev range used below \cite{DPV}.

Define the Rayleigh threshold on the nonnegative cone by
\begin{equation}\label{eq:nonlinearpcone}
 \Lambda_+=\sup_{0\ne v\in X_p,\ v\ge0}
                  \frac{-A_K(v)}{\|v\|_p^p}.
\end{equation}
For $a,b\ge0$ one has $|a-b|^p\le a^p+b^p$, so
$A_{K_-}(v)\le M\|v\|_p^p$ with $M=\int K_-$, giving
$\Lambda_+\le M$. Also $\Lambda_+>0$: for a nonzero
nonnegative smooth compactly supported $v$, the mass-preserving
dilation $v_a(x)=a^{N/p}v(ax)$ gives
$A_K(v_a)=a^{sp}(A_K(v)+p\log a\,A_{C_{N,s,p}|\cdot|^{-N-sp}}(v))<0$
for small $a>0$.

\begin{theorem}[Nonlinear whole-space sign change above the cone threshold]
\label{thm:nonlinearpwhole}
Let $0<s<1$, $1<p<q<\infty$, with $q\le Np/(N-sp)$ if $sp<N$.
Every nonzero real weak solution $u\in X_p$ of
\begin{equation}\label{eq:nonlinearpstationary}
 \mathcal L_K u+\lambda J_p(u)=J_q(u)\qquad\text{in }\R^N
\end{equation}
changes sign if $\lambda>\Lambda_+$. In particular, every real
global minimizer of
$A_K(u)/p-\|u\|_q^q/q$ at any prescribed positive $L^p$ norm
changes sign whenever such a minimizer exists.
\end{theorem}
\begin{proof}
Suppose $u\ge0$, $u\not\equiv0$. For $d>\rho$, put
$H_d=K_-\mathbf1_{\{|z|>d\}}$, $m_d=\int H_d$, and $K_d=K+H_d$.
For $a,b\ge0$ one has $J_p(a-b)\le 2a^{p-1}-c_pb^{p-1}$
with some $c_p>0$. Indeed, for $b\le 2a$ use
$J_p(a-b)\le a^{p-1}$ and choose $c_p\le 2^{1-p}$. For
$b>2a$ use $J_p(a-b)\le-2^{1-p}b^{p-1}$.
Since $m_d\to0$, choose $d$ so that $\lambda'=\lambda-2m_d>\Lambda_+$.
The equation gives the weak inequality
\begin{equation}\label{eq:nonlinearptrunc}
 \mathcal L_{K_d}u+\lambda' u^{p-1}
 \le u^{q-1}-c_p(H_d*u^{p-1}).
\end{equation}
Here convolution is well defined in $L^{p/(p-1)}$. Since $u$ is
nonzero, there is a bounded set of positive measure where it exceeds
a positive constant. Integrating over that set gives
\begin{equation}\label{eq:nonlinearpforcing}
 (H_d*u^{p-1})(x)\ge c|x|^{-N-sp}\log|x|
 \quad\text{for all sufficiently large }|x|.
\end{equation}

For $v\ge0$, one has $A_{K_d}(v)\ge A_K(v)\ge-\Lambda_+\|v\|_p^p$,
and $A_{K_d}(v)\ge A_{K_+}(v)-M\|v\|_p^p$.
A convex combination gives, since $\lambda'>\Lambda_+$,
\begin{equation}\label{eq:nonlinearpcoercive}
 A_{K_d}(v)+\lambda'\|v\|_p^p
 \ge c\bigl(A_{K_+}(v)+\|v\|_p^p\bigr)
 \quad (v\ge0)
\end{equation}
for some $c>0$.

Let $0\le\eta_R\le1$ be a uniformly Lipschitz radial cutoff, zero on
$B_R$ and one outside $B_{R+1}$. Put $v_R=u\eta_R$ and
$F_R=\{R-d<|x|<R+1+d\}$. The following signed-kernel localization
estimate holds for any $\varepsilon>0$:
\begin{equation}\label{eq:nonlinearpcutoff}
 \langle\mathcal L_{K_d}u,u\eta_R^p\rangle
 \ge A_{K_d}(v_R)-\varepsilon A_{K_+}(v_R)
                   -C_{\varepsilon,d}\int_{F_R}u^p.
\end{equation}
For the positive kernel, if $0\le\vartheta\le\theta\le1$, expand
$a\theta^p-b\vartheta^p=\theta^p(a-b)+b(\theta^p-\vartheta^p)$.
Young's inequality absorbs the error in
$J_p(a-b)(a\theta^p-b\vartheta^p)$ into an arbitrarily small
multiple of $\theta^p|a-b|^p$ and a multiple of
$b^p|\theta-\vartheta|^p$. Using also
$|a\theta-b\vartheta|^p\le (1+\varepsilon')\theta^p|a-b|^p
+C_{\varepsilon'}b^p|\theta-\vartheta|^p$ with sufficiently small
$\varepsilon'$ gives the factor $1-\varepsilon$ in front of the
localized energy. Exchange the two points when $\vartheta>\theta$.
The positive-kernel error is bounded by the shell integral in
\eqref{eq:nonlinearpcutoff} using the finite integral
$\int |z|^pK_+(z)\,dz$. For the truncated negative kernel the
localized integrands agree wherever the two cutoff values coincide.
Otherwise their difference is bounded by $C(a^p+b^p)$, and both
points lie in $F_R$ because the kernel has range $d$.
Integrability of that kernel gives the other shell error.

Using $u\eta_R^p$ in \eqref{eq:nonlinearptrunc}, dropping the negative
convolution term and combining \eqref{eq:nonlinearpcoercive} and
\eqref{eq:nonlinearpcutoff}, we obtain
\[
 c_1\bigl(A_{K_+}(v_R)+\|v_R\|_p^p\bigr)
 \le \int_{|x|>R}u^{q-p}|v_R|^p+C_d\int_{F_R}u^p
\]
for sufficiently small $\varepsilon$. The cutoff tests belong
to $X_p$ by the same finite $p$th kernel moment. The weak equation
and inequality extend to these tests by density and continuity
of the pairings. Equivalently one may use an additional compact
cutoff tending to one, with convergence in $X_p$, obtained by
dominated convergence in the difference form and the finite
$p$th moment of $K_+$. H\"older's inequality and the Sobolev
embedding bound the first term on the right by
$C\|u\|_{L^q(\{|x|>R\})}^{q-p}(A_{K_+}(v_R)+\|v_R\|_p^p)$.
This is absorbed for large $R$. Hence
\begin{equation}\label{eq:nonlinearpgeometric}
 A_{K_+}(v_R)+\|v_R\|_p^p\le C\int_{F_R}u^p .
\end{equation}
With $T(r)=\int_{|x|>r}u^p$, it follows that
$T(R+1+d)\le C(T(R-d)-T(R+1+d))$.
Iteration yields $T(R)\le Ce^{-bR}$ for some $b>0$.
Equation \eqref{eq:nonlinearpgeometric} then gives the same exponential
bound for the localized $p$th energy and $L^p$ norm, and the
embedding gives exponential $L^q$ tails.

Take a nonzero, nonnegative smooth test supported in a unit ball
translated to $x_r=re_1$. All pairs in its $K_d$ pairing lie
within distance $1+d$ of $x_r$. Choose the cutoff in
\eqref{eq:nonlinearpgeometric} so that it equals one on this region.
H\"older's inequality in the difference form bounds the positive
and truncated negative kernel pairings by exponentially small
quantities. For the negative part one also uses
$A_{K_-}(v_R)\le M\|v_R\|_p^p$. The two power pairings in
\eqref{eq:nonlinearptrunc} are exponentially small by the $L^p$
and $L^q$ bounds. In contrast, \eqref{eq:nonlinearpforcing} gives
a lower bound $cr^{-N-sp}\log r$ for the convolution paired
with this test. This contradicts \eqref{eq:nonlinearptrunc} for
large $r$. Oddness treats $u\le0$.

Finally, if a global minimizer with $\|u\|_p=c>0$ had one sign,
choose it nonnegative. Comparison with a sequence approaching
\eqref{eq:nonlinearpcone}, scaled to norm $c$, gives
$A_K(u)/p-\|u\|_q^q/q\le-\Lambda_+c^p/p$, since the nonlinear
term of each competitor is nonpositive in the energy. The
Euler equation tested with $u$ yields
$\lambda c^p=\|u\|_q^q-A_K(u)$, so
$\lambda\ge\Lambda_++(1-p/q)\|u\|_q^q/c^p>\Lambda_+$.
The first part of the theorem excludes that sign.
\end{proof}

\begin{lemma}[Exterior decay for nonnegative finite-energy solutions]
\label{lem:nonlinearpexteriordecay}
Assume the Sobolev range of Theorem~\ref{thm:nonlinearpwhole}.
If $u\in X_p$ is a nonnegative weak solution of
\eqref{eq:nonlinearpstationary}, then
\[
 \lim_{R\to\infty}\operatorname*{ess\,sup}_{|x|>R}u(x)=0.
\]
\end{lemma}
\begin{proof}
For $u\ge0$, $J_p(u(x)-u(y))\le u(x)^{p-1}$, so
$\mathcal L_{K_-}u\le M u^{p-1}$, where $M=\int K_-$.
Hence $\mathcal L_{K_+}u\le u^{q-1}+c_0u^{p-1}$ weakly,
with $c_0=M+|\lambda|$. We use a truncation argument of
De Giorgi type, as in the theory of nonlocal Caccioppoli
estimates \cite{DKP2016}, absorbing the critical potential
by the $L^q$ tail of $u$.

Fix $a>0$. Set $r_n=R+1-2^{-n}$, $D_n=\{|x|>r_n\}$,
$k_n=a(2-2^{-n})$, $w_n=(u-k_n)_+$, and
$Y_n=\int_{D_n}w_n^p$. Choose $0\le\eta_n\le1$ equal to zero
on $|x|\le(r_n+r_{n+1})/2$ and one on $D_{n+1}$, with
$|\nabla\eta_n|\le C2^n$. Use $w_n\eta_n^p$ as a test.
Multiplication by bounded Lipschitz functions and truncation
preserve $X_p$, so this is justified as in
\eqref{eq:nonlinearpcutoff}.

Write $v_n=w_n\eta_n$. On $D_n\times D_n$ one can replace
$J_p(u(x)-u(y))$ in the pairing by $J_p(w_n(x)-w_n(y))$ for
a lower bound. The factors coincide when both truncations are
positive. When exactly one is positive, the sign of the test
difference and monotonicity of $J_p$ give the lower bound.
The positive-kernel estimate from \eqref{eq:nonlinearpcutoff}
then controls the energy of $v_n$ over $D_n\times D_n$ up to
$C2^{np}Y_n$, using $\int |z|^p K_+(z)\,dz<\infty$.

For the mixed pairs with one point outside $D_n$, the support
of the test is at distance at least $2^{-n-2}$ from that
complement. Their contribution from below is bounded by
$-C B^n\|u\|_p^{p-1}\int_{D_n} w_n$, with constants
$C>0$, $B>1$ independent of $R,n$. Indeed, for the point $x$
in the support of the test, the negative contribution is at
most $w_n(x)\eta_n(x)^p$ times the convolution of $u^{p-1}$
with $K_+\mathbf1_{\{|z|\ge2^{-n-2}\}}$. Its $L^\infty$ norm
is bounded by H\"older, since this truncated kernel has
$L^p$ norm at most $C B^n$. The mixed pairs contribute at most
$C B^nY_n$ to the energy of $v_n$, by the corresponding
truncated $L^1$ norm of $K_+$. These estimates give
\[
 c A_{K_+}(v_n)\le
 \int (u^{q-1}+c_0u^{p-1})w_n\eta_n^p
 + C B^n\left(Y_n+\|u\|_p^{p-1}\int_{D_n}w_n\right).
\]

On $u>2k_n$, $u\le2w_n$, so the nonlinear term here is at
most $2^{p-1}\int_{D_n}u^{q-p}|v_n|^p$. The lower-order term
on the same set is bounded by $C Y_n$. On $k_n<u\le2k_n$
both sources are bounded by a constant depending on $a,p,q,c_0$,
so their contribution is at most $C_a\int_{D_n}w_n$.
After adding $\|v_n\|_p^p\le Y_n$, H\"older's inequality and
the embedding from the definition of $X_p$ absorb the nonlinear
term for large $R$: its relative bound is at most
$C\|u\|_{L^q(\{|x|>R\})}^{q-p}$. This gives
\[
 \|v_n\|_q^p\le C_a B^n\left(Y_n+\int_{D_n}w_n\right)
\]
with constants independent of $R,n$. For $n\ge1$ the
measure of $\{u>k_n\}\cap D_n$ is at most
$(k_n-k_{n-1})^{-p}Y_{n-1}$. As $Y_n\le Y_{n-1}$,
H\"older gives $\int_{D_n}w_n\le C_a B_1^nY_{n-1}$.
On $D_{n+1}$ the cutoff equals one. Using H\"older there
with the measure bound for $\{u>k_{n+1}\}$ yields
\[
 Y_{n+1}\le C_a B_2^nY_{n-1}^{1+(1-p/q)} .
\]
Since $q>p$, the even subsequence tends to zero if $Y_0$
is sufficiently small. In detail, for a recurrence
$Z_{j+1}\le C D^j Z_j^{1+\beta}$ with $\beta>0$, the bound
$Z_j\le C^{-1/\beta}D^{-1/\beta^2-j/\beta}$ follows by induction
from the same bound at $j=0$. Here $Y_0$ can be made arbitrarily
small by enlarging $R$, since $u\in L^p$. Passing to the
limit gives $u\le2a$ almost everywhere on $|x|>R+1$.
As $a>0$ was arbitrary, this proves the lemma.
\end{proof}

\begin{theorem}[Whole-space sign change when $sp<1$]
\label{thm:nonlinearpbelowcone}
Assume the Sobolev range of Theorem~\ref{thm:nonlinearpwhole} and set
$\sigma=sp<1$. Every nonzero real finite-energy solution of
\eqref{eq:nonlinearpstationary} changes sign for $\lambda\ne0$.
At $\lambda=0$, sign change follows if $u\in L^{p-1}$ or
$\sigma>N/p$.
\end{theorem}
\begin{proof}
By oddness it suffices to rule out a nonnegative nonzero solution.
Put $w=u^{p-1}$ and $f=u^{q-1}$. We first test with
$\phi_R(x)=\langle x/R\rangle^{-m}$, where
$N<m<N+\sigma$ and $\langle z\rangle=(1+|z|^2)^{1/2}$.
These tests are in $X_p$, as follows from their $W^{1,p}$ bounds
and the finite $p$th moment of $K_+$. The bound
$|J_p(a-b)|\le a^{p-1}+b^{p-1}$ for $a,b\ge0$ gives
\begin{equation}\label{eq:nonlinearpweighttest}
 |\langle\mathcal L_K u,\phi_R\rangle|
 \le C R^{-\sigma}\log(e+R)\int w\phi_R\qquad(R\ge2).
\end{equation}
Here is a pointwise bound that justifies this estimate. Set $l=R+|x|$.
For $|z|\le l/2$, the weight on the segment from $x$ to $x-z$ is
comparable to $\phi_R(x)$, and its gradient there is at most
$C\phi_R(x)/l$. Thus the integral of
$|K(z)||\phi_R(x)-\phi_R(x-z)|$ over this region is bounded by
$C\phi_R(x)l^{-\sigma}\log(e+l)$, using $\sigma<1$.
On $|z|>l/2$ the term with $\phi_R(x)$ has the same bound, while
the term with $\phi_R(x-z)$ is bounded by
$CR^N l^{-N-\sigma}\log(e+l)$ using $\int\phi_R=O(R^N)$.
After division by $\phi_R(x)\asymp(R/l)^m$ the last bound is
$CR^{N-m}l^{m-N-\sigma}\log(e+l)$, at most
$CR^{-\sigma}\log(e+R)$. All integrals with $w\phi_R$ are finite by
H\"older's inequality.

If $\lambda<0$, the equation and \eqref{eq:nonlinearpweighttest}
give $\int f\phi_R<0$ for large $R$, a contradiction.
If $\lambda=0$ and $w\in L^1$, the right-hand side of
\eqref{eq:nonlinearpweighttest} tends to zero. The same holds when
$\sigma>N/p$ because $\int w\phi_R\le CR^{N/p}\|u\|_p^{p-1}$.
Monotone convergence then implies $f=0$.

For $\lambda>0$, choose $a>0$ so that $a^{q-p}<\lambda/4$.
On $\{u\le a\}$ use $f\le (\lambda/4)w$. On $\{u>a\}$ the
function $f$ is integrable, bounded by $a^{-1}u^q$.
The equation and \eqref{eq:nonlinearpweighttest} give a uniform
bound on $\int w\phi_R$ for large $R$. Monotone convergence
now gives $w,f\in L^1$ and
\begin{equation}\label{eq:nonlinearpzeromass}
 \lambda W=F,\qquad W=\int w>0,\qquad F=\int f.
\end{equation}

We next test with $\cos(x\cdot\xi)$. Such tests are justified
by smooth compact cutoffs tending to one: their increments
are bounded by $C\min\{|z|,1\}$ uniformly in the cutoff
radius for fixed $\xi$, and
$|J_p(u(x)-u(x-z))|\le w(x)+w(x-z)$. The product is integrable
against $|K(z)|\,dz\,dx$ because $\sigma<1$.

At each pair of nonnegative values $a,b$ write
\[
 J_p(a-b)=a^{p-1}-b^{p-1}+D_p(a,b).
\]
The error satisfies, for some $0<\theta<1$,
\[
 |D_p(a,b)|\le C\bigl(
 (a^{p-1})^{1-\theta}(b^{p-1})^\theta+
 (b^{p-1})^{1-\theta}(a^{p-1})^\theta\bigr).
\]
For $0\le b\le a$ this follows by scaling from
$|(1-t)^{p-1}-1|\le C t^{\min\{1,p-1\}}$ for $0\le t\le1$,
and the other order follows by antisymmetry.
Consequently
\[
 d(z)=\int |D_p(u(x),u(x-z))|\,dx
\]
is bounded and tends to zero as $|z|\to\infty$. Indeed, the
cross integrals of $w^{1-\theta}$ and translates of $w^\theta$
have this property by H\"older and approximation in their
conjugate Lebesgue spaces by compactly supported functions.
The contribution of $D_p$ to the cosine test is therefore
$o(|\xi|^\sigma\log(1/|\xi|))$. To see this, use the bound
$C\int |K(z)|d(z)\min\{2,|\xi||z|\}\,dz$.
On bounded $z$ it is $O(|\xi|)$, and the integral without
$d(z)$ is $O(|\xi|^\sigma\log(1/|\xi|))$ by splitting
at $|z|=1/|\xi|$. On the complementary unbounded region,
$d(z)$ is uniformly small when the splitting radius is large.

The linear term in the cosine test has multiplier
\[
 m_p(\xi)=\int (1-\cos(\xi\cdot z))K(z)\,dz
  =-c_{s,p,N}|\xi|^\sigma\log(1/|\xi|)+O(|\xi|^\sigma),
 \qquad c_{s,p,N}>0,
\]
by the change of variables $z\mapsto z/|\xi|$ in
\eqref{eq:nonlinearpkernel}. Put
$A(\xi)=\int w(1-\cos(x\cdot\xi))$ and
$B(\xi)=\int f(1-\cos(x\cdot\xi))$.
By \eqref{eq:nonlinearpzeromass} the cosine test gives
\[
 B(\xi)=\lambda A(\xi)-m_p(\xi)(W-A(\xi))
       +o(|\xi|^\sigma\log(1/|\xi|)).
\]
Lemma~\ref{lem:nonlinearpexteriordecay} gives
$f\le(\lambda/2)w$ outside a fixed ball.
On that ball the integral against $1-\cos(x\cdot\xi)$ is
$O(|\xi|^2)$. Thus $B(\xi)\le(\lambda/2)A(\xi)+O(|\xi|^2)$,
contrary to $A(\xi)\ge0$, $A(\xi)\to0$, and the strictly
positive leading term of $-m_p(\xi)W$.
\end{proof}

\begin{theorem}[Sign change for arbitrary order at nonzero multiplier]
\label{thm:nonlinearpallorders}
In the Sobolev range of Theorem~\ref{thm:nonlinearpwhole}, every
nonzero real finite-energy solution of \eqref{eq:nonlinearpstationary}
changes sign for $sp\ge1$ and $\lambda\ne0$. At $\lambda=0$, the
same holds if $u\in L^{p-1}$ or $p>N$.
\end{theorem}
\begin{proof}
Suppose $u\ge0$, $u\not\equiv0$. Write $\sigma=sp$, $w=u^{p-1}$,
$f=u^{q-1}$ and $H=K_-$. By Lemma~\ref{lem:nonlinearpexteriordecay},
$u\le1$ almost everywhere outside a fixed ball, and if $\lambda>0$
then $f\le(\lambda/2)w$ there after enlarging the ball.

\emph{Tests that depend monotonically on $u$.}
For $0<\alpha<1$ and $0<\varepsilon<1/2$, use the two tests
$\phi g_\pm(u)$, where $\phi=\eta^p$, $0\le\eta\le1$,
$g_\pm=1\pm\varepsilon t$ and $t(a)=\min(a,1)^\alpha$ for
$a\ge0$. In the estimates these tests are first taken with
$t_h(a)=(\min(a,1)+h)^\alpha-h^\alpha$, $h>0$, so that the
composition is Lipschitz. Assume that whenever a pair in the
range of $K_+$ has unequal cutoff values, both values of $u$
are at most one. Then
\begin{equation}\label{eq:allordersadapted}
 \pm\langle\mathcal L_{K_+}u,\phi g_\pm(u)\rangle
 \ge -C_\alpha\varepsilon^{1-p}
 \iint K_+(x-y)\max(u(x),u(y))^{(1-\alpha)(p-1)}
             |\eta(x)-\eta(y)|^p\,dx\,dy .
\end{equation}
Precisely, at $h=0$ this notation denotes the lower or
upper bound in the tested equation after passing to the limit.
To prove it, let $a=u(x)$, $c=u(y)$ and assume
$\eta(x)\ge\eta(y)$. Expand
\[
 \phi(x)g_\pm(a)-\phi(y)g_\pm(c)
 =\eta(x)^p(g_\pm(a)-g_\pm(c))
   +(\eta(x)^p-\eta(y)^p)g_\pm(c).
\]
After multiplication by $\pm J_p(a-c)$ the first term is
nonnegative and, on unequal cutoff pairs, it is at least
$\varepsilon\alpha\eta(x)^p(\max(a,c)+h)^{\alpha-1}|a-c|^p$.
Young's inequality and
$|\eta(x)^p-\eta(y)^p|\le p\eta(x)^{p-1}|\eta(x)-\eta(y)|$
absorb the latter contribution to the error from the second
term and give \eqref{eq:allordersadapted} with $\max(a,c)+h$
in place of $\max(a,c)$. Exchange the points when needed.
For the weights and cutoffs below the error is integrable for
fixed cutoff radius, uniformly for $h\le1$. Thus one may
let $h\downarrow0$ by dominated convergence in the error,
the reaction terms, and the integrable kernel $H$.

\emph{Integrability and the mass identity.}
Choose $N<m<N+\sigma$ and a smooth radial weight
$\phi_R(x)=\phi_1(x/R)$ that equals one on $B_R$, is
nonincreasing radially, equals $(|x|/R)^{-m}$ when $|x|\ge2R$
and has $|\nabla\phi_R|\le C\phi_R/(R+|x|)$.
Take $\eta=\phi_R^{1/p}$.
For $R$ large, all unequal cutoff pairs in the range of $K_+$
are outside the ball where $u$ may exceed one. Since
$\int |z|^pK_+(z)\,dz<\infty$, the magnitude of the error in
\eqref{eq:allordersadapted} is at most
\[
 C_\alpha\varepsilon^{1-p}R^{-p+N\alpha} I_R^{1-\alpha},
 \qquad I_R=\int w\phi_R.
\]
Here one uses $|\eta(x)-\eta(y)|\le C\eta(x)|x-y|/R$
on the bounded range of $K_+$ and H\"older's inequality
against the weight $\phi_R$. The first moment of $H$ truncated
at radius $\ell\ge2$ is at most $C\log^2\ell$ for $\sigma\ge1$.
This gives
\[
 \int H(z)|\phi_R(x)-\phi_R(x-z)|\,dz
 \le CR^{-1}\log^2 R\,\phi_R(x).
\]
Indeed, split at $(R+|x|)/2$. On the inner part use the
gradient bound $C\phi_R(x)/(R+|x|)$ along the segment, which
holds for the chosen polynomial weight with plateau. On the
outer part use the kernel bound $C|z|^{-N-\sigma}\log(e+|z|)$
and $\int\phi_R=O(R^N)$. The condition $m<N+\sigma$
makes this part at most $CR^{-\sigma}\log(e+R)\phi_R(x)$.
Also $H*\phi_R\le C\phi_R$. As $|J_p(u(x)-u(y))|\le w(x)+w(y)$,
these two bounds imply
\[
 |\langle\mathcal L_Hu,\phi_R g_\pm(u)\rangle|
 \le C(R^{-1}\log^2R+\varepsilon) I_R .
\]
Choose $\alpha<p/N$ and keep $\varepsilon$ fixed initially.
Since $I_R$ is bounded below, testing the equation with
the decreasing choice $g_-$ excludes $\lambda<0$ after
choosing $\varepsilon$ small and $R$ large.
For $\lambda>0$, use the increasing choice $g_+$ and split
$f$ at a level of $u$ so small that $f\le(\lambda/4)w$
on the low level. On the high level $f$ is integrable
because $u\in L^q$. The estimates absorb the errors
into the left side and give a uniform bound on $I_R$.
Then $w,f\in L^1$ by monotone convergence. Testing with
both choices and letting $R\to\infty$, followed by
$\varepsilon\to0$, gives $\lambda\int w=\int f$.
For $\lambda=0$ with $w\in L^1$, the same limit using $g_-$
gives $\int f=0$. If $p>N$, choose instead
$\varepsilon=R^{-N/p-\delta}$ with sufficiently small $\delta>0$.
Using $I_R\le CR^{N/p}$, the positive-kernel error is
$O(R^{N-p+N\alpha(1-1/p)+(p-1)\delta})$,
which tends to zero for sufficiently small $\alpha,\delta$.
The error with $H$ also tends to zero. This again contradicts
$\int f>0$.

\emph{Tail bounds for positive multiplier.}
Use $T(R)=\int_{|x|>R}w$ and a cutoff $\eta_R$ equal to zero
on $B_R$ and one outside $B_{2R}$, with $|\nabla\eta_R|\le C/R$.
Now take $\phi=\eta_R^p$ and $g_+$. The error in
\eqref{eq:allordersadapted} is at most
$C_\varepsilon R^{-p+N\alpha}$, using $w\in L^1$ on the
shell where the cutoff varies. Use an additional compact cutoff
at radius $S$ for these exterior tests and then let $S\to\infty$.
The added cutoff error at $S$ tends to zero by the same bound,
and the integrable pairings converge by dominated convergence.
For $H$, the error with
$\phi$ alone is at most
$CR^{-1}\log^2 R\,T(R/2)+CR^{-\sigma}\log R$: when $|x|\le R/2$,
the increment vanishes for $|z|<R/2$, and otherwise one uses
the first moment truncated at $R$ and the remaining kernel tail.
The contribution of the $\varepsilon t$
term is at most $C\varepsilon(T(R/2)+R^{-\sigma}\log R)$,
by splitting at $|x|=R/2$ and using the support of $\phi$.
Use $f\le(\lambda/2)w$ on the support of the test. For
$p-N\alpha>\sigma$, small fixed $\varepsilon$ and large $R$
this gives $T(2R)\le\theta T(R/2)+CR^{-\sigma}\log R$ with
$\theta<4^{-\sigma}$. Iteration gives
\begin{equation}\label{eq:allordersmasstail}
 T(R)\le CR^{-\sigma}\log R .
\end{equation}

One also obtains local difference control by testing with
$\eta_R^pt(u)$ alone. The reaction $f-\lambda w$ is nonpositive
on its support, and the $H$ pairing is at most
$C(T(R/2)+R^{-\sigma}\log R)$. The same expansion leading
to \eqref{eq:allordersadapted}, now with $g=t_h$,
gives a positive term with weight
$(\max(u(x),u(y))+h)^{\alpha-1}$ and an error bounded by
$C(\max(u(x),u(y))+h)^{p-1+\alpha}|\eta_R(x)-\eta_R(y)|^p$.
Let $h\downarrow0$, using Fatou for the positive term.
This gives, for $|x|>R$ and $|z|<\rho$ after moving the
cutoff inward to radius $R/3$,
\[
 \int_{|x|>R}\!\int_{|z|<\rho}
  |u(x)-u(x-z)|^p\max(u(x),u(x-z))^{\alpha-1}
  K_+(z)\,dz\,dx\le CR^{-\sigma}\log R .
\]
The weighted integrand is taken as zero when both values
are zero. On a dyadic shell of radius $R$, H\"older in
the difference form and \eqref{eq:allordersmasstail} now bound
the first absolute moment of $|J_p(u(x)-u(x-z))|K_+(z)$
by $CR^{-\sigma+(N+\sigma)\alpha/p}\log R$.
Indeed, the second factor in H\"older uses
$\int_{\mathrm{shell}} w^{1-\alpha}
\le C R^{N\alpha} T(R/2)^{1-\alpha}$
and the finite $p$th kernel moment. On bounded sets,
finite energy suffices for the unweighted first moment.
Thus, by choosing $\alpha$ small, the first moment over
$|z|<1$, including the integrable negative part, is integrable
with spatial weight $\langle x\rangle^\gamma$ for
some $\sigma-1<\gamma<\sigma$.

\emph{A nonnegative test with a high-order zero.}
Take $P(y)=(1-\cos y_1)^j$ for an integer $j$ with $2j>1+\gamma$.
We use $P(kx)$ for $k\downarrow0$. The tests are justified by
compact approximation, the preceding weighted moment on $|z|<1$,
and $w,f\in L^1$ on the complementary region. For $|z|<1$,
the test increment is at most
$Ck^{1+\gamma}|z|\langle x\rangle^\gamma$, so its contribution
is $o(k^\sigma\log(1/k))$. For $1\le|z|\le r/k$ with fixed
$0<r<1$, use
\[
 |P(kx)-P(k(x-z))|
 \le C k^{1+\gamma}|z|
 \left(\min(\langle x\rangle,\langle x-z\rangle)^\gamma+|z|^\gamma\right).
\]
The first term has integral $O(k^{1+\gamma}\log^2(1/k))$
by the truncated first moment of the kernel and
$\int\langle x\rangle^\gamma w<\infty$.
The second contributes at most
$C r^{1+\gamma-\sigma} k^\sigma\log(1/k)$.

On $|z|>r/k$, use the decomposition into differences of
$w$ and the error $D_p$ from
Theorem~\ref{thm:nonlinearpbelowcone}. The latter is
$o(k^\sigma\log(1/k))$ for fixed $r$ since its integral in
$x$ tends to zero as $|z|\to\infty$. By symmetry, the linear
term is the integral of $w(x)(P(kx)-P(k(x-z)))K(z)$.
Changing variables $z=\zeta/k$ and using dominated convergence
for $|\zeta|>r$ shows that its limit after rescaling by
$k^\sigma\log(1/k)$ equals
$pC_{N,s,p}\int w\int_{|\zeta|>r} P(\zeta)|\zeta|^{-N-\sigma}\,d\zeta$.
Sending $r\downarrow0$ gives a strictly positive limit
because $2j>\sigma$. However, the tested equation gives
\[
 \langle\mathcal L_Ku,P(k\cdot)\rangle
 =\int(f-\lambda w)P(kx)\,dx\le O(k^{2j}),
\]
using $f\le(\lambda/2)w$ outside a ball and the zero of order
$2j$ on that ball. This contradicts the positive limit.
Oddness excludes nonpositive nonzero solutions.
\end{proof}

\begin{proposition}[Boundedness of nonlinear stationary solutions]
\label{prop:nonlinearpglobalbound}
Every real finite-energy weak solution of
\eqref{eq:nonlinearpstationary} in the Sobolev range of
Theorem~\ref{thm:nonlinearpwhole} belongs to $L^\infty(\R^N)$.
\end{proposition}
\begin{proof}
Let $a\ge1$, $k_n=a(2-2^{-n})$, $w_n=(u-k_n)_+$, and
$Y_n=\|w_n\|_p^p$. The test $w_n$ belongs to $X_p$ and the
positive-kernel pairing is at least $A_{K_+}(w_n)$, since
$u(x)-u(y)$ and $w_n(x)-w_n(y)$ have the same sign, with
$|u(x)-u(y)|\ge|w_n(x)-w_n(y)|$.
For $u(x)>k_n$, the negative-kernel operator satisfies
\[
 \mathcal L_{K_-}u(x)\le C_p\bigl(Mu(x)^{p-1}
                 +(K_-*(u^-)^{p-1})(x)\bigr).
\]
The convolution is bounded by H\"older because $K_-\in L^p$
and $u\in L^p$. Thus the tested right-hand side is at most
$\int (u^{q-1}+C u^{p-1})w_n$ on $\{u>k_n\}$, with $C$
independent of $a,n$. On $u>2k_n$ the first term is bounded
by $2^{p-1}\int_{\{u>a\}}u^{q-p}w_n^p$ and the second by
$C Y_n$. On $k_n<u\le2k_n$ both are bounded by
$C a^{q-1}\int w_n$. By the Sobolev embedding used in
Theorem~\ref{thm:nonlinearpwhole}, H\"older bounds the
critical potential term by
$2^{p-1}\|u\|_{L^q(\{u>a\})}^{q-p}\|w_n\|_q^p$.
Choose $a$ sufficiently large to absorb this term.
It follows that
\[
 \|w_n\|_q^p\le C\bigl(Y_n+a^{q-1}\|w_n\|_1\bigr).
\]
For $n\ge1$, the superlevel measure is at most
$(k_n-k_{n-1})^{-p}Y_{n-1}$, and H\"older gives
$\|w_n\|_1\le(k_n-k_{n-1})^{1-p}Y_{n-1}$.
Set $\beta=1-p/q>0$. Applying H\"older on the next superlevel
gives
\[
 Y_{n+1}\le C B^n a^{q-p-p\beta}Y_{n-1}^{1+\beta}
\]
with $B>1$ independent of $n,a$. Put $Z_n=a^{q-p}Y_n$.
Since $q\beta=q-p$, the recurrence becomes
$Z_{n+1}\le C B^nZ_{n-1}^{1+\beta}$. Its even subsequence
tends to zero for small $Z_0$, by the iteration in
Lemma~\ref{lem:nonlinearpexteriordecay}. Here
$Z_0\le\int_{\{u>a\}}|u|^q\to0$ as $a\to\infty$.
Therefore $u\le2a$ almost everywhere. The equation for
$-u$ gives the opposite bound.
\end{proof}

\begin{theorem}[Pohozaev identity and positivity of the multiplier]
\label{thm:nonlinearpweakpoho}
Assume the Sobolev range of Theorem~\ref{thm:nonlinearpwhole}
and
\begin{equation}\label{eq:nonlinearpweakpohoorder}
 s\min\{p,2\}\ge1.
\end{equation}
Let $u$ be a real finite-energy weak solution of
\eqref{eq:nonlinearpstationary}, and write
$M_u=\|u\|_p^p$, $Q_u=\|u\|_q^q$, and
$A_s=A_{C_{N,s,p}|\cdot|^{-N-sp}}$ in the notation of
Appendix~\ref{sec:nonlinearp}. Then
\begin{equation}\label{eq:nonlinearpweakpohomultiplier}
 s\lambda M_u=A_s(u)
      +\left(\frac Nq-\frac{N-sp}{p}\right)Q_u.
\end{equation}
Consequently every nonzero real solution has $\lambda>0$
and changes sign. In particular, $\lambda=0$ admits only
the zero solution in this order range.
\end{theorem}
\begin{proof}
Ambrosio \cite[Theorem 1.2]{AmbrosioPohozaev} proves a whole-space
identity for sufficiently smooth solutions for the ordinary fractional
$p$-Laplacian. Bahrouni et al.\ \cite[Theorem 3.7]{BGHO2026} give a
bounded-domain identity for the logarithmic operator under a boundary
regularity hypothesis. Here convexity of the positive part of the energy
justifies localized deformations for whole-space weak solutions in $X_p$
under \eqref{eq:nonlinearpweakpohoorder}.

Put $r=\min\{p,2\}$ and
$\mathcal E_\lambda(v)=A_K(v)/p+\lambda\|v\|_p^p/p-\|v\|_q^q/q$.
Write $\mathcal E_\lambda=F+G$, with
$F=A_{K_+}/p$. The functional $F$ is convex. On bounded sets
in $L^p\cap L^\infty$, the remainder after linearizing $G$ at
$u$ is bounded in absolute value by $C\|v-u\|_p^r$.
For the integrable negative kernel, apply the Taylor bound for
$|z|^p$ in $L^p(K_-(x-y)\,dx\,dy)$ and use
$\|(v-u)(x)-(v-u)(y)\|_{L^p(K_-)}\le C\|v-u\|_p$.
The mass term uses the same Taylor bound. For the $q$ term,
if $p>2$ apply H\"older to the quadratic remainder with
weight $(|u|+|v|)^{q-2}$ in $L^{p/(p-2)}$, using $q>p$
and boundedness in $L^p\cap L^\infty$. At $p=2$ the
weight is bounded. If $p<2$, the pointwise remainder on a
bounded interval is at most $C|v-u|^{\min\{q,2\}}$
and hence at most $C|v-u|^p$.
Since $\mathcal E_\lambda'(u)=0$ on $X_p$, the supporting
inequality for $F$ gives
\begin{equation}\label{eq:nonlinearpweakpohosupport}
 \mathcal E_\lambda(v)-\mathcal E_\lambda(u)
 \ge -C\|v-u\|_p^r .
\end{equation}

Take a fixed smooth compactly supported vector field $V$,
$\Phi_t(x)=x+tV(x)$, and $u_t=u\circ\Phi_t^{-1}$ for small
positive or negative $t$. The maps are uniformly bi-Lipschitz
and $u_t\in X_p$, by the kernel bound in
\eqref{eq:nonlinearpkernel} and change of variables. They also
preserve a uniform $L^p\cap L^\infty$ bound by
Proposition~\ref{prop:nonlinearpglobalbound}. Since $X_p$
embeds into $W^{s,p}$, we have
\[
 \|u_t-u\|_p=o(|t|^s).
\]
Indeed, for a standard mollification $v_\delta$ of $v$,
$\|v-v_\delta\|_p\le C\delta^s[v]_{W^{s,p}}$ and
$\|\nabla v_\delta\|_p\le C\delta^{s-1}[v]_{W^{s,p}}$.
Uniform Jacobian bounds and the gradient estimate along the
segments joining $x$ to $\Phi_t^{-1}(x)$ give
$\|v_\delta\circ\Phi_t^{-1}-v_\delta\|_p
\le C|t|\|\nabla v_\delta\|_p$. Taking $\delta=|t|$
bounds the composition difference by
$C|t|^s[v]_{W^{s,p}}$. Approximate $u$ in $W^{s,p}$
by smooth functions, for which the difference is $O(|t|)$,
to obtain the little-$o$ estimate.
Thus \eqref{eq:nonlinearpweakpohosupport} gives
$\mathcal E_\lambda(u_t)-\mathcal E_\lambda(u)\ge-o(|t|)$
by \eqref{eq:nonlinearpweakpohoorder}. The scalar map is
differentiable at zero by change of variables. Applying
the lower estimate for both signs of $t$ shows its derivative
vanishes.

In fact the derivative of $A_K(u_t)$ is
\[
 \frac12\iint |u(x)-u(y)|^p
 \bigl[K(z)(\operatorname{div}V(x)+\operatorname{div}V(y))
       +\nabla K(z)\cdot(V(x)-V(y))\bigr]\,dx\,dy,
 \qquad z=x-y.
\]
The bound $|K(z)|+|z||\nabla K(z)|\le
C(1+|\log|z||)|z|^{-N-sp}$ justifies differentiation.
With the factor $|u(x)-u(y)|^p$, it is integrable by the
definition of $X_p$ near zero and by $u\in L^p$ on the tail.
The two power derivatives are obtained by inserting
$\operatorname{div}V$ into their integrals.
Now take $V(x)=x\chi(x/R)$, where $\chi$ is a smooth compact
cutoff equal to one near the origin. These fields have
uniform Lipschitz constants. Dominated convergence as
$R\to\infty$ gives
\[
 \frac{N-sp}{p}A_K(u)-A_s(u)
       +\frac{N\lambda}{p}M_u-\frac NqQ_u=0,
\]
using $z\cdot\nabla K(z)=-(N+sp)K(z)
-pC_{N,s,p}|z|^{-N-sp}$. Testing the stationary equation
with $u$ gives $A_K(u)+\lambda M_u=Q_u$, yielding
\eqref{eq:nonlinearpweakpohomultiplier}.
The coefficient of $Q_u$ is nonnegative in the Sobolev range,
and $A_s(u)>0$ for nonzero $u\in L^p$.
Hence $\lambda>0$, and Theorem~\ref{thm:nonlinearpallorders}
gives sign change, since \eqref{eq:nonlinearpweakpohoorder}
implies $sp\ge1$.
\end{proof}

\section{When taking the modulus decreases the energy}\label{app:modulus}
We use the operator, constants, and kernel defined in \eqref{operatorderivativeintro}--\eqref{kernelconstantsintro}. In particular,
\[
 K_{N,s}(z)=C_{N,s}(b_{N,s}-2\log|z|)|z|^{-N-2s},
 \qquad \rho_{N,s}=e^{b_{N,s}/2}.
\]
The radius $\rho_{N,s}$ marks the change of sign of the kernel. It is distinct from its monotonicity radius: differentiating the radial kernel gives
\[
 R_{\rm mon}=\exp\left(\frac{b_{N,s}}2+\frac1{N+2s}\right)>\rho_{N,s},
\]
with $K_{N,s}'(r)<0$ for $r<R_{\rm mon}$ and $K_{N,s}'(r)>0$ for $r>R_{\rm mon}$. The modulus comparison below uses the sign of the interaction kernel.

\begin{proposition}[Exact modulus comparison]\label{exactmodulusappendix}
Let $u\in X\cap L^p(\R^N)$ be real, where $p>2$, and write $u^+=\max\{u,0\}$ and $u^-=\max\{-u,0\}$. Then $|u|,u^+,u^-\in X$, the following interaction integral is absolutely convergent, and
\begin{equation}\label{exactmodulusidentity}
 E(|u|)-E(u)=A(|u|)-A(u)
 =-4\iint_{\R^{2N}}u^+(x)u^-(y)K_{N,s}(x-y)\,dx\,dy.
\end{equation}
Consequently, $E(|u|)\le E(u)$ if and only if the signed interaction integral on the right before multiplication by $-4$ is nonnegative.
\end{proposition}
\begin{proof}
For real $v\in X$, the absolute-kernel form satisfies
\begin{equation}\label{absolutekernelnorm}
 \|v\|_2^2+\iint |v(x)-v(y)|^2|K_{N,s}(x-y)|\,dx\,dy
 \asymp\|v\|_X^2.
\end{equation}
Here $\asymp$ means two-sided bounds with positive constants depending only on $N$ and $s$. To see this, the kernel is integrable away from zero and behaves as $2C_{N,s}\log(1/|z|)|z|^{-N-2s}$ near zero. By Plancherel, its nonnegative form multiplier is comparable to $|\xi|^{2s}\log|\xi|$ at large frequency: the upper bound follows by splitting at $|z|=|\xi|^{-1}$, and the lower bound by integrating over a rescaled fixed annulus on which $1-\cos(z\cdot\xi)$ has positive average. The added $L^2$ norm handles bounded frequencies. The same argument characterizes finiteness of the form for arbitrary $L^2$ functions.
Since each of $t\mapsto|t|$, $t\mapsto t^+$, and $t\mapsto t^-$ fixes zero and is $1$-Lipschitz, \eqref{absolutekernelnorm} proves membership of the three functions in $X$. Also,
\[
 4u^+(x)u^-(y)\le |u(x)-u(y)|^2,
\]
so the interaction integral in \eqref{exactmodulusidentity} is absolutely convergent. The signed form formula \eqref{bilinearformintro}, extended to $X$ by density, and $u^+u^-=0$ give
\[
 \langle Lu^+,u^-\rangle
 =-\iint u^+(x)u^-(y)K_{N,s}(x-y)\,dx\,dy.
\]
Expand $A(u^++u^-)-A(u^+-u^-)$ to obtain \eqref{exactmodulusidentity}. Finally, $P(|u|)=P(u)$, so the nonlinear terms cancel.
\end{proof}

\begin{theorem}[Sharp support-diameter condition]\label{localizedmodulusappendix}
Let $u\in X\cap L^p$ be real. Suppose $u=0$ almost everywhere outside a measurable set $\Omega\subset\R^N$ with
\[
 \operatorname{diam}(\Omega):=\sup\{|x-y|:x,y\in\Omega\}\le\rho_{N,s}.
\]
Then $E(|u|)\le E(u)$. Equality holds if and only if $u$ has one sign almost everywhere, including $u=0$. In particular, every sign-changing such function satisfies
\begin{equation}\label{strictlocalizedmodulus}
 E(|u|)<E(u).
\end{equation}
The radius $\rho_{N,s}$ is optimal as a universal support-diameter bound: for every $D>\rho_{N,s}$ and every prescribed norm $c>0$, there is a real $u\in C_c^\infty(\R^N)$ with $\|u\|_2=c$, support diameter less than $D$, and $E(|u|)>E(u)$.
\end{theorem}
\begin{proof}
For almost every interacting pair in \eqref{exactmodulusidentity}, $|x-y|\le\rho_{N,s}$ and thus $K_{N,s}(x-y)\ge0$. This proves the inequality. If both sign components are nonzero, their positivity sets have positive measure. The sets $x=y$ and $|x-y|=\rho_{N,s}$ have zero product Lebesgue measure, and the kernel is strictly positive at every other relevant pair. The interaction integral is therefore strictly positive, proving \eqref{strictlocalizedmodulus}. Conversely, for a one-sign function the interaction is zero.

For optimality, fix $D>\rho_{N,s}$, choose $d$ strictly between $\rho_{N,s}$ and $D$, and choose $\varepsilon>0$ so small that
\[
 d-2\varepsilon>\rho_{N,s},\qquad d+2\varepsilon<D.
\]
Take a nonzero nonnegative $\eta\in C_c^\infty(B_\varepsilon(0))$ and set $v(x)=\eta(x)-\eta(x-de_1)$. Its support diameter is less than $D$, and all opposite-sign interactions occur where the kernel is negative. Proposition~\ref{exactmodulusappendix} gives $E(|v|)>E(v)$. Normalize by $u=cv/\|v\|_2$. The nonlinear term still cancels, and the strictly positive quadratic difference scales by $c^2/\|v\|_2^2$.
\end{proof}

\paragraph{Explicit sign-changing examples.}
For $0<R\le\rho_{N,s}/2$, define the smooth compactly supported bump
\[
 \eta_R(x)=
 \begin{cases}
 \exp\bigl(-1/(1-|x|^2/R^2)\bigr),&|x|<R,\\
 0,&|x|\ge R.
 \end{cases}
\]
Two classes satisfying \eqref{strictlocalizedmodulus} are
\[
 u_1(x)=a\,x_1\eta_R(x),\qquad
 u_2(x)=a\,(\theta R^2-|x|^2)\eta_R(x),
 \quad a\ne0,\quad 0<\theta<1.
\]
The first has opposite signs on the two sides of $x_1=0$. The second is radial, with opposite signs in the ball $|x|<\sqrt\theta R$ and the annulus $\sqrt\theta R<|x|<R$; in dimension one it is even. Both have support diameter $2R\le\rho_{N,s}$. For any prescribed norm $c>0$, choosing $|a|$ by normalization produces examples on $\mathcal S_c$.

\begin{remark}[Localization and normalized minimizers]\label{moduluslocalizationremark}
The introduction's separated-bump construction and the localized examples above give strict modulus comparisons in opposite directions. Thus no direction of comparison holds for all real competitors. Theorem~\ref{localizedmodulusappendix} also shows that a sign-changing normalized minimizer cannot be supported in any set of diameter at most $\rho_{N,s}$: its modulus would have the same prescribed norm and strictly smaller energy. The sharp radius here concerns the universal modulus comparison under a support-diameter restriction; it is not a Schwarz rearrangement threshold.
\end{remark}

\begin{proposition}[Uniform energy gap for the nonnegative restriction]\label{positiverestrictiongap}
For $2<p\le 2+4s/N$, define
\[
 M_+(c)=\inf\{E(u):u\in\mathcal S_c,\ u\ge0\text{ almost everywhere}\}.
\]
The function $M_+$ is finite and locally Lipschitz on $(0,\infty)$, and
\begin{equation}\label{positiveminimumgap}
 M_+(c)>M(c)\qquad(c>0).
\end{equation}
Moreover, for every compact interval $I\subset(0,\infty)$,
\begin{equation}\label{uniformpositiveminimumgap}
 \inf_{c\in I}\bigl(M_+(c)-M(c)\bigr)>0.
\end{equation}
\end{proposition}
\begin{proof}
A bounded-energy sequence at prescribed norm is bounded in $X$ also at
$p=2+4s/N$. Indeed, the fractional Gagliardo--Nirenberg inequality
and a frequency split give
$P(u)\le Cc^{p-2}S(u)$ and $S(u)\le\varepsilon A_+(u)+C_\varepsilon c^2$,
where $A_+(u)=\int\ell_+|\widehat u|^2$ and
$S(u)=\|(-\Delta)^{s/2}u\|_2^2$. Choose $\varepsilon$ uniformly for
norms in a compact interval. The subcritical Gagliardo--Nirenberg
estimate gives the corresponding uniform coercivity for $p<2+4s/N$.
Gouasmia--Hajaiej \cite[Theorems 2.6--2.7]{GH2026} establish attainment
and compactness modulo translations of minimizing sequences in precisely
these two ranges. To use their physical energy
$I(v)=A(v)/2-\|v\|_p^p/p$, let $\gamma=2^{-1/(p-2)}$.
Then $I(\gamma u)=\gamma^2 E(u)/2$ and
$\|\gamma u\|_2=\gamma c$. Thus their all-mass compactness
result transfers to the normalization \eqref{energy}.

A fixed nonnegative smooth profile, normalized to each prescribed norm, gives a locally uniform upper bound on $M_+$. Coercivity gives a lower bound and a uniform $X$ bound for its approximate minimizers when $c$ ranges in a compact interval. In particular, $|A(u)|+P(u)$ is bounded uniformly on those competitors. For $d$ close to $c$, amplitude scaling preserves nonnegativity and gives
\[
 E\left(\frac dc u\right)-E(u)
 =\left(\frac{d^2}{c^2}-1\right)A(u)
  -\frac1p\left(\frac{d^p}{c^p}-1\right)P(u)=O(|d-c|),
\]
with a uniform constant on compact norm intervals. Taking approximate
minimizers and then exchanging $c$ and $d$ proves local Lipschitz
continuity of $M_+$. The same argument gives local Lipschitz
continuity of the unrestricted value $M$.

If $M_+(c)=M(c)$, a nonnegative minimizing sequence for $M_+(c)$
also minimizes $M(c)$. By the compactness results just cited, a
translated subsequence converges strongly in $X$ to a minimizer
of norm $c$. Strong $L^2$ convergence preserves nonnegativity.
Theorem~\ref{intro:nonexistence} excludes such a minimizer,
giving \eqref{positiveminimumgap}. The positive continuous
gap has a positive minimum on each compact interval $I$.
\end{proof}

\begin{remark}[Limits of rearrangement for existence and uniqueness]\label{rearrangementlimitsappendix}
The classical variational route replaces a minimizing sequence by nonnegative radially decreasing functions without raising its energy. Both parts of that reduction require care here. First, the exact identity \eqref{exactmodulusidentity} and its separated-bump counterexample show that replacing $u$ by $|u|$ can increase the energy. More decisively, \eqref{positiveminimumgap} proves that restricting the problem to nonnegative functions changes its infimum at every prescribed norm. Thus this restriction cannot construct a normalized minimizer of the original real problem.

For clarity, the Schwarz rearrangement $u^\star$ is the nonnegative radially nonincreasing function whose superlevel set $\{u^\star>t\}$, for each $t>0$, is the ball centered at zero with measure $|\{|u|>t\}|$. It preserves the $L^2$ and $L^p$ norms. If $Q\in\mathcal G_c$ and $Q^\star\in X$, Proposition~\ref{positiverestrictiongap} gives
\[
 E(Q^\star)\ge M_+(c)>M(c)=E(Q).
\]
Consequently, a universal energy-decreasing Schwarz principle with admissibility preservation is incompatible with our minimizing problem. The localized modulus inequality in Theorem~\ref{localizedmodulusappendix} does not repair this: no normalized minimizer belongs to its sign-changing support class, as Remark~\ref{moduluslocalizationremark} explains. The existence argument of Gouasmia--Hajaiej \cite[Theorems 2.6--2.7]{GH2026} uses coercivity, strict spectral binding, strict subadditivity, and concentration compactness.

For uniqueness, symmetry alone does not identify a profile: many different functions can share the same symmetry and norm. For the unperturbed operator in dimensions $N\ge2$, the separate symmetry-breaking analysis \cite{Companion} shows that small-mass minimizers are nonradial; this result is quoted from there and is not reproved here. Rotations then produce distinct minimizing orbits modulo sign and translation. At other masses, uniqueness requires separate analysis of the minimizing profiles and their linearizations. Rearrangement equality cases cannot supply a universal uniqueness conclusion when the underlying energy comparison fails.

These obstructions do not rule out every use of rearrangement or Fourier comparison. They show that standard rearrangement reductions alone cannot establish existence and uniqueness for the full normalized problem. For stationary solutions that are not global minimizers, minimizing-energy comparisons would not classify the solutions even if such comparisons were available.
\end{remark}

\section{Small-mass branches in bounded domains}
\label{app:branchesandslopes}

\begin{theorem}[Local branch and small-mass minimizer uniqueness]\label{bounded:uniqueness}
Suppose $\mu_1(\Omega)$ is simple. For every $2<p<2_s^*$ there is a unique normalized solution branch near $(\phi_1,-2\mu_1)$ after writing $u=cv$ and $\|v\|_2=1$. If additionally $\operatorname{diam}(\Omega)\le\rho_{N,s}$, then $\phi_1$ can be chosen positive and:
\begin{enumerate}[label=(\roman*)]
\item For $2<p\le p_{\mathrm m}$, there is $c_0>0$ such that all global constrained minimizers at $0<c<c_0$ are precisely $\{u_c,-u_c\}$, with $u_c>0$.
\item For $p_{\mathrm m}<p<2_s^*$, the restricted minimizers from Theorem~\ref{bounded:existence} lie on this unique local branch for small $c$, after choosing sign, and have a positive representative. Uniqueness among all positive normalized solutions is not claimed.
\end{enumerate}
For the branch with $\langle u_c,\phi_1\rangle>0$,
\begin{align}
 u_c&=c\phi_1+O(c^{p-1})\quad\text{in }X_0(\Omega),\label{bounded:profileexpansion}\\
 \lambda_c&=-2\mu_1+c^{p-2}\int_\Omega|\phi_1|^p+o(c^{p-2}).\label{bounded:multiplierexpansion}
\end{align}
\end{theorem}
\begin{proof}
Under the small-diameter condition, Corollary~\ref{bounded:firstsimple} supplies simplicity and positivity of the first eigenfunction.

Set $\varepsilon=c^{p-2}$ and consider
\[
 \mathcal F(v,\lambda,\varepsilon)
 =\bigl(2Lv+\lambda v-\varepsilon|v|^{p-2}v,
          \|v\|_2^2-1\bigr).
\]
This is $C^1:X_0(\Omega)\times\R\times\R\to X_0(\Omega)^*\times\R$ for $p<2_s^*$. At $(\phi_1,-2\mu_1,0)$, its derivative in $(v,\lambda)$ is
\[
 (h,\zeta)\longmapsto
 \bigl(2(L-\mu_1)h+\zeta\phi_1,
                 2\langle\phi_1,h\rangle\bigr).
\]
This is an isomorphism: the mass component determines the component of $h$ along $\phi_1$, projection of the first component determines $\zeta$, and the spectral gap determines the orthogonal component. The form estimate and the spectral gap give the bounded inverse in $X_0(\Omega)$ and its dual. The implicit function theorem proves local existence and uniqueness.

To identify all small-mass global minimizers when $p\le p_{\mathrm m}$, let $v_c=u_c/c$. Comparison with $\phi_1$ gives
\[
 A(v_c)-\frac{c^{p-2}}p\|v_c\|_p^p\le\mu_1.
\]
At unit norm, interpolation bounds the nonlinear term by $C(1+A_+(v_c))^\theta$ with $\theta=N(p-2)/(4s)\le1$. For small $c$ this yields a uniform $X$ bound. Consequently $A(v_c)\to\mu_1$. Compact embedding, simplicity, and the form norm show that $v_c\to\phi_1$ strongly in $X_0(\Omega)$ after choosing the positive sign. Testing the equation also gives $\lambda_c\to-2\mu_1$. Every minimizer therefore enters the implicit-function neighborhood, proving (i). For the restricted supercritical minimizers, their defining constraint already bounds the normalized profiles in $X$; the same comparison and compactness argument identifies their limit and proves (ii).

Differentiate the branch with respect to $\varepsilon$ at zero. If $h=\partial_\varepsilon v|_0$ and $\zeta=\partial_\varepsilon\lambda|_0$, then
\[
 2(L-\mu_1)h+\zeta\phi_1=|\phi_1|^{p-2}\phi_1,
 \qquad\langle\phi_1,h\rangle=0.
\]
Pairing with $\phi_1$ gives $\zeta=\int_\Omega|\phi_1|^p$. The $C^1$ expansion and $\varepsilon=c^{p-2}$ prove \eqref{bounded:profileexpansion}--\eqref{bounded:multiplierexpansion}.
\end{proof}

\begin{remark}[Limits of the uniqueness and multiplier conclusions]
The theorem distinguishes local uniqueness near the first eigenfunction, uniqueness of small-mass global minimizers, and the unresolved classification of all positive normalized solutions. It does not give arbitrary-mass uniqueness or classify nodal critical points. Bounded-domain multipliers need not be positive: if $\mu_1>0$, \eqref{bounded:multiplierexpansion} gives $\lambda_c<0$ for small $c$. The whole-space multiplier-sign and Fourier nonexistence arguments do not transfer, because the zero extension satisfies the stationary equation only inside $\Omega$; its exterior nonlocal term is generally nonzero.
\end{remark}

\clearpage
\section{Positive solutions outside the finite-energy class}\label{app:positiveoutsideenergy}
The sign-changing conclusions for finite-energy stationary profiles do not exclude positive solutions in a larger class. Throughout this appendix, $0<s<1$, $p>2$, and $\lambda>0$ are fixed; no subcritical restriction is needed.

Since $L$ annihilates constants by \eqref{operatorintegralintro},
$u\equiv a=\lambda^{1/(p-2)}$ is a positive solution of \eqref{EL}
with infinite $L^2$ and $L^p$ norms. Theorem~\ref{nonnegativeobstruction}
excludes bounded nonnegative nonzero solutions that tend uniformly to
zero. The next theorem gives positive, nonconstant profiles outside
that decay class.

\begin{theorem}[Positive periodic profiles at a fixed parameter]\label{positiveperiodicprofiles}
For every $N\ge1$, $0<s<1$, $p>2$, and $\lambda>0$, equation \eqref{EL} admits positive, nonconstant, smooth periodic solutions depending only on $x_1$. More precisely, put $a=\lambda^{1/(p-2)}$ and let $k_*>1$ be the unique solution of
\begin{equation}\label{periodicbifurcationfrequency}
 2k_*^{2s}\log k_*^2=(p-2)\lambda.
\end{equation}
There is a smooth local branch of even $2\pi$-periodic profiles $v_\tau$ and wave numbers $k_\tau$ such that
\begin{equation}\label{positiveperiodicexpansion}
 v_\tau(y)=a+\tau\cos y+O(\tau^2)\quad\text{in }C^2,
 \qquad k_\tau\longrightarrow k_*.
\end{equation}
For small nonzero $\tau$, the functions $u_\tau(x)=v_\tau(k_\tau x_1)$ solve \eqref{EL} and satisfy $u_\tau\ge a/2$. In particular, they have infinite $L^2$ norm and do not tend to zero at infinity.
\end{theorem}
\begin{proof}
\emph{Step 1: a fixed periodic domain.} Write $\mathbb T=\R/(2\pi\mathbb Z)$ and expand $v(y)=\sum_{n\in\mathbb Z}v_ne^{iny}$. Define
\[
 (L_kv)_n=\ell(nk)v_n,\qquad \ell(0)=0.
\]
The function $u(x)=v(kx_1)$ solves the whole-space equation exactly when
\[
 2L_kv+\lambda v-v^{p-1}=0\quad\text{on }\mathbb T,
\]
as long as $v>0$. This correspondence follows either from the Fourier modes or from the singular-integral representation for bounded smooth periodic functions.
Fix $m>5/2$ and work in the real even spaces
\[
 Y=H^m_{\mathrm{even}}(\mathbb T),\qquad
 \mathcal D=\left\{w\in Y:
 \sum_{n\in\mathbb Z}(1+n^2)^m
 [1+|n|^{2s}\log(2+n^2)]^2|w_n|^2<\infty\right\}.
\]
Equip $\mathcal D$ with the displayed weighted norm. This domain embeds continuously in $C^2(\mathbb T)$. For $k$ near $k_*$, $L_k:\mathcal D\to Y$ is bounded and depends smoothly on $k$: for $n\ne0$ its symbol is
\[
 \ell(nk)=k^{2s}|n|^{2s}(\log n^2+\log k^2),
\]
whose parameter derivatives obey the same graph-norm bounds.

\emph{Step 2: a simple eigenvalue and transversality.} Set
\[
 \mathcal F(k,w)=2L_kw+\lambda(a+w)-(a+w)^{p-1}.
\]
Near $w=0$, the condition $a+w>0$ is open in $\mathcal D$, and the power map is smooth into $Y$. Also $\mathcal F(k,0)=0$. Its derivative in $w$ is
\[
 D_w\mathcal F(k,0)=H_k:=2L_k-(p-2)\lambda.
\]
At $k=k_*$, the even Fourier eigenvalues are
\[
 -(p-2)\lambda\quad(n=0),\qquad
 0\quad(n=1),\qquad
 2[\ell(nk_*)-\ell(k_*)]>0\quad(n\ge2).
\]
The last inequality holds because $k_*>1$ and $\ell$ is strictly increasing on $(1,\infty)$. Therefore $H_{k_*}:\mathcal D\to Y$ is Fredholm of index zero, its kernel is $\operatorname{span}\{\cos y\}$, and its range is the closed subspace of $Y$ with zero first cosine coefficient. Furthermore,
\[
 \partial_kH_k\big|_{k_*}\cos y=2\ell'(k_*)\cos y
 \notin\operatorname{Ran}H_{k_*},
 \qquad \ell'(k_*)>0.
\]
Thus the simple-eigenvalue bifurcation theorem \cite[Theorem 1.7]{CR} applies. Its smooth branch gives $w_\tau=\tau\cos y+O(\tau^2)$ in $\mathcal D$ and $k_\tau\to k_*$. Taking $v_\tau=a+w_\tau$ proves \eqref{positiveperiodicexpansion} and $v_\tau\ge a/2$ for sufficiently small $\tau$.

\emph{Step 3: smoothness and the whole-space profiles.} Each profile stays in a compact subinterval of $(0,\infty)$, where $t\mapsto t^{p-1}$ is smooth even if $p$ is not an integer. Periodic elliptic resolvent estimates and Sobolev composition therefore bootstrap $v_\tau$ to $C^\infty$. The Fourier-mode correspondence proves that $u_\tau(x)=v_\tau(k_\tau x_1)$ solves the equation in every dimension. The positive lower bound makes its $L^2$ norm infinite and excludes decay at infinity.
\end{proof}
\begin{remark}[Direction of the periodic bifurcation]
Normalize $\tau$ to be the first cosine coefficient of $v_\tau-a$. Translation by $\pi$ and local uniqueness of the bifurcating branch give $k_{-\tau}=k_\tau$. Write $B=(p-1)(p-2)a^{p-3}/2$, $C=(p-1)(p-2)(p-3)a^{p-4}/6$, and $h_2=2\ell(2k_*)-(p-2)\lambda>0$. Taylor expansion in the smooth branch gives
\[
 v_\tau=a+\tau\cos y+\tau^2(A_0+A_2\cos2y)+O(\tau^3),
 \quad k_\tau=k_*+\kappa_2\tau^2+O(\tau^4),
\]
where $A_0=-B/[2(p-2)\lambda]=-(p-1)/(4a)$ and $A_2=B/(2h_2)$. Indeed the second-order equation is $H_{k_*}w_2=B\cos^2 y$. Projecting the third-order equation onto $\cos y$ gives
\[
 2\ell'(k_*)\kappa_2=2B(A_0+A_2/2)+3C/4.
\]
This formula also yields an explicit classification of the direction of bifurcation. Put $d=(p-2)\lambda$ and $Q=h_2/d$. Substitution of $A_0,A_2$ gives
\[
 2\ell'(k_*)\kappa_2=\frac{B}{4a}\left(\frac{p-1}{Q}-(p+1)\right),
 \qquad Q=2^{2s}\left(1+\frac{\log4}{\log k_*^2}\right)-1.
\]
Thus $\kappa_2<0$ if $Q>(p-1)/(p+1)$, and $\kappa_2>0$ if the reverse strict inequality holds. In particular, if $2^{2s}\ge 2p/(p+1)$, then $\kappa_2<0$ for every $\lambda>0$. Otherwise there is a unique transition frequency $k_c>1$ given by
\[
 \log k_c^2=\frac{2^{2s}\log4}{2p/(p+1)-2^{2s}},
 \qquad \lambda_c=\frac{2\ell(k_c)}{p-2}.
\]
Since $k_*$ increases strictly with $\lambda$, the correction is negative for $0<\lambda<\lambda_c$ and positive for $\lambda>\lambda_c$. At equality the quadratic correction vanishes; the direction then requires a higher-order expansion. A negative correction corresponds to an increase in the spatial period $2\pi/k_\tau$, and a positive correction to a decrease.
\end{remark}

\end{document}